%% file: _Nov_28__Singular_symplectic_geometry_of_moduli.tex
\documentclass{article}
\usepackage{graphicx} 
\usepackage{hyperref}
\usepackage[backend=bibtex,style=numeric]{biblatex}
\usepackage{parskip}

\usepackage{fullpage}
\usepackage{titling}
\usepackage{amsmath}
\usepackage{amsfonts}
\usepackage{amsthm}
\usepackage{amssymb}
\usepackage{glossaries-extra}
\usepackage{mathrsfs}

\usepackage{tikz-cd}
\usepackage{mathtools}
\usepackage{dsfont}
\usepackage{bbm}

\title{The singular symplectic topology of moduli spaces of pseudoholomorphic curves}
\author{Dustin Connery-Grigg}
\date{November 30, 2026}

\newcommand{\Hom}{\text{Hom}}

\newcommand{\ind}{\text{ind}}

\newcommand{\calM}{\mathcal{M}}

\newcommand{\vl}{\vec{\ell}}

\newcommand{\coker}{\text{coker }}

\input{EngPreamble.tex}

\newtheorem*{thm*}{Theorem}

\begin{document}

\maketitle

\begin{abstract} \noindent
We show that moduli spaces of pseudoholomorphic curves in a symplectic manifold admit a natural closed differential $2$-form $\bar{\Omega}$, which is compatible in a suitable sense with the canonical stable almost complex structure on this space, and we study the differential topology of this differential form. We introduce the notion of \textit{stably folded Hamiltonian manifolds} in order to encode the compatibility of this $2$-form with the natural stable almost complex structure, and initiate the study of their cobordism theory. Various results on the topology of pseudoholomorphic moduli spaces are obtained. We show that when the underlying manifold is K\"{a}hler, the moduli spaces are themselves K\"{a}hler with respect to an arbitrarily small exact perturbation of $\bar{\Omega}$.
\end{abstract}

\tableofcontents
\section{Introduction}
In the modern approach to symplectic geometry, generally taken to have been inaugurated by Gromov in \cite{Gr85}, it is common to study the symplectic topology of a symplectic manifold $(M^{2n},\omega)$ by fixing an almost complex structure 
\[
J: TM \rightarrow TM, \; J^2= -\mathds{1},
\]
such that $g_J(v,w):= \omega(v,Jw)$ defines a Riemannian metric, and to then relate the symplectic topology of $(M,\omega)$ to the structure and behaviour of the \textit{$J$-holomorphic curves} in $(M,\omega,J)$. Roughly speaking, $J$-holomorphic curves are branched covers of closed surfaces that are immersed in $M$ outside of finitely many singular points, and whose tangent spaces are $J$-invariant. The space $\mathcal{M}(J)$ of all such curves is compact, and is naturally stratified by the subspaces $\mathcal{M}_g(A,J)$ consisting of those holomorphic curves $S \subseteq M$ that have genus $g$ and which represent the homology class $A \in H_2(M,\Z)$. It is also common to consider the spaces $\mathcal{M}_{g,m}(J)$ and $\mathcal{M}_{g,m}(A,J)$ consisting of pseudoholomorphic curves with $m$ distinct marked points.
\\ \\
The basic idea is that in many situations of interest at least some of the spaces $\mathcal{M}_g(A,J)$ are naturally smooth manifolds (or smooth orbifolds), which moreover admit a natural stable almost complex structure $\tilde{J}^S$. When this is the case, it is common to say that $J$ is \textit{$(g,A)$-regular} (or simply \textit{$A$-regular}, or even \textit{regular}, with the suppressed data tacitly understood). Under suitable compactness conditions (so that curves in $\mathcal{M}_g(A,J)$ do not degenerate to a union of curves lying in other strata of $\mathcal{M}(J)$), the resulting stable complex bordism class is independent of the choice of $\omega$-compatible almost complex structure $J$, and one obtains a host of symplectic invariants having very rich structure; the famous Gromov-Witten invariants arise when the relevant spaces of marked curves are $0$-dimensional, and one can obtain a suitable integral count\footnote{or rational count, in the orbifold case} from the fact that the stable almost complex structure provides the space with a natural orientation; more refined use of the stable almost complex structure is the basis of recent work by Abouzaid-McLean-Smith \cite{AMS24} constructing Gromov-Witten-type invariants with values in complex and Morava-local $K$-theories. 
\\ \\
It is a frequently expressed dream of symplectic topologists to equip these moduli spaces with a symplectic structure, perhaps after a judicious choice of $J$. This would allow the tools of symplectic geometry to then be turned on $\mathcal{M}_g(A,J)$ itself, in a presumably generative fashion. It is worth noting at this point that this dream is not obviously absurd; if $(M,\omega,J)$ is a projective variety, then it is a by-now-classical fact (see Theorems 1 and 2 of \cite{FP96}) that these moduli spaces typically admit a complex orbifold structure, admitting a compatible (though non-canonical) K\"{a}hler structure. In fact, if $(M,\omega,J)$ is a K\"{a}hler manifold, and if $J$ is regular, then the natural stable complex structure $\tilde{J}^S$ on $\mathcal{M}_g(A,J)$ is actually an integrable complex structure, and so it makes sense to ask if $\mathcal{M}_g(A,J)$ is K\"{a}hler whenever $(M,\omega,J)$ is.  It will follow readily from the theory developed in this article that this is indeed the case (see Theorem \ref{MainThm: Kahler moduli}). More generally, even when $(M,\omega,J)$ is neither projective nor K\"{a}hler, it follows from work of Milnor \cite{Mi60} that every stable complex bordism class of even degree may be represented by a (possibly disconnected) K\"{a}hler manifold (see also \cite{Th60} for a particularly lucid account of Milnor's work on this subject). Since $\mathcal{M}_g(A,J)$ is always even dimensional when $\Sigma$ is closed, there is therefore no obvious cobordism obstruction to the desire of equipping moduli spaces with a natural symplectic structure.
\\ \\
The goal of this article is to show that, in fact, the moduli spaces of pseudoholomorphic curves carry a more refined structure coming from a natural closed $2$-form $\bar{\Omega}_J \in \Omega^2(\mathcal{M}_{g}(A,J))$ that is compatible in a suitable sense with $\tilde{J}^S$, and to both introduce the associated refined cobordism theory, and then to initiate the study of the generic differential topology of the triples $(\mathcal{M}_g(A,J),\tilde{J}^S,\bar{\Omega}_J)$, with an eye toward understanding the non-degeneracies of $\bar{\Omega}_J$ and its potential to be made symplectic through a judicious choice of $J$. It happens that certain characteristic cycles obstruct $\bar{\Omega}_J$ from ever being non-degenerate on all of $\mathcal{M}_g(A,J)$, and further derived cycles obstruct $\bar{\Omega}_J$ from being made non-degenerate along these characteristic cycles. We investigate the geometric meaning of these cycles and their associated derived cycles, and it turns out that they are intimately related to the critical point structure of the holomorphic curves; the primary obstruction cycles are the \textit{iso-critical moduli spaces} of curves with a fixed number of critical points having prescribed orders, while the derived cycles are given by the \textit{false branching moduli spaces} of curves with prescribed false branching behaviour at each of these critical points. Iso-critical moduli spaces play an important role in Wendl's study of the topology of $\mathcal{M}(J)$ in the context of super-rigidity (see \cite{Wendl23}), and their natural emergence in studying the topology of $\bar{\Omega}_J$ provides additional evidence for their importance in understanding the structure of symplectic manifolds through their holomorphic curves.
\\ \\
Let us first introduce the basic definitions that capture our desired structure, after which we will turn to the main results contained in this article. The interested reader will find a more detailed development of these notions in Section \ref{Sec: Stable folded Ham}. Recall that if $(V,J)$ is a real vector space equipped with a linear complex structure, then a (possibly degenerate) linear $2$-form $\omega \in \Lambda^2(V^*)$ is said to be \textit{$J$-compatible} if $\omega(Jv,Jw)=\omega(v,w)$ for all $v,w \in V$, and also $\omega(v,Jv) \geq 0$ for all $v \in V$. A \textit{stable complex structure} on a smooth manifold $N$ is a fiberwise linear complex structure on the bundle $TN \oplus \R^k$ over $N$, for some $k \geq 0$. The pair $(N,J^S)$ is called a \textit{stably complex manifold}. 
\begin{defn}\label{Defn:Intro-J-folded}
Let $(N,J^S)$ be a stably complex manifold. A $2$-form $\sigma \in \Omega^2(N)$ is said to be \textbf{$J^S$-folded} if there exists a $J^S$-compatible fiberwise linear $2$-form $\tilde{\sigma} \in \Lambda^2 \big((TN \oplus \R^k)^* \big)$ such that
\begin{enumerate}
\item $\sigma = \tilde{\sigma}|_{TN}$, and
\item $\ker \tilde{\sigma} = J^S(\ker \sigma) \cap TN$.
\end{enumerate}
For each $p \in N$, we call the subspace $K_p:=J^S(\ker \sigma_p) \cap T_p N$ the \textbf{complex degeneracy subspace} of $(J^S,\sigma)$ at $p \in N$, and we refer to the collection $K \subseteq TN$ of all such subspaces as the \textbf{complex degeneracy distribution} (note that $K$ need not have constant rank). 
\end{defn}

\begin{defn}
A \textbf{stably folded Hamiltonian manifold} is a triple $(N,J^S,\sigma)$, where $J^S$ is a stable complex structure on $N$ and $\sigma \in \Omega^2(N)$ is a closed $J^S$-folded $2$-form.
\end{defn}
\begin{rmk}
Up to adding or removing a harmless stabilization factor, a K\"{a}hler manifold is simply a stably folded Hamiltonian manifold where $K=0$ and $J^S$ restricts to an integrable complex structure along $TN$.
\end{rmk}

\begin{defn}
Two stably folded Hamiltonian manifolds $(N_i,J^S_i,\sigma_i)$, $i=0,1$, are said to be \textbf{cobordant} (as stably folded Hamiltonian manifolds) if there exists a stably folded Hamiltonian manifold $(W,J^S_W,\sigma_W)$ such that $(W,J^S_W)$ is a stable complex cobordism from $(N_0,J^S_0)$ to $(N_1,J_1^S)$ and such that $\sigma_W$ restricts to $\sigma_i$ on $N_i \subseteq \partial W$, for $i=0,1$. If all manifolds involved are compact, then we denote this relation by
\[
(N_0,J^S_0,\sigma_0) \sim (N_1,J^S_1,\sigma_1).
\]
\end{defn}
\begin{rmk}
\begin{enumerate}
\item  If $(N_0,J^S_0,\sigma_0) \sim (N_1,J^S_1,\sigma_1)$, and there are submanifolds $X_i^{2r} \subseteq N_i$, $i=0,1$ together with a stably folded Hamiltonian cobordism $(W,J^S_W,\sigma_W)$ that restricts to a smooth cobordism $X_W \subseteq W$ with $\partial X_W = -X_0 \sqcup X_1$, then Stokes' theorem immediately implies that
\[
\int_{X_0} \sigma_0^{r} = \int_{X_1} \sigma_1^{r}.
\]
Now suppose that $(N_0^{2n},J_0^S,\sigma_0)$ is a compact K\"{a}hler manifold, with $X_i \subseteq N_i$, $i=0,1$, and $X_W \subseteq W$ as above. If $X_0$ is a \textit{complex} submanifold of $N_0$, then we must have
\[
\int_{X_1} \sigma_1^{\frac{\dim X_1}{2}} \geq 0,
\]
with equality if and only if $X_0 = \emptyset$. A similar remark obtains if instead of supposing that $(N_0^{2n},J_0^S,\sigma_0)$ is K\"{a}hler, we merely suppose that $\sigma_0$ is a symplectic form and $X_0$ is a symplectic submanifold. This observation provides a mechanism for obstructing the possibility of equipping $\mathcal{M}_g(A,J)$ with either a K\"{a}hler or a symplectic structure (in a way that is compatible with the canonical stable complex structure $\tilde{J}^S$).
\item Stably folded Hamiltonian structures and their cobordism theory turn out to be a refinement of Ginzburg-Guillemin-Karshon's notion of Hamiltonian $G$-manifolds and their complex cobordism theory. Simultaneously, they may be also be thought of as a certain generalization of \textit{folded symplectic geometry}, which has been introduced by Cannas da Silva-Guillemin-Woodward in \cite{CdAGW} (see also \cite{CdA} and \cite{CdSGP}). This is the motivation for our choice of terminology.
\end{enumerate}
\end{rmk}
\noindent
The starting point of our study is the observation that a certain natural closed $2$-form
\[
\Omega^{CKP} \in \Omega^2(C^\infty(\Sigma,M)),
\]
originally introduced to study immersed holomorphic curves by Coffey-Kessler-Pelayo in \cite{CKP}, may be extended to all holomorphic curves using Wendl's framework of generalized tangent-normal bundles and the normal Cauchy-Riemann operator, introduced in \cite{Wendl}. We can then show that $\Omega^{CKP}$ descends to a natural closed $2$-form\footnote{if $\mathcal{M}_g(A,J)$ is an orbifold, then $\bar{\Omega}_J$ is a closed $2$-form in the orbifold sense} $\bar{\Omega}_J$ on $\mathcal{M}_g(A,J)$, that is compatible with the canonical stable complex structure $\tilde{J}^S$ in the sense that they give $\mathcal{M}_g(A,J)$ the structure of a stably folded Hamiltonian manifold. For simplicity of presentation\footnote{These restrictions are inessential. We make it mainly in order to streamline presentation and to avoid having to discuss orbi-mathematics. It will be clear to experts that the analogous statements hold when $M$ is non-compact or when $\mathcal{M}_g(A,J)$ is a transversally cut out orbifold.}, we will suppose throughout that $M$ is compact, and we will restrict our attention to the subset $\mathcal{M}_g^*(A,J) \subseteq \mathcal{M}_g(A,J)$ of \textit{somewhere-injective} $J$-holomorphic curves. The advantage to this restriction is that there is a comeagre subset in the space of $\omega$-compatible almost complex structures 
\[
\mathcal{J}_{reg}(M,\omega) \subseteq \mathcal{J}(M,\omega)
\]
such that $\mathcal{M}_g^*(A,J)$ is a smooth manifold of dimension
\[
\delta(g,A):= (n-3)(2-2g)+2 \langle c_1(TM,J),A \rangle
\]
for any $J \in \mathcal{J}_{reg}(M,\omega)$.
\begin{mainthm}\label{MainThm: stable folded ham on total moduli space}
For any $J \in \mathcal{J}_{reg}(M,\omega)$, the triple $(\mathcal{M}^*_g(A,J),\tilde{J}^S,\bar{\Omega}_J)$ is a stably folded Hamiltonian manifold, and there is a comeagre subset $\mathcal{J}_{nd} \subseteq \mathcal{J}_{reg}(M,\omega)$ such that for all $J \in \mathcal{J}_{nd}$, $\bar{\Omega}_J$ is non-degenerate on an open and dense subset of $\mathcal{M}^*_g(A,J)$. Moreover, for any $J_0,J_1 \in \mathcal{J}_{reg}(M,\omega)$, $(\mathcal{M}^*_g(A,J_0),\tilde{J}_0^S,\bar{\Omega}_{J_0})$ and $(\mathcal{M}^*_g(A,J_1),\tilde{J}_1^S,\bar{\Omega}_{J_1})$ are cobordant as stably folded Hamiltonian manifolds.
\end{mainthm}
\begin{rmk}\label{rmk: Thm1 remarks}
\begin{enumerate}
\item If compactness of $\mathcal{M}^*_g(A,J)$ can be guaranteed for generic $J$, then 
\[
(\mathcal{M}^*_g(A,J_0),\tilde{J}_0^S,\bar{\Omega}_{J_0}) \sim (\mathcal{M}^*_g(A,J_1),\tilde{J}_1^S,\bar{\Omega}_{J_1}),
\] 
and in particular cobordant submanifolds of the two moduli spaces have the same induced $\bar{\Omega}_{J_i}$-volume. 
\item In the presence of non-compactness, one must account for the behaviour of $\bar{\Omega}_J$ near the strata appearing in the Gromov compactification $\overline{\mathcal{M}}_g^*(A,J)$. However, if $\mathcal{M}_g^*(A,J)$ is a pseudocycle inside $\overline{\mathcal{M}}_g^*(A,J)$, and generic homotopies between $J_0,J_1 \in \mathcal{J}_{reg}(M,\omega)$ produce pseudocycle cobordisms --- as in the setting of McDuff-Salamon's classic \cite{McDSa}--- then since $\bar{\Omega}_J$ is a closed $2$-form, it may still be integrated over pseudocycles, and so the pairing
\[
\langle [\bar{\Omega}_J]^{\frac{\delta(g,A)}{2}} , [\mathcal{M}^*_g(A,J)] \rangle := \int_{\mathcal{M}^*_g(A,J)} \bar{\Omega}_J^{\frac{\delta(g,A)}{2}}
\]
is well-defined and is still independent of $J$. The problem of controlling the $\bar{\Omega}_J$-volume as $J$ varies is essentially governed by two phenomena: the difficulty of guaranteeing regularity of $J$ for all the relevant moduli spaces simultaneously, and the possible convergence of a sequence of somewhere-injective curves to a multiply covered curve. Owing to the naturality of the CKP form, it is reasonable to expect that even when regularity of $J$ cannot be obtained, the moduli spaces produced by the various so-called ``virtual techniques'' developed by many authors for obtaining well-behaved moduli spaces in such cases \footnote{(see for instance, \cite{RG95,LT98,FO99,HWZ17,MW17,Par16,IP19} for various approaches).} should inherit a reasonable structure analogous to $\bar{\Omega}_J$ in their setting.

\item A convenient hypothesis on $A \in H_2(M,\Z)$ for guaranteeing the necessary compactness is that of \textit{$(g,\omega)$-indecomposability}. Write $\gamma(A)$ for the minimal genus of any closed connected surface $S$ such that there is a continuous map $f: S \rightarrow M$ with $f_*[S]=A$. We say that $A$ is \textbf{$(g,\omega)$-indecomposable} if 
\begin{enumerate}
\item $\gamma(A)=g$,
\item if $A = \sum_{i=1}^k B_i$, for $B_i \in H_2(M,\Z)$, with $\omega(B_i) >0$ for $i=1, \ldots, k$, $k \geq 2$, then
\[
\sum_{i=1}^k \gamma(B_i) > g, \; and
\]
\item for all $d \geq 2$ and all $B \in H_2(M,\Z)$,  $A=dB$ implies
\[
\gamma(B) >  1 + \frac{g-1}{d}.
\]
\end{enumerate} 
This is not a sharp hypothesis, but if $A$  is $(g,\omega)$-indecomposable, then $\mathcal{M}_g^*(A,J)$ is compact for all $J \in \mathcal{J}(M,\omega)$ and all the relevant cobordisms between them are also compact, and we will frequently use this as a shorthand way for assuming the necessary compactness conditions.
\end{enumerate}
\end{rmk}
Any almost complex structure for which $\mathcal{M}_g(A,J)= \emptyset$ is tautologically $(g,A)$-regular. It is an immediate consequence that if $A$ is $(g,\omega)$-indecomposable, and $\mathcal{M}^*_g(A,J_0) = \emptyset$ for some $J_0 \in \mathcal{J}_{reg}(M,\omega)$, then 
\[
Vol_{\bar{\Omega}_J(\mathcal{M}^*_g(A,J_1)) }:=\int_{\mathcal{M}^*_g(A,J_1)} \bar{\Omega}^{\frac{\delta(g,A)}{2}}_{J_1}=0
\] 
for all $J_1 \in \mathcal{J}_{reg}(M,\omega)$. In particular, if non-empty, $(\mathcal{M}^*_g(A,J_1),\bar{\Omega}_{J_1})$ is never a symplectic manifold, nor may $(\mathcal{M}^*_g(A,J_1), \tilde{J}^S,\bar{\Omega}_J)$ be a K\"{a}hler manifold, for any choice of $J_1 \in \mathcal{J}_{reg}(M,\omega)$. Contrariwise, since the $\bar{\Omega}_J$-volume is constant for any choice of $J \in \mathcal{J}_{reg}(M,\omega)$ we obtain the following persistence phenomenon.
\begin{cor}
Suppose that $A \in H_2(M,\Z)$ is $(g,\omega)$-indecomposable. If
\[
Vol_{\bar{\Omega}}\big( \mathcal{M}^*_g(A,J_0) \big) \neq 0
\]
for some $J_0 \in \mathcal{J}_{reg}(M,\omega)$, then $\mathcal{M}^*_g(A,J) \neq \emptyset$ for all $J \in \mathcal{J}(M,\omega)$.

\end{cor}
Thus, if $(\mathcal{M}^*_g(A,J),\tilde{J}^S,\bar{\Omega}_J)$ is stably folded Hamiltonian cobordant to a non-empty symplectic manifold, then $\mathcal{M}^*_g(A,J) \neq \emptyset$ for all $J \in \mathcal{J}(M,\omega)$.

\subsection*{The differential topology of $\bar{\Omega}_J$}
We then turn our attention to the study of the differential topology of the triple $(\mathcal{M}^*_g(A,J),\tilde{J}^S,\bar{\Omega}_J)$. We seek to understand the behaviour of $\ker \bar{\Omega}_{[j,u]}$ as the holomorphic curve $[j,u]$ varies in $\mathcal{M}^*_g(A,J)$. If perturbing $J \in \mathcal{J}(M,\omega)$ could realize arbitrary perturbations of the form $\bar{\Omega}_{[j,u]}$, we would expect the locus of $[j,u]$ with $\dim \ker \bar{\Omega}_{[j,u]} = k$ to generically be a manifold of codimension $\binom{k}{2}$. Perhaps surprisingly, it turns out that this is not possible to achieve in general. The obstruction is precisely encoded in the critical point structure of pseudoholomorphic curves in $(M,J)$.
\\ \\
To make this precise, note that the definition of a $\tilde{J}^S$-folded differential form implies that $\ker \bar{\Omega}_{[j,u]}$ splits as
\[
\ker \bar{\Omega}_{[j,u]} = \mathcal{K}_{[j,u]} \oplus \ker(\bar{\Omega},N_{[j,u]}),
\]
where $\mathcal{K}_{[j,u]}$ is the complex degeneracy subspace of $(\tilde{J}^S,\bar{\Omega}_J)$ at $[j,u]$, and $\ker(\bar{\Omega},N_{[j,u]})$ denotes the kernel of the restriction of $\bar{\Omega}$ to a subspace $N_{[j,u]}$ that satisfies $\tilde{J}^S(N_{[j,u]}) \cap T_{[j,u]} \mathcal{M}_g^*(A,J) = 0$. Consequently, the nullity of $\bar{\Omega}_{[j,u]}$ is always bounded below by $\dim \mathcal{K}_{[j,u]}$. \footnote{We will eventually see that $N_{[j,u]}$ can be taken to be the kernel of the \textit{normal Cauchy-Riemann operator} at $[j,u]$, but the reader will not need this fact in order to understand the remainder of this introduction.}
\\ \\
We therefore first stratify $\mathcal{M}^*_g(A,J)$ into subsets $\mathcal{C}^*_k(J) \subseteq \mathcal{M}^*_g(A,J)$ on which the complex degeneracy distribution $\mathcal{K}$ of $(\tilde{J}^S,\bar{\Omega}_J)$ has constant rank equal to $k \geq 0$. It turns out that $\mathcal{C}^*_k(J)$ is precisely a union of the \textit{iso-critical moduli spaces}
\[
\mathcal{M}^*_g(A,J;\ell_1,\ldots,\ell_m), \; \ell_1, \ldots,  \ell_m \geq 1,
\] 
satisfying $k= 2\sum_{i=1}^m \ell_i$. For $\vl=(\ell_1, \ldots,\ell_m)$, $\mathcal{M}^*_g(A,J;\ell_1,\ldots,\ell_m)$ is defined as the space of $J$-holomorphic maps 
\[
u: (\Sigma,j) \rightarrow (M,J)
\]
with $m$ ordered marked points $(z_1,\ldots,z_m)$, such that $u$ has a critical point of order exactly $\ell_i \geq 1$ at $z_i$, and no other critical points, modulo reparametrization. By convention, we allow $\vl=\emptyset$ and write
\[
\mathcal{M}^*_g(A,J;\emptyset):= \mathcal{M}^*_g(A,J)_{imm}
\]
for the space of immersed curves. The iso-critical moduli spaces have been considered by Wendl\footnote{In fact, Wendl uses the iso-critical moduli spaces as the basis for his analysis of the more involved \textit{iso-symmetric moduli spaces}, which are the real focus of \cite{Wendl23}. We do not consider these iso-symmetric moduli spaces here, but it seems likely that our results should extend suitably to that setting as well.} in his study of transversality and super-rigidity for multiply-covered curves in \cite{Wendl23}, where he shows that there is a comeagre set $\mathcal{J}_{iso}(M,\omega) \subseteq \mathcal{J}_{reg}(M,\omega)$, for which $\mathcal{M}^*_g(A,J;\ell_1,\ldots,\ell_m)$ is a submanifold of $\mathcal{M}^*_g(A,J)$ of codimension $(2n \sum_{i=1}^m \ell_i)- 2m$, for any choice of $J \in \mathcal{J}_{iso}(M,\omega)$. Write $\iota_{\vl}: \mathcal{M}^*_g(A,J;\vl) \rightarrow \mathcal{M}^*_g(A,J)$ for the inclusion map, and $\tilde{J}^S_{\vl}$ for the restriction of $\tilde{J}^S$ to the minimal $\tilde{J}^S$-invariant sub-bundle of $T \mathcal{M}^*_g(A,J) \oplus \R^k$ containing $T \mathcal{M}^*_g(A,J;\vl)$.
\begin{mainthm}
For any $J \in \mathcal{J}_{iso}(M,\omega)$, and any $m \geq 0$ and $\ell_i \geq 1$, the triple $(\mathcal{M}^*_g(A,J;\vl),\tilde{J}_{\vl}^S,\iota^*_{\vl}\bar{\Omega}_J)$ is a stably folded Hamiltonian manifold, and for all $J \in \mathcal{J}_{nd}$, $\iota_{\vl}^*\bar{\Omega}_J$ is non-degenerate on an open and dense set. Moreover, if $J_0, J_1 \in \mathcal{J}_{iso}(M,\omega)$ then 
\[
(\mathcal{M}^*_g(A,J_0;\vl),\tilde{J}_{0,\vl}^S,\iota_{\vl}^*\bar{\Omega}_{J_0}) \qquad and \qquad (\mathcal{M}^*_g(A,J_1;\vl),\tilde{J}_{1,\vl}^S,\iota_{\vl}^*\bar{\Omega}_{J_1})
\]
are cobordant as stably folded Hamiltonian manifolds.
\end{mainthm} 
The compatibility of the ambient and the restricted stably folded structures has the following consequence for the question of whether $\mathcal{M}^*_g(A,J)$ admits a reasonable symplectic form.
\begin{mainthm}\label{MainThm: iso-critical symplectic}
If $J_0 \in \mathcal{J}_{reg}(M,\omega)$ and $\mathcal{M}^*_g(A,J_0)$ admits a $\tilde{J}_0^S$-folded symplectic form representing $[\bar{\Omega}_{J_0}]$, then for every $J_1 \in \mathcal{J}_{iso}$ that is sufficiently close to $J_0$, $\mathcal{M}^*_g(A,J_1)$ admits a $\tilde{J}_1^S$-folded symplectic form for which $\mathcal{M}^*_g(A,J_1;\vl)$ is a symplectic submanifold for every $\vl$. In particular, we must have
\[
\int_{\mathcal{M}^*_g(A,J_1;\vl)} \bar{\Omega}_J^{\frac{\dim \mathcal{M}^*_g(A,J_1;\vl)}{2}} \geq 0,
\]
with equality if and only if $\mathcal{M}^*_g(A,J_1;\vl)= \emptyset$.
\end{mainthm}
The moduli spaces $\mathcal{M}_g^*(A,J;\vl)$ are rarely themselves compact, since in the limit of a sequence of $\vl$-critical curves, some critical points may collide, spontaneously gain order, or new critical points might appear. One might therefore worry that this non-compactness could lead to 
\[
Vol_{\bar{\Omega}}(\mathcal{M}^*_g(A,J;\vl):= \int_{\mathcal{M}^*_g(A,J;\vl)} \bar{\Omega}_J^{\frac{\dim \mathcal{M}^*_g(A,J;\vl)}{2}}
\]
varying throughout a cobordism. Fortunately, this does not occur. Indeed, we can show that for $J \in \mathcal{J}_{iso}(M,\omega)$ the iso-critical moduli spaces are pseudocycles inside of $\mathcal{M}^*_g(A,J)$, and cobordisms between almost complex structures produce cobordisms of pseudocycles. 
\begin{cor}
For any $J_0, J_1 \in \mathcal{J}_{iso}(M,\omega)$ and any $\vl=(\ell_1,\ldots,\ell_m)$, $m \geq 0$,
\[
 Vol_{\bar{\Omega}}(\mathcal{M}^*_g(A,J_0;\vl)) =  Vol_{\bar{\Omega}}(\mathcal{M}^*_g(A,J_1;\vl)
\]
\end{cor}
This has the following interesting consequence: when studying a symplectic manifold $(M,\omega)$, one might reasonably hope to choose an almost complex structure $J \in \mathcal{J}_{reg}(M,\omega)$ such that $\mathcal{M}^*_g(A,J)$ contains as few singular curves as possible, since working with immersed holomorphic curves is often preferable to working with non-immersed ones. The preceding corollary implies that this is not possible unless $Vol_{\bar{\Omega}}(\mathcal{M}^*_g(A,J;\vl)=0$ for all $\vl$, so these volumes may be viewed as a primary obstruction to the elimination of non-immersed curves. In fact, if there is \textit{any} $J_0 \in \mathcal{J}_{reg}(M,\omega)$ such that $(\mathcal{M}^*_g(A,J_0),\tilde{J}_0^S)$ admits a $\tilde{J}_0^S$-folded symplectic form, then this obstruction is sharp; Theorem \ref{MainThm: iso-critical symplectic} implies that if $ Vol_{\bar{\Omega}}(\mathcal{M}^*_g(A,J;\vl))=0$ for some (hence every) $J \in \mathcal{J}_{iso}$, then $\mathcal{M}^*_g(A,J;\vl)$ will be empty as soon as $\mathcal{M}^*_g(A,J)$ admits a $\tilde{J}^S$-folded symplectic form.   
\\ \\
In order to understand the pullback of $\bar{\Omega}_J$ to an iso-critical stratum $\mathcal{M}^*_g(A,J;\vl)$, we must study the tangency of $\mathcal{M}^*_g(A,J;\vl)$ to the distribution $\mathcal{K}_{\vl}:= \mathcal{K}|_{\mathcal{M}^*_g(A,J;\vl)}$. It turns out that along an iso-critical moduli space, $\mathcal{K}_{\vl}$ has a natural sub-bundle $\mathcal{K}_{\vl}^{low}$, of codimension $2m$, which is nowhere tangent to $\mathcal{M}^*_g(A,J;\vl)$. 
\[
\bar{\mathcal{K}}^{top}_{\vl}:= \mathcal{K}_{\vl}/ \mathcal{K}_{\vl}^{low}
\]
is therefore a $2m$-dimensional bundle over $\mathcal{M}^*_g(A,J;\vl)$, such that for any $[j,u] \in \mathcal{M}^*_g(A,J;\vl)$, the projection map
\[
 \mathcal{K}_{\vl} \cap T_{[j,u]} \mathcal{M}^*_g(A,J;\vl) \xrightarrow{q_{\mathcal{K},\vl}} \bar{\mathcal{K}}^{top}
\]
is an injection. It turns out that $\bar{\mathcal{K}}^{top}$ splits naturally into $m$ complex line bundles
\[
\bar{\mathcal{K}}^{top}_{\vl} = \oplus_{i=1}^m \bar{\mathcal{K}}^{top}_{\vl,i},
\]
and so writing
\[
q_{\mathcal{K},\vl}^i: \big(\mathcal{K}_{\vl} \cap T \mathcal{M}^*_g(A,J;\vl) \big) \rightarrow \bar{\mathcal{K}}^{top}_{\vl,i}
\]
to keep track of when tangencies of $\mathcal{K}_{\vl}$ with $\mathcal{M}^*_g(A,J;\vl)$ get projected onto the $i$-th factor, we may define the moduli spaces
\[
\mathcal{F}^*_i(A,J;\vl) := \lbrace [j,u] \in \mathcal{M}^*_g(A,J;\vl): q_{\mathcal{K},\vl}^i \; is \; surjective \; at \; [j,u] \rbrace.
\]
For $I \subseteq \lbrace 1, \ldots, m \rbrace$, we set
\[
\mathcal{F}^*_I(A,J;\vl) := \bigcap_{i \in I} \mathcal{F}^*_i(A,J;\vl).
\]
The space $\mathcal{F}^*_I(A,J;\vl)$ contains the curves where $\mathcal{M}^*_g(A,J;\vl)$ is tangent to $\mathcal{K}_{\vl}$, with this tangency projecting down onto $\bar{\mathcal{K}}^{top}_{\vl,i}$ for each $i \in I$. It turns out that these spaces admit a concrete geometric interpretation; a curve $[j,u] \in \mathcal{M}^*_g(A,J;\vl)$ lies in $\mathcal{F}^*_i(A,J;\vl)$ if and only if $u$ is ``very flat'' near $z_i \in Crit(u)$, in the sense that its (generalized) Gauss map, which sends $z \in \Sigma$ to its generalized tangent space $(T_u)_z$, is constant to $\ell_i$-th order.
\\ \\ 
These spaces are generically stably folded Hamiltonian submanifolds of an appropriate codimension, and one may then seek to understand the pullback of $\bar{\Omega}_J$ to $\mathcal{F}^*_I(A,J;\vl) := \bigcap_{i \in I} \mathcal{F}^*_i(A,J;\vl)$. This once again involves understanding the tangency of such submanifolds to $\mathcal{K}$, and we are led to recursively define for $q \geq 1$,
\[
\mathcal{F}^*_{i,q}(A,J;\vl) := \lbrace [j,u] \in \mathcal{F}^*_{i,q-1}(A,J;\vl):  the \; restriction \; of \; q_{\mathcal{K},\vl}^i \; to \; T_{[j,u]} \mathcal{F}^*_{i,q-1}(A,J;\vl) \; is \; surjective \rbrace,
\]
where we set $\mathcal{F}^*_{i,0}(A,J;\vl):= \mathcal{M}^*_g(A,J;\vl)$, so that $\mathcal{F}^*_{i,1}(A,J;\vl) = \mathcal{F}^*_i(A,J;\vl)$, for any $i=1,\ldots,m$. For a tuple $\vec{q}:=(q_1,\ldots,q_m)$, $q_i \geq 0$, we define
\[
\mathcal{F}^*_{\vec{q}}(A,J;\vl):= \cap_{i=1}^m \mathcal{F}^*_{i,q_i}(A,J;\vl).
\]
These spaces admit a similar interpretation as the spaces $\mathcal{F}^*_{i,q}$ in terms of the flatness of their \textit{$q$-th iterated Gauss maps}, but they also admit a more transparent geometric interpretation. A curve $[j,u] \in \mathcal{M}_g^*(A,J;\vl)$ lies in $\mathcal{F}^*_{i,q}(A,J;\vl)$ if and only if, in local holomorphic coordinates near $z_i \in Crit(u)$, $u$ agrees out to order $(q+1)(\ell+1)-1$ with some $(\ell+1)$-branched map 
\[
v \circ \phi: (\C,i) \rightarrow (M,J),
\] 
where $v: \Sigma \rightarrow M$ is a pseudoholomorphic immersion, and $\phi: \C \rightarrow \C$ is an $(\ell+1)$-branched holomorphic map. Such points are known as \textit{false branch points} in the theory of minimal surfaces (see for instance \cite{MW95}). We show that such spaces are generically stably folded Hamiltonian submanifolds of $\mathcal{M}^*_g(A,J;\vl)$ of the expected codimension, which are stably folded Hamiltonian cobordant for different choices of generic almost complex structures.
\begin{mainthm}\label{MainThm-False-Branching-Moduli}
There is a comeagre set $\mathcal{J}_{false} \subseteq \mathcal{J}_{iso}(M,\omega)$, such that for all  $J \in \mathcal{J}_{false}$, and any $\vec{q}=(q_1,\ldots,q_m)$,
\[
\mathcal{F}^*_{\vec{q}}(A,J;\vl)
\]
is a submanifold of $\mathcal{M}^*_g(A,J;\vl)$ of codimension $2(n-1)\sum_{i=1}^m q_i \ell_i$, and
\[
\big( \mathcal{F}^*_{\vec{q}}(A,J;\vl), \tilde{J}_{\vl,\vec{q}}^S, \iota^*_{\vl,\vec{q}}\bar{\Omega}_J)
\]
is a stably folded Hamiltonian manifold. If $J_0, J_1 \in \mathcal{J}_{false}$ then 
\[
\big( \mathcal{F}^*_{\vec{q}}(A,J_0;\vl), \tilde{J}_{0,\vl,\vec{q}}^S,\iota^*_{\vl,\vec{q}}\bar{\Omega}_{J_0}) \qquad  and \qquad \big( \mathcal{F}^*_{\vec{q}}(A,J_1;\vl), \tilde{J}_{1,\vl,\vec{q}}^S,\iota^*_{\vl,\vec{q}}\bar{\Omega}_{J_1})
\]
are cobordant as stably folded Hamiltonian manifolds. Moreover, the pullback $\iota^*_{\vl,\vec{q}}\bar{\Omega}$ to $\mathcal{F}^*_{\vec{q}}(A,J;\vl)$ is non-degenerate in the complement of a subset of dimension at most $\dim \mathcal{F}^*_{\vec{q}}(A,J;\vl) -1$.
\end{mainthm}
Finally, we turn our attention to understanding the degeneracies of $\bar{\Omega}_J$ that do not lie in the complex degeneracy distribution $\mathcal{K}$. For $[j,u] \in \mathcal{M}^*_g(A,J)$, these are degeneracies of the induced $2$-form on the quotient space $T_{[j,u]} \mathcal{M}^*_g(A,J)/ \mathcal{K}_{[j,u]}$. Since $\mathcal{K}$ has constant rank along $\mathcal{M}^*_g(A,J;\vl)$, we may analyze this one iso-critical stratum at a time. We define the spaces
\[
\mathcal{D}_k^*(A,J;\vl) := \lbrace [j,u] \in \mathcal{M}^*_g(A,J;\vl): \dim \ker(\bar{\Omega}, \frac{T_{[j,u]} \mathcal{M}^*_g(A,J)}{\mathcal{K}_{[j,u]}}) = k \rbrace.
\]
Note that since $\bar{\Omega}$ is a $2$-form, and $\mathcal{M}^*_g(A,J;\vl)$ is always even-dimensional, $\mathcal{D}_k^*(A,J;\vl) = \emptyset$ whenever $k$ is odd.
\\ \\
It turns out that $\frac{T_{[j,u]} \mathcal{M}^*_g(A,J)}{\mathcal{K}_{[j,u]}}$ may be naturally identified with $\ker D^N_u$, where $D^N_u$ is the normal Cauchy-Riemann operator, introduced by Wendl in \cite{Wendl}, and we may use this to show that $\mathcal{D}_k^*(A,J;\vl)$ is generically a submanifold of the expected codimension, which intersects the previous strata transversally.
\begin{mainthm}\label{MainThm-Degen}
There exists a comeagre set  $\mathcal{J}_{deg} \subseteq \mathcal{J}_{false}$, such that for any $J \in \mathcal{J}_{deg}$, and $k \geq 0$, and any $\vl = (\ell_1,\ldots,\ell_m)$, $\ell_i \geq 1$, $\mathcal{D}_k^*(A,J;\vl)$ is a smooth submanifold of $\mathcal{M}^*_g(A,J;\vl)$ of codimension $\binom{k}{2}$. Moreover, for generic $J \in \mathcal{J}(M,\omega)$ and every $\vec{q}=(q_1,\ldots,q_m)$, $q_i \geq 0$, $\mathcal{D}_k^*(A,J;\vl)$ is transverse to $\mathcal{F}^*_{\vec{q}}(A,J;\vl)$.
\end{mainthm}
The analytic tools developed in the course of proving \ref{MainThm-Degen} seem novel, and may be of independent interest in the study of pseudoholomorphic curves and their moduli. In particular, we make use of Wendl's \textit{local Petri condition} from \cite{Wendl23} in order to show, roughly speaking, that at a holomorphic curve $[j,u] \in \mathcal{M}^*_g(A,J)$, the map
\begin{align*}
E_{\vec{z}}: T_{[j,u]} \mathcal{M}^*_g(A,J) &\rightarrow T_{u(z_1)} M \oplus \ldots \oplus T_{u(z_k)} M \\
\xi &\mapsto (\xi(z_1),\ldots,\xi(z_k))
\end{align*}
which evaluates holomorphic vector fields along $u$ at the points $\vec{z}=(z_1,\ldots,z_k)$ may always be taken to be a \textit{generic} element of 
\[
Hom(T_{[j,u]} \mathcal{M}^*_g(A,J), \oplus_{i=1}^k T_{u(z_i)} M),
\]
so that one may always suppose that the point-wise evaluation maps $E_{z_i}:T_{[j,u]} \mathcal{M}^*_g(A,J) \rightarrow T_{u(z_i)} M$ are, eg. of full rank, or that $E_{z_i}^*\omega$ has maximal rank, or the collection of pullback forms 
\[
\lbrace E_{z_1}^* \omega,\ldots,E_{z_k}^*\omega \rbrace 
\]
are maximally linearly independent, etc. In fact, though we do not pursue it here, the technique enables one to pull any stratification of $Hom(T_{[j,u]} \mathcal{M}^*_g(A,J), \oplus_{i=1}^k T_{u(z_i)} M)$ back to $\mathcal{M}^*_g(A,J)$, so that one can gain considerable control on the collective deformations of pseudoholomorphic curves at arbitrarily many points, on every curve in the moduli space. The interested reader is invited to consult Section \ref{SubSubSec-Petri} for more details.
\subsection*{Consequences for K\"{a}hler manifolds}
When $(M,\omega,J)$ is K\"{a}hler, $(\mathcal{M}^*_g(A,J),\tilde{J}^S)$ is naturally a complex manifold. The fact that $\bar{\Omega}_J$ is $\tilde{J}^S$-folded then implies that 
\[
\mathcal{D}^*_k(A,J;\vl) = \emptyset, for \; all \; k \geq 2, \; and \; all \; \vl=(\ell_1,\ldots,\ell_m).
\]
Consequently, $(\mathcal{M}^*_g(A,J),\tilde{J}^S,\bar{\Omega})$ is very nearly a K\"{a}hler manifold, but for the fact that $\ker \bar{\Omega}_J = \mathcal{K}$; $\bar{\Omega}_J$ is automatically symplectic on the (open and dense) locus $\mathcal{M}^*_{g}(A,J)_{imm}$ of immersed simple curves, and the existence of singular $J$-holomorphic curves is the only obstruction to the non-degeneracy of $\bar{\Omega}$ in the integrable case. While inevitable, it turns out that this degeneracy is not so serious, and may be perturbed away; by using the stratification of $\mathcal{M}^*_g(A,J;\vl)$ by the submanifolds $\mathcal{F}^*_{\vec{q}}(A,J;\vl)$ we can construct a (non-canonical) suitable $1$-form $\lambda \in \Omega^1(\mathcal{M}^*_g(A,J))$ such that the perturbation $\tilde{\Omega}_{\lambda}:=\bar{\Omega}_J+ d \lambda$ is symplectic and $\tilde{J}^S$-compatible. It follows that $(\mathcal{M}^*_g(A,J),\tilde{J}^S,\tilde{\Omega}_{\lambda})$ is a K\"{a}hler manifold that is stably folded Hamiltonian cobordant to $(\mathcal{M}^*_g(A,J),\tilde{J}^S,\bar{\Omega}_J)$. Thus, moduli spaces of holomorphic curves in K\"{a}hler manifolds are themselves K\"{a}hler.
\begin{mainthm}\label{MainThm: Kahler moduli}
Let $(M,\omega,J)$ be a K\"{a}hler manifold and suppose that $J$ is $(g,A)$-regular, then for any neighbourhood $U$ of $\mathcal{M}^*_g(A,J) \setminus \mathcal{M}^*_g(A,J)_{imm}$, $(\mathcal{M}^*_g(A,J),\tilde{J})$ admits a K\"{a}hler $2$-form $\bar{\Omega}_{J,U}$ such that $\bar{\Omega}_{J,U} - \bar{\Omega}_J = d \lambda_{U}$, with $\lambda_{U} \in \Omega^1(\mathcal{M}^*_g(A,J))$ supported inside $U$.
\end{mainthm}
\begin{rmk}
The above theorem \textit{does not} assume that $J \in \mathcal{J}_{false}$ nor $J \in \mathcal{J}_{iso}$, merely $(g,A)$-regularity of $J$. It turns out that this is sufficient when $\tilde{J}^S$ restricts to a genuine complex structure on $\mathcal{M}^*_g(A,J)$, since in this case, the iso-critical and false-branching moduli spaces are then complex analytic subspaces of $(\mathcal{M}^*_g(A,J),\tilde{J}^S)$, and this is good enough for our purposes. 
\end{rmk}
Together with the fact that all of the strata $\mathcal{F}^*_{\vl,\vec{q}}:=\mathcal{F}^*_{\vec{q}}(A,J;\vl)$ are pseudocycles, Theorems \ref{MainThm: iso-critical symplectic} and \ref{MainThm: Kahler moduli} imply the following.\footnote{Recall that we allow $\vec{q}=\vec{0}$ and write $\mathcal{F}^*_{\vec{0}}(A,J;\vl):= \mathcal{M}^*_g(A,J;\vl)$, so that this discussion also pertains to the iso-critical moduli spaces.}
\begin{cor}
Let $(M,\omega,J_0)$ be a K\"{a}hler manifold, and $A \in H_2(M,\Z)$. Suppose that $J_0$ is $A$-regular, and that $\mathcal{M}^*_g(A,J)$ is compact for all $J \in \mathcal{J}(M,\omega)$. For any $\vl=(\ell_1,\ldots,\ell_m)$, $\ell_i \geq 1$ and any $\vec{q}=(q_1,\ldots,q_m)$, $q_i \geq 0$, if $\mathcal{F}^*_{\vec{q}}(A,J;\vl)$ is also compact for all $J \in \mathcal{J}(M,\omega)$, then for any $A$-regular $J \in \mathcal{J}(M,\omega)$
\[
\int_{\mathcal{F}^*_{\vec{q}}(A,J;\vl)} \bar{\Omega}^{\frac{\dim \mathcal{F}^*_{\vec{q}}(A,J;\vl)}{2}} \geq 0,
\]
with equality if and only if $\mathcal{F}^*_{\vec{q}}(A,J_0;\vl) = \emptyset$.
\end{cor}
In particular, if for some $\vec{q} \succeq \vec{0}$ the $\bar{\Omega}_J$-volume of $\mathcal{F}^*_{\vec{q}}(A,J;\vl)$ is strictly negative, then $(M,\omega)$ does not admit any $A$-regular K\"{a}hler structure.

\subsection*{Moment maps on moduli spaces of Hamiltonian $G$-manifolds}
To close this introduction, we discuss some additional structure that appears on $\mathcal{M}^*_g(A,J)$ when $(M,\omega)$ admits a Hamiltonian group action, and take the opportunity to remark on the connection between this article's notion of ``stably folded Hamiltonian manifolds'' and Ginzburg-Guillemin-Karshon's notion of Hamiltonian $G$-manifolds.  
\\ \\
In \cite{GGK}, Ginzburg-Guillemin-Karshon develop the notion of Hamiltonian $G$-manifolds and their cobordism theory. They define a \textbf{Hamiltonian $G$-manifold} to be a triple $(N,\sigma,\Phi)$, where $N$ is an oriented manifold equipped with a $G$-action, $\sigma$ is a closed (possibly degenerate) $G$-invariant $2$-form, and $\Phi:N \rightarrow \mathfrak{g}^*$ is a moment map (see Section \ref{Sec: Hamiltonian G actions} for details). Thus, if $(N,J^S,\sigma)$ is a stably folded Hamiltonian manifold, then forgetting the stable complex structure and appending the trivial moment map $\Phi_{triv} \equiv 0$ makes $(N,\sigma,\Phi_{triv})$ into a Hamiltonian $G$-manifold, with $G= \mathds{1}$ the trivial group. Consequently, Theorem \ref{MainThm: stable folded ham on total moduli space} implies that $(\mathcal{M}^*_g(A,J),\bar{\Omega}_J)$ is generically a Hamiltonian manifold with trivial group action in the sense of Ginzburg-Guillemin-Karshon.
\\ \\
In fact, it turns out that more is true; if a symplectic manifold $(M,\omega)$ admits a $G$-action by symplectomorphisms $\phi_g \in Symp(M,\omega)$ that equips it with the structure of a Hamiltonian $G$-manifold $(M,\omega,\Phi)$, and $J \in \mathcal{J}(M,\omega)$ is $G$-invariant \footnote{If $G$ is compact, such almost complex structures always exist, though they may not be regular}, then there is an induced action of $G$ on the locus of regular somewhere-injective curves
\begin{align*}
G \times \mathcal{M}^*_g(A,J)_{reg} &\rightarrow \mathcal{M}^*_g(A,J)_{reg} \\
(g,[j,u]) &\mapsto [j,\phi_g \circ u].
\end{align*}
It turns out that $\bar{\Omega}_J$ is invariant under this action, and moreover, the moment map $\Phi$ induces a moment map $\bar{\Phi}$ for this induced action, and we obtain in a natural way the following theorem.
\begin{mainthm}\label{MainThm-G-action}
Let $(M,\omega,\Phi)$ be a Hamiltonian $G$-manifold and let $J \in \mathcal{J}(M,\omega)$. If $J$ is $G$-invariant, then
\[
(\mathcal{M}^*_g(A,J)_{reg},\bar{\Omega}_J, \bar{\Phi})
\]
is a Hamiltonian $G$-manifold. 
\end{mainthm}
Moreover, if $J_0, J_1 \in \mathcal{J}_{reg}(M,\omega)$ are $G$-invariant, and there exists a parametrically regular $G$-invariant homotopy between them (these do not always exist, in contrast with the situation when $G=\mathrm{1}$), then we obtain an induced almost complex cobordism of Hamiltonian $G$-manifolds between $(\mathcal{M}^*_g(A,J_0),\bar{\Omega}_{J_0}, \bar{\Phi}_0)$ and $(\mathcal{M}^*_g(A,J_1),\bar{\Omega}_{J_1}, \bar{\Phi}_1)$, to which the theory of Ginzburg-Guillemin-Karshon may then be applied. Of course, similar remarks apply to the submanifolds $\mathcal{M}^*_g(A,J;\vl)$ and $\mathcal{F}^*_{\vec{q}}(A,J;\vl)$. It would presumably be generative to study this situation further, though we make no attempt to undertake this task here.

\subsection{Structure of this paper}
\begin{itemize}
\item  Section \ref{Sec-Setting} lays out some recurring notation and conventions. 

\item Section \ref{Sec-Cauchy-Riemann-And-Normal-Splitting} recalls the necessary material pertaining to to generalized tangent-normal splitting and Wendl's analytic approach to the normal Cauchy-Riemann operator from \cite{Wendl}. 

\item Section \ref{Sec-CKP} develops the relationship between the CKP form and the generalized tangent-normal splitting, proving the existence of the descended form $\bar{\Omega}_J$ asserted in Theorem \ref{MainThm: stable folded ham on total moduli space} in subsection \ref{SubSec-Descent-of-Form}. The behaviour of $\bar{\Omega}_J$ in the presence of a Hamiltonian $G$-action on the underlying manifold is taken up, and Theorem \ref{MainThm-G-action} is proved in subsection \ref{Sec: Hamiltonian G actions}. 
\item Section \ref{Sec: Stable folded Ham} introduces the notion of \textit{stably folded Hamiltonian manifolds} and their cobordisms. Subsection \ref{Subsection: Compatibility} explains how Fredholm theory in the presence of a natural semi-positive Hermitian structure gives rise to stably folded Hamiltonian structures and develops the necessary tools for equipping moduli spaces with them. 
\item Section \ref{Sec: Stratifications} studies the natural stratifications of $\mathcal{M}^*_g(A,J)$ induced by $\bar{\Omega}_J$; subsection \ref{SubSec-Iso-Critical} studies the isocritical stratification, the complex degeneracy bundle $\mathcal{K}$ is studied in subsection \ref{SubSubSec-the-bundle-K}, and its tangency to the isocritical moduli spaces is studied in subsection \ref{SubSec-Tangent-Degen}. Higher tangencies, their relationship to iterated generalized Gauss maps, and the characterization of the higher tangency loci $\mathcal{F}^*_{\vec{q}}(A,J;\vl)$ as consisting of curves having false branching behaviour to a prescribed order is carried out in subsection \ref{Sec:Higher tangencies}. Section \ref{SubSubSec-Degen-Strata} studies the normal degeneracy strata $\mathcal{D}_k^*(A,J;\vl)$; subsection \ref{SubSubSec-Petri} shows how the fact that Cauchy-Riemann operators generically satisfy the local Petri condition can be used to control the pointwise behaviour of holomorphic vector fields at generic collections of points, while subsection \ref{SubSubSec-Degen-Strata} proves Theorem \ref{MainThm-Degen}. 
\item Section \ref{Sec-Kahler} lays out some immediate consequences for K\"{a}hler manifolds, proving Theorem \ref{MainThm: Kahler moduli}.
\end{itemize}
\subsection*{Acknowledgements}
The author would like to thank Fran\c{c}ois Lalonde and Martin Pinsonnault for the stimulating discussions involving the topology of moduli spaces which gave rise to this project, and which brought the article \cite{CKP} to the author's attention. Thanks are also due to Leonardo Masci, whose comments on various analytic details proved very helpful at multiple junctures of this project, and to Vincent Humili\`{e}re who suggested that an embryonic version of this paper might be worth writing up. The author is very grateful to both the Institut de math\'{e}matiques de Jussieu — Paris Rive Gauche (IMJ-PRG) and the Centre de Recherches Math\'{e}matiques (CRM) for hosting the author while the research and writing of this manuscript was being carried out. This work was paritally supported by the Fonds de recherche du Québec – Nature et technologies, Grant \# 352178, as well as by funds from the CRM and the Fondation Courtois.

\section*{AI declaration}
Artificial intelligence was not used in the research or production of this manuscript.

\section{Setting and notation}\label{Sec-Setting}
\begin{enumerate}
\item $\Sigma$ is a closed oriented surface.
\item $\mathcal{J}(\Sigma)$ denotes the space of complex structures on $\Sigma$ that induce the given orientation.
\item $(M^{2n},\omega)$ is a symplectic manifold of dimension $2n$.
\item $\mathcal{J}(M,\omega)$ denotes the space of $\omega$-compatible almost complex structures on $M$.
\item We will frequently act as though $\mathcal{J}(M,\omega)$ is a Banach manifold, even though it is only a Fr\'{e}chet manifold. Strictly speaking, we should pass to an appropriate Banach space completion of $\mathcal{J}(M,\omega)$ before making arguments requiring the implicit function theorem, but this can be onerous to signal and can risk distracting from the main line of ideas. As a concession, we will occasionally write $\mathcal{J}_{\epsilon}$ to denote such a completion --- this denotes $\mathcal{J}(M,\omega)$ with the $C_{\epsilon}$-topology (see \cite{Fl88}, section 5), with some sequence $(\epsilon_n)_{n \geq 0}$ chosen to converge to $0$ sufficiently quickly so that any vector fields $Y \in T \mathcal{J}(M,\omega)$ appearing in the argument also lie in $T \mathcal{J}_{\epsilon}$. See pp.68-71 of \cite{Wendl23} for a more rigorous discussion of this point.
\item $\mathcal{B}=W^{k,p}(\Sigma,M)$ ($k, p \geq 1$, $kp >2$). When evaluating $r$-jets, we take $(k-r)p>2$ so that $\mathcal{B}$ embeds continuously into $C^r(\Sigma,M)$, and increase $k$ as needed for the differentiability of the jet evaluation map.
\item Given $J \in \mathcal{J}(M,\omega)$, $\tilde{J}$ is the induced complex structure on $W^{k,p}(\Sigma,M)$ given by $(\tilde{J}\cdot \xi)(z):= (J_{u(z)} \xi(z))$ for $\xi \in T_u W^{k,p}(\Sigma,M) = \Gamma^{k,p}(u^*TM)$.
\item $\mathcal{E}=\mathcal{E}^J$ is the total space of the Banach vector bundle $\mathcal{E} \rightarrow \mathcal{J}(\Sigma) \times \mathcal{B}$ with fiber \\ $\Gamma^{k-1,p}(\overline{Hom}_{\C}((T \Sigma,j),(u^*TM,J)))$ over $(j,u)$.
\item $C_m(\Sigma)$, the $m$-fold configuration space of $\Sigma$.
\item For $m \in \N$, we write $[m] := \lbrace 1,2,\ldots,m \rbrace$.
\end{enumerate}

\section{The Cauchy-Riemann operator relative to the generalized tangent-normal splitting}\label{Sec-Cauchy-Riemann-And-Normal-Splitting}

\subsection{Preliminaries on the moduli spaces involved}
Fix $J \in \mathcal{J}(M,\omega)$. Fix $k \geq 1$, $p \in (1,\infty)$ such that $kp >2$. Let $\mathcal{B}=W^{k,p}(\Sigma,M)$, $\mathcal{E}=\mathcal{E}^J$ be the total space of the Banach vector bundle $\mathcal{E} \rightarrow \mathcal{J}(\Sigma) \times \mathcal{B}$ with fiber $\Gamma^{k-1,p}(\overline{Hom}_{\C}((T \Sigma,j),(u^*TM,J)))$ over $(j,u)$. The \textbf{nonlinear \textbf{$(j,J)$}-Cauchy-Riemann operator} is the section
\begin{align*}
\overline{\partial}_{(j,J)}: \mathcal{B} &\rightarrow \mathcal{E}^J \\
u &\mapsto du + J \circ du \circ j.
\end{align*}
Permitting $j$ to vary defines the \textbf{nonlinear \textbf{$J$}-Cauchy-Riemann operator} 
\begin{align*}
\overline{\partial}_J: \mathcal{J}(\Sigma) \times \mathcal{B} &\rightarrow \mathcal{E}^J \\
(j,u) &\mapsto du + J \circ du \circ j.
\end{align*}
One frequently wants to vary the almost complex structure $J$ inside (some Banach space completion of) $\mathcal{J}(M,\omega)$. The \textbf{universal nonlinear Cauchy-Riemann operator} is the section
\begin{align*}
\overline{\partial}: \mathcal{J}(\Sigma) \times \mathcal{B} \times \mathcal{J}(M,\omega) &\rightarrow \mathcal{E} \\
(j,u,J) &\mapsto \overline{\partial}_J(j,u)
\end{align*}

\begin{defn}
The \textbf{index} of a pseudoholomorphic map $(j,u) \in \bar{\partial}_J^{-1}(0)$ is
\[
ind(u) := (n-3)(2-2g) + 2 \langle c_1(TM,J), u_*[\Sigma] \rangle
\]
\end{defn}

Let $\Sigma$ be a closed oriented surface and $\mathcal{J}(\Sigma)$ the space of complex structures on $\Sigma$ inducing the given orientation. Let $\Gamma \subset \Sigma$ be a finite set of points. Let $Diff(\Sigma,\Gamma)$ denote the group of diffeomorphisms of $\Sigma$ fixing $\Gamma$ pointwise and let $Diff_0(\Sigma,\Gamma)$ denote its identity component. $Diff_0(\Sigma,\Gamma)$ acts on $\mathcal{J}(\Sigma)$ via 
\[
\phi \cdot j := \phi^*j, \; (\phi,j) \in Diff_0(\Sigma,\Gamma) \times \mathcal{J}(\Sigma)
\]
and the quotient
\[
\mathcal{T}(\Sigma,\Gamma) := \mathcal{J}(\Sigma)/Diff_0(\Sigma,\Gamma)
\]
is the \textit{Teichm\"{u}ller space} of $\Sigma \setminus \Gamma$. It is a smooth finite-dimensional manifold.

\begin{defn}
By definition,
\begin{align*}
\mathcal{M}_g(J)&:= \bar{\partial}_J^{-1}(0)/Diff_+(\Sigma), \quad \mathcal{M}_g(A;J):= \lbrace [j,u] \in \mathcal{M}_g(J): u_*[\Sigma]=A \rbrace \\
\mathcal{M}_g(\mathcal{J})&:= \bar{\partial}^{-1}(0)/Diff_+(\Sigma), \quad \mathcal{M}_g(A;\mathcal{J}):= \lbrace [j,u,J] \in \mathcal{M}_g(\mathcal{J}): u_*[\Sigma]=A \rbrace,
\end{align*}
where in the second line, we understand $\mathcal{J}(M,\omega)$ to be acted upon trivially by $Diff_+(\Sigma)$.
\end{defn}

For $p >2$, define the space 
\[
W^{1,p}(T \Sigma,\Gamma):= \lbrace v \in W^{1,p}(T \Sigma) : v(z) =0, \; for \; z \in \Gamma \rbrace, 
\]
and write
\[
D^\Sigma_{\Gamma}: W^{1,p}(T \Sigma,\Gamma) \rightarrow L^p(\overline{End}_{\C}(T\Sigma))
\]
for the restriction of the standard linear Cauchy-Riemann operator on $W^{1,p}(T\Sigma)$ to $W^{1,p}(T \Sigma,\Gamma)$. Recall that for any $j \in \mathcal{J}(\Sigma)$,
\[
T_j \mathcal{J}(\Sigma) = L^p(\overline{End}_{\C}(T\Sigma))
\]
and for any $(\Sigma,\Gamma)$, $\dim \coker D^\Sigma_\Gamma = \dim \mathcal{T}(\Sigma,\Gamma)$.

\begin{defn}
Fix an open neighbourhood $U \subset \Sigma$ of $\Gamma$. For $j \in \mathcal{J}(\Sigma)$, a \textit{Teichm\"{u}ller slice through} $j$ (adapted to $U$) is a smooth $\dim \mathcal{T}(\Sigma)$-dimensional submanifold $\mathcal{T} \subset \mathcal{J}(\Sigma)$ containing $j$ such that
\begin{enumerate}
\item $j' = j$ on $U$, and
\item  $L^p(\overline{End}_{\C}(T\Sigma))= T_j \mathcal{T} \oplus im(D^\Sigma_\Gamma).
$
\end{enumerate}
\end{defn}
\begin{defn}
$[j,u] \in \mathcal{M}_{g}(J)$ is \textbf{regular} if there exists a Teichm\"uller slice $\mathcal{T}$ through $j$ such that the operator 
\begin{align*}
(D \bar{\partial}_J)_{(j,u)} : T_j \mathcal{T} \oplus T_u \mathcal{B}^{k,p}  &\rightarrow \mathcal{E}_{j,u}^{k-1,p}
\end{align*}
is surjective.
\end{defn}
Note that the surjectivity of $(D \bar{\partial}_J)_{(j,u)}$ is independent both of our choice of representative $(j,u)$ of $[j,u]$, and of our choice of Teichm\"{u}ller slice through $j$ (see Remark 3.10 and Lemma 3.11 in \cite{Wendl}). So regularity is a property of the curve $[j,u]$ itself.
\\ \\
$\mathcal{J}(\Sigma)$ carries a natural complex structure given by $\mathbb{I}_j(A):=j \circ A$, for $A \in T_j \mathcal{J}(\Sigma)$. It will be useful to remark that we can always choose an $Aut(\Sigma,\Gamma,j)$-equivariant Teichm\"{u}ller slice that respects this action.
\begin{prop}
For any $(\Sigma,\Gamma)$ and any $j \in \mathcal{J}(\Sigma)$, there exists a Teichm\"{u}ller slice through $j$ that is invariant under the pullback action of $Aut(\Sigma,\Gamma,j)$, and such that $T_j \mathcal{T}$ is $\mathbb{I}$ invariant.
\end{prop}
\begin{proof}
In the case where $(\Sigma,\Gamma)$ is stable, the point is simply to remark that since $\im D^\Sigma_\Gamma$ is obviously $\mathbb{I}_j$-invariant, Wendl's construction in \cite{Wendl} (proving Lemma 3.3 there), can easily be made to respect the complex structure by starting with a $\mathbb{I}$-invariant $L^2$-metric at the outset, before averaging over the action of $G$. In the two unstable cases where $\mathcal{T}(\Sigma,\Gamma)$ is non-trivial, the global Teichm\"{u}ller slices presented by Wendl on p.368 (\textit{ibid}) are $\mathbb{I}$-invariant by inspection.
\end{proof}

Remark that we may view the holomorphic vector fields $\mathfrak{aut}(\Sigma,j)$ as a subspace of $T_j \mathcal{T} \oplus T_u W^{k,p}(\Sigma,M)$ via the embedding $X \mapsto (0,du(X))$, for $X \in \mathfrak{aut}(\Sigma,j)$. We will frequently not distinguish between $\mathfrak{aut}(\Sigma,j)$ and its image under this embedding. This makes it sensible to write $\mathfrak{aut}(\Sigma,j) \subseteq \ker (D\bar{\partial}_J)_{(j,u)}$. Given $(j,u) \in \bar{\partial}_J^{-1}(0)$, denote
\[
Aut(u,j) := \lbrace \phi \in Aut(\Sigma,j): u \circ \phi = u \rbrace.
\]
We have the following folk theorem (cf. Theorem 0 of \cite{Wendl})
\begin{thm}
Let $[j,u] \in \mathcal{M}_g(J)$ be a non-constant pseudo-holomorphic curve. If $[j,u]$ is regular, then a neighbourhood of $[j,u]$ in $\mathcal{M}_g(\Sigma)$ admits the structure of a smooth orbifold of dimension $ind(u)$ with isotropy group $Aut(u,j)$ at $[j,u]$, and there is a natural isomorphism
\[
T_{[j,u]} \mathcal{M}_g(J) \simeq \frac{\ker (D\bar{\partial}_J)_{(j,u)}}{\mathfrak{aut}(\Sigma,j)}
\]
\end{thm}

\begin{defn}
Let $A \in H_2(M;\Z)$. $J$ is $A$-regular if every $[j,u]$ is regular in $\mathcal{M}(A;J)$.
\end{defn}

\subsection{The generalized tangent-normal splitting}
We begin with the observation that the linearized Cauchy--Riemann operator along $u$ induces a natural holomorphic structure on $u^*TM$. Equivalently, the differential
\[
du\in \Omega^{1}(\Sigma,u^*TM)
\]
may be regarded as a holomorphic section of the bundle
\[
\Hom_{\C}(T\Sigma,u^*TM),
\]
when equipped with the holomorphic structure induced by the complex linear part of $D_u$. This remains true even when $u$ has critical points. As a consequence, the image of $du$ extends canonically across the critical set to a rank-one complex subbundle of $u^*TM$.
\begin{prop}\label{prop:generalized-tangent-bundle}
Let $u:(\Sigma,j)\to (M,J)$ be a pseudoholomorphic curve. Then there exists a complex line subbundle
\[
T_u\subseteq u^*TM
\]
such that:
\begin{enumerate}
\item On the complement of the critical set $Crit(u)$, one has
\[
(T_u)_z = du_z(T_z\Sigma)\subseteq T_{u(z)}M.
\]
\item Near $Crit(u)$, $T_u$ depends only on the germ of $u$ on $Crit(u)$, and extends smoothly across $Crit(u)$.
\end{enumerate}

\end{prop}
It is convenient to have a local model for $T_u$ near critical points. Given any critical point $z_0\in \Sigma$, after choosing a local holomorphic coordinate centered at $z_0$ and a local holomorphic trivialization of $\Hom_{\C}(T\Sigma,u^*TM)$, one may write
\begin{align}\label{Eq: Crit point local model}
du_{loc}(w)= w^k F(w) dw
\end{align}
for some integer $k\geq 1$ and a holomorphic map $F: \C \rightarrow \C^n$, such that $F(0) \neq 0$. The complex line spanned by $F(w)$ then extends the image of $du$ smoothly across $z_0$.
 
\begin{defn}
We write
\[
ord(du;z_0) = k
\]
for the integer $k$ appearing in \ref{Eq: Crit point local model} above. This is the \textbf{order} of $du$ at $z_0$. 
\end{defn}
Since $du \in \Gamma(Hom_{\C}(T\Sigma,u^*TM))$ is holomorphic, its zeroes are isolated and $ord(du;z)$ is strictly positive for all $z \in Crit(u)$. We write 
\[
Z(du):= \sum_{z \in Crit(u)} ord(du;z).
\]

\begin{defn}[Generalized tangent and normal bundles]
We call the bundle $T_u$ attested to in the preceding proposition the \emph{generalized tangent bundle} of $u$. We define the \textbf{generalized normal bundle} $N_u:= (T_u)^\omega$. 
\end{defn}
Remark that since $T_u$ is $J$-invariant and $J$ is $\omega$-compatible, $N_u$ is also $J$-invariant. For $\phi \in Diff(\Sigma)$, let us write 
\begin{align*}
\Phi_{\phi}: W^{k,p}(\Sigma,M) &\rightarrow W^{k,p}(\Sigma,M) \\
f &\mapsto f \circ \phi
\end{align*}
for the action of $\phi$ on $W^{k,p}(\Sigma,M)$. Note that for $\xi \in T_f W^{k,p}(\Sigma,M) = \Gamma^{k,p}(f^*TM)$,
\[
(D\Phi_{\phi})_f \xi = \xi \circ \phi \in  T_{f \circ \phi} W^{k,p}(\Sigma,M).
\]
The following proposition certifying the naturality of these generalized bundles is an easy exercise.
\begin{prop}\label{Prop-Generalized-Bundles-Functiorial}
Let $u: (\Sigma,j) \rightarrow (M,J)$ be a non-constant pseudoholomorphic curve. For any $\phi \in Diff(\Sigma)$, $z \in \Sigma$
\begin{align*}
(T_{u \circ \phi})_z = (T_u)_{\phi(z)} = (D\Phi_{\phi})_u(T_u)_z, \; and \\
(N_{u \circ \phi})_z = (N_u)_{\phi(z)} = (D\Phi_{\phi})_u(N_u)_z
\end{align*}
\end{prop}
For $(j,u) \in \bar{\partial}_J^{-1}(0)$, we may use the splitting $u^*TM = T_u \oplus N_u$ in order to decompose the linearized Cauchy-Riemann operator
\begin{align*}
D_{u}=(D\bar{\partial}_{j,J})_u:
W^{k,p}(\Sigma,T_u) \oplus W^{k,p}(\Sigma,N_u)  &\rightarrow  \Gamma^{k-1,p}(\overline{Hom}_{\C}(T\Sigma,T_u))\oplus  \Gamma^{k-1,p}(\overline{Hom}_{\C}(T\Sigma,N_u))
\end{align*}
as
\[
D_{u}\bar{\partial}_J = \begin{pmatrix}
D^T_{u} & D^{NT}_{u} \\
D^{TN}_{u} & D^N_{u}
\end{pmatrix}
\]

\begin{defn}
The operator 
\[
D_u^N : W^{k,p}(\Sigma,N_u)  \rightarrow   \Gamma^{k-1,p}(\overline{Hom}_{\C}(T\Sigma,N_u))
\]
defined above is called the \textbf{normal Cauchy-Riemann operator} of $(j,u)$.
\end{defn}

\begin{defn}
At any $(j,u) \in \bar{\partial}_J^{-1}(0)$, if we fix a Teichm\"{u}ller slice $\mathcal{T}$ through $j$, we obtain the operator
\begin{align*}
G^\mathcal{T}_u + D_u^T : T_j \mathcal{T} \oplus \Gamma^{k,p}(T_u) &\rightarrow \Gamma^{k-1,p}(\overline{Hom}_\C(T \Sigma,T_u)) \\
(y,X) &\mapsto J \circ du \circ y + D_u^TX.
\end{align*}
Since a Teichm\"{u}ller slice is essentially just a way to obtain a subspace of $T_j \mathcal{J}(\sigma)$ that is transverse to the tangent space of the $Diff_+(\Sigma)$-orbit through $j$, and our interest lies in phenomena that are invariant under this action, it will mostly be harmless to forget about the dependence of $G^{\mathcal{T}}_u=G_u$ on $\mathcal{T}$. We will only recall it when necessary. 

\end{defn}

The following theorem distills some important facts from Theorem 3 of \cite{Wendl}.
\begin{thm}[cf. Theorem 3 from \cite{Wendl}]\label{Thm: Wendl Theorem 3}
Let $(j,u)$ be a nonconstant $J$-holomorphic map. If $\mathcal{T}$ is any Teichm\"{u}ller slice through $j$, then we have an exact sequence
\[
\begin{tikzcd}
0 \arrow[r]
  & \ker (G^{\mathcal{T}} + D^T_u) \arrow[r]
  & \ker D \bar{\partial}_J(j,u) \arrow[r, "\pi^N"]
  & \ker D_u^N \arrow[r]
  & 0,
\end{tikzcd}
\]
where $\pi^N : T_j \mathcal{T} \oplus \Gamma^{k,p}(u^*TM) \rightarrow \Gamma^{k,p}(N_u)$ denotes projection to the normal bundle. Moreover $\dim \ker (G^{\mathcal{T}} + D^T_u) = 2Z(du) + \dim Aut(\Sigma,j)$.
\end{thm}
It is not hard to see that for any Teichm\"{u}ller slice $\mathcal{T}$ through $j$, $\mathfrak{aut}(\Sigma,j) \subseteq \ker (G^\mathcal{T} + D_u^T) $ and so we have 
\begin{cor}\label{Cor: K_u is well-defined}
Let $(j,u)$ be a nonconstant $J$-holomorphic map. If $\mathcal{T}$ is any Teichm\"{u}ller slice $\mathcal{T}$ through $j$, then we have an exact sequence
\[
\begin{tikzcd}
0 \arrow[r]
  & \frac{\ker (G^{\mathcal{T}} + D^T_u)}{\mathfrak{aut}(\Sigma,j)} \arrow[r]
  & \frac{\ker D \bar{\partial}_J(j,u)}{\mathfrak{aut}(\Sigma,j)} \arrow[r, "\pi^{N_u}"]
  & \ker D_u^N \arrow[r]
  & 0.
\end{tikzcd}
\]
If $J \in \mathcal{J}(M,\omega)$ is $A$-regular for $A \in H_2(M,;Z)$, then for every $[j,u] \in \mathcal{M}_g(A,J)$, we have the exact sequence
\[
\begin{tikzcd}
0 \arrow[r]
  & \frac{\ker (G^{\mathcal{T}} + D^T_u)}{\mathfrak{aut}(\Sigma,j)} \arrow[r]
  & T_{[j,u]} \mathcal{M}_g(A,J) \arrow[r, "\bar{\pi}^{N_u}"]
  & \ker D_u^N \arrow[r]
  & 0.
\end{tikzcd}
\]
\end{cor}
\begin{rmk}
Note that the above exact sequence evidences that $\frac{\ker (G^{\mathcal{T}} + D^T_u)}{\mathfrak{aut}(\Sigma,j)} = \ker \bar{\pi}^{N_u}$, which implies that $\frac{\ker (G^{\mathcal{T}} + D^T_u)}{\mathfrak{aut}(\Sigma,j)}$ is independent of the Teichm\"{u}ller slice used to define it.
\end{rmk}
Remark that given $J \in \mathcal{J}(M,\omega)$, $\mathcal{J}(\Sigma) \times W^{k,p}(\Sigma,M)$ carries the almost complex structure $\mathbb{I} \oplus \tilde{J}(y,\xi) := \mathbb{I}(y) + \tilde{J}\xi$.
\begin{prop}\label{Prop: K is a complex invariant bundle}
For any Teichm\"{u}ller slice $\mathcal{T}$ through $j$, $\frac{\ker (G^{\mathcal{T}} + D^T_u)}{\mathfrak{aut}(\Sigma,j)}$ is $\mathbb{I} \oplus \tilde{J}$-invariant.
\end{prop}
\begin{proof}
Recall that $\mathfrak{aut}(\Sigma,j) = \lbrace (0,du(X)) \in \ker D \bar{\partial}_J(j,u) : \mathcal{L}_{X} j =0 \rbrace$. This is obviously $(\mathbb{I} \oplus \tilde{J})$-invariant, since if $X \in \Gamma(T\Sigma)$ satisfies $\mathcal{L}_X j =0$, then $\mathcal{L}_{jX} j=0$, and $du(jX) = J du(X)$, so $(0,J du(X)) \in \mathfrak{aut}(\Sigma,j)$. So it suffices to show that $\ker (G^{\mathcal{T}} + D^T_u)$ is $\mathbb{I} \oplus \tilde{J}$-invariant for some choice of Teichm\"{u}ller slice (since by the preceding remark, $\frac{\ker (G^{\mathcal{T}} + D^T_u)}{\mathfrak{aut}(\Sigma,j)}$ is independent of the choice of the slice). Thus, we are free to choose a $\mathbb{I}$-invariant Teichm\"{u}ller slice $\mathcal{T}$ through $j$. Then, 
if $[y,X] \in \mathcal{K}_{[j,u]}$, then $X \in W^{k,p}(T_u)$, and so $JX \in W^{k,p}(T_u)$ by $J$-invariance of $T_u$. By hypothesis,
\[
G^\mathcal{T} y + D^T_u X = 0,
\]
and 
\[
D^T_u JX = D^T_u J du(X_\Sigma) = D^T_u du( j X_{\Sigma}) = du( D^\Sigma_d j  X_{\Sigma}) = du( j D^\Sigma_d  X_{\Sigma}) = Jdu (D^\Sigma_d  X_{\Sigma}) = J D^T_u(X).
\] 
Consequently, 
\[
G^\mathcal{T} jy + D^T_u JX = J G^\mathcal{T} y + J D^T_u X = - JD^T_u X + JD^T_u X  =0,
\]
so $(jy,JX) \in \ker (G^\mathcal{T} + D^T_u)$, and so $[jy,JX] \in \mathcal{K}_{[j,u]}$.
\end{proof}

\section{The CKP form on $\mathcal{M}_g(A,J)$}\label{Sec-CKP}

Let
\[
ev:C^\infty(\Sigma,M)\times \Sigma \to M,
\qquad
ev(f,z)=f(z),
\]
denote the evaluation map, and let
\[
\pi:C^\infty(\Sigma,M)\times \Sigma\to C^\infty(\Sigma,M)
\]
be the projection. In \cite{CKP}, Coffey-Kessler-Pelayo, define a $2$-form on
$C^\infty(\Sigma,M)$ by
\begin{equation}\label{eq:CKP-definition}
\Omega^{CKP}_f(\xi_1,\xi_2)
:=
\int_{\{f\}\times \Sigma}
\iota_{\ell_1\wedge \ell_2}\, ev^*(\omega\wedge \omega),
\end{equation}
where $\ell_i$ is any lift of $\xi_i\in T_fC^\infty(\Sigma,M)\cong \Gamma^\infty(f^*TM)$ to
$T(C^\infty(\Sigma,M)\times \Sigma)$. Coffey-Kessler-Pelayo then prove that this definition is independent of the choice of lifts and that $\Omega^{CKP}$ is closed (Theorem 1 of \cite{CKP}). It is occasionally of interest to keep track of the dependence of $\Omega^{CKP}$ on $\omega$. In such cases, we write
\[
\Omega^{CKP, \;\omega}.
\]

\subsection{Basic facts about the CKP form}
For the purpose of having access to the implicit function theorem for Banach manifolds, it is convenient to first remark that the formula defining $\Omega^{CKP}$ naturally defines a (Fr\'{e}chet) smooth form on $C^1(\Sigma,M)$. Thus, if $(k-1)p >2$ so that $W^{k,p}(\Sigma, M)$ embeds continuously into $C^1(\Sigma,M)$, $\Omega^{CKP}$ admits a closed smooth extension to $W^{k,p}(\Sigma,M)$. We will work with this extension throughout.

\begin{rmk}
 In \cite{CKP}, Coffey-Kessler-Pelayo say that a vector field $\xi \in \Gamma(f^*TM)$ is \textbf{tangent to $f$} if $\xi(z) \in df(T_z \Sigma)$ for all $z \in \Sigma$. Note that this forces $\xi(z) =0$ for all $z \in Crit(f)$. Since we will be dealing with generalized tangent bundles, but referring frequently to arguments of \cite{CKP} to establish the relevant propositions, we remark that one should understand  $\xi \in \Gamma(f^*TM)$ to be \textbf{(generalized) tangent to $f$} if $\xi(z) \in (T_f)_z$ for all $z \in \Sigma$, and one should mentally replace all mentions of ``tangent to $f$'' in the arguments contained in \cite{CKP} with ``generalized tangent to $f$.'' This causes no essential difficulties, but we flag it for the convenience of the detail-oriented reader.
\end{rmk}

\begin{prop}\label{Prop: CKP computation}
Let $\xi_1, \xi_2 \in W^{k,p}(f^*TM)$, then
\begin{align*}
\Omega^{CKP}_f(\xi_1,\xi_2) &= 2 \int_{\Sigma} \big( \omega(\xi_1,\xi_2) f^*\omega - f^*(\iota_{\xi_1} \omega \wedge \iota_{\xi_2}\omega) \big)
\end{align*}
\end{prop}
\begin{proof}
This follows directly from Claim 1 in the proof of Lemma 1 in \cite{CKP} together with the computation in the second paragraph on page 270 in the same paper.
\end{proof}

For $\phi \in Diff(M)$, we have the diffeomorphism
\begin{align*}
C_\phi: C^\infty(\Sigma,M) &\rightarrow C^\infty(\Sigma,M) \\
f &\mapsto \phi \circ f.
\end{align*}

\begin{prop}\label{Prop: CKP under diffeo}
If $\phi \in Diff(M,\omega)$, then $C_{\phi}^* \Omega^{CKP,\; \omega} = \Omega^{CKP,\; \phi^*\omega}$.
\end{prop}
\begin{proof}
Let $f \in C^\infty(\Sigma,M)$, $\xi_i \in \Gamma^{\infty}(f^*TM)$. We compute
\begin{align*}
(C_{\phi}^*\Omega^{CKP, \; \omega})_{f}(\xi_2,\xi_2) &= \Omega^{CKP, \; \omega}_{\phi \circ f}((D\phi)\xi_1,(D\phi) \xi_2) \\
&= 2 \int_{\Sigma} (\phi^*\omega)(\xi_1,\xi_2)(\phi \circ f)^*\omega +  f^*\big( (\iota_{\xi_1} \phi^*\omega) \wedge (\iota_{\xi_2} \phi^*\omega) \big) \\
&= 2 \int_{\Sigma} (\phi^*\omega)(\xi_1,\xi_2) f^*(\phi^*\omega) +  f^*\big( (\iota_{\xi_1} \phi^*\omega) \wedge (\iota_{\xi_2} \phi^*\omega) \big)  \\
&= \Omega^{CKP, \; \phi^*\omega}_f(\xi_1,\xi_2).
\end{align*}
\end{proof}

\begin{prop}\label{Prop: Kernel of CKP is Tangent}
If $u$ is a non-constant pseudoholomorphic map, then 
\[
\ker \Omega^{CKP}_u = \ker (\pi^{N_u})_* = \Gamma^{k,p}(T_u)
\] 
\end{prop}
\begin{proof}
This follows from the same argument contained in Section 2.3 of \cite{CKP} once we have the existence of the splitting $u^*TM = T_u \oplus N_u$ such that $(T_u)_z = (\im du_z)$ away from $Crit(u)$ and $N_u = (T_u)^\omega$.
\end{proof}

\begin{cor}\label{Cor: Compute CKP on normal of pseudoholomorphic curves}
If $u$ is a non-constant pseudoholomorphic map, then for all $\xi_1, \xi_2 \in W^{k,p}(u^*TM)$,
\[
\Omega^{CKP}_u(\xi_1,\xi_2) = 2 \int_{\Sigma} \omega(\xi^N_1,\xi^N_2) u^*\omega,
\]
where $\xi_i^N = \pi^{N_u} \circ \xi$ denotes the projection of the vector field $\xi$ to the generalized normal bundle $N_u$ with respect to the splitting $u^*TM= T_u \oplus N_u$.
\end{cor}
\begin{proof}
We decompose $\xi_i = \xi_i^T + \xi^N_i \in T_u \oplus N_u$, for $i=1,2$. Proposition \ref{Prop: Kernel of CKP is Tangent} implies that 
\[
\Omega^{CKP}_u(\xi_1,\xi_2) = \Omega^{CKP}_u(\xi_1^N, \xi_2^N),
\]
and Proposition \ref{Prop: CKP computation} gives
\[
\Omega^{CKP}_u(\xi^N_1,\xi^N_2) = 2 \int_{\Sigma} \big( \omega(\xi^N_1,\xi^N_2) u^*\omega + u^*(\iota_{\xi^N_1} \omega \wedge \iota_{\xi^N_2}\omega) \big).
\]
It then suffices to remark that $u^*(\iota_{\xi^N_i} \omega) =0$ for $i=1,2$. Indeed, $u^*(\iota_{\xi^N_i} \omega) \in \Omega^1(\Sigma)$, and for any $X \in \Gamma(\Sigma)$
\[
(u^*(\iota_{\xi^N_i} \omega))(X) = \omega(\xi^N_i,du(X)),
\]
but $du(X) \in \Gamma(T_u)$ while $\xi_i^N \in \Gamma(N_u)$, and $N_u = T_u^\omega$, so this quantity vanishes.
\end{proof}

$Diff_+(\Sigma)$ acts on $W^{k,p}(\Sigma,M)$ by $\phi \cdot f = f \circ \phi$. We write $\Phi_\phi$ for the map induced on $W^{k,p}(\Sigma,M)$ by this action.
\begin{prop}\label{Prop: CKP is Diff+ invariant}
Let $(j,u) \in \bar{\partial}^{-1}(0)$ be non-constant, then for any $\phi \in Diff_+(\Sigma)$, $\Phi_{\phi}^*\Omega^{CKP} = \Omega^{CKP}$.
\end{prop}
\begin{proof}
Let $\xi \in T_u W^{k,p}(\Sigma,M) = W^{k,p}(u^*TM)$ and note that $(D\Phi_{\phi})_u(\xi) = \xi \circ \phi \in T_{u \circ \phi} W^{k,p}(\Sigma)$. Since $(j,u), (\phi^*j, u \circ \phi) \in \bar{\partial}^{-1}(0)$ and the generalized tangent and normal bundles transform naturally under the action of $Diff_+(\Sigma)$ (see Proposition \ref{Prop-Generalized-Bundles-Functiorial}), Corollary \ref{Cor: Compute CKP on normal of pseudoholomorphic curves} reduces the problem to showing that 
\begin{align}\label{Eq: CKP-equality}
\int_{\Sigma} \omega(\xi^{N_u}_1,\xi^{N_u}_2) u^*\omega = \int_{\Sigma} \omega(\xi^{N_{u \circ \phi}}_1 \circ \phi,\xi^{N_{u \circ \phi}}_2 \circ \phi) (u \circ \phi)^*\omega.
\end{align}
This is immediate, since, writing the function
\[
w(z):= \omega_{u(z)}(\xi^{N_u}_1,\xi^{N_u}_2),
\]
it is clear that
\[
\omega_{(u \circ \phi)(z)}(\xi^{N_{u \circ \phi}}_1 \circ \phi,\xi^{N_{u \circ \phi}}_2 \circ \phi) = (w \circ \phi)(z),
\]
and so Equation \ref{Eq: CKP-equality} simply reads
\begin{align*}
\int_{\Sigma} w \cdot u^*\omega &= \int_{\Sigma} (w \circ \phi) \cdot (u \circ \phi)^* \omega \\
&= \int_{\Sigma} \phi^*(w \cdot u^* \omega),
\end{align*}
which is clearly true, since $\phi \in Diff_+(\Sigma)$.
\end{proof}

\begin{theorem}\label{thm:ckp-on-unparametrized-curves}
For any non-constant pseudoholomorphic map $u: (\Sigma,j) \rightarrow (M,J)$,
\[
\ker \Omega^{CKP}_u = \Gamma^{k,p}(T_u),
\]
and $\Omega^{CKP}_u$ is weakly nondegenerate on $\Gamma^{k,p}(N_u)$. Moreover, if
\[
S\subseteq W^{k,p}(\Sigma,M)
\]
is a submanifold, then the restriction $\Omega^{CKP}|_S$ is a closed $2$-form on $S$.
\end{theorem}
\begin{proof}
The first sentence follows verbatim from the proof given in Section 2.2 of \cite{CKP}, once we replace the tangent and normal bundles of $u$ with $T_u$ and $N_u$. The crucial point is simply that $N_u=(T_u)^\omega$ and that $(T_u)_z= \im du_z$ on $R(u)=\Sigma \setminus Crit(u)$, and it is easy to see that
\begin{align*}
\Omega^{CKP}_u(\xi_1,\xi_2) &= \int_{\lbrace u \rbrace \times R(u)} \iota_{\ell_1 \wedge \ell_2} ev^*(\omega \wedge \omega),
\end{align*}
since $(\iota_{\ell_1 \wedge \ell_2} ev^*(\omega \wedge \omega))_z =0$ for all $z \in Crit(u)$ (see the computation lines 5-9, p. 270 of \cite{CKP}). The closedness follows directly from the closedness of $\Omega^{CKP}$ on $C^\infty(\Sigma,M)$ (see Section 2.2 of \cite{CKP}).
\end{proof}

\subsection{Descent to $\bar{\Omega}_J$ on $\mathcal{M}^*_g(A,J)$}\label{SubSec-Descent-of-Form}
With the CKP form in hand, we may trivially extend it to a closed $2$-form 
\[
\Omega:=0 \oplus \Omega^{CKP} \oplus 0
\]
on $\mathcal{J}(\Sigma) \times W^{k,p}(\Sigma,M) \times \mathcal{J}(M,\omega)$ (or Banach completed versions of this). Since $\ker \Omega^{CKP} = \Gamma^{k,p}(T_u)$ for any pseudoholomorphic curve $u: (\Sigma,j) \rightarrow (M,J)$, the pullback of $\Omega$ to the submanifold
\[
\bar{\partial}^{-1}(0) \subseteq \mathcal{J}(\Sigma) \times W^{k,p}(\Sigma,M)^*_A \times \mathcal{J}(M,\omega),
\]
which we still denote by $\Omega$, descends to a well-defined closed form $\bar{\Omega}$ on the quotient
\[
\frac{\bar{\partial}^{-1}(0)_A^*}{Diff_+(\Sigma)} = \mathcal{M}^*_g(A,\mathcal{J}).
\]
For any fixed $J \in \mathcal{J}(M,\omega)$, write $\Omega_J$ for the pullback of $\Omega$ to the submanifold
\[
\mathcal{J}(\Sigma) \times W^{k,p}_J(\Sigma,M):= \mathcal{J}(\Sigma) \times W^{k,p}(\Sigma,M) \times \lbrace J \rbrace.
\]
Remark that $\mathcal{J}(\Sigma) \times W_J^{k,p}(\Sigma,M)$ carries the natural almost complex structure $\mathbb{J}=\mathbb{J}_J:= \mathbb{I} \oplus \tilde{J}$. We record the following compatibility between $\mathbb{J}_J$ and $\Omega_J$ for future convenience. It is an immediate consequence of the facts that $\Omega^{CKP}$ is $\tilde{J}$-compatible, and $0$ is obviously $\mathbb{I}$-compatible.
\begin{prop}
For any $(j,u) \in \bar{\partial}_J^{-1}(0)$, $(\Omega_{J})_{(j,u)}$ is $\mathbb{J}_J$-compatible. 
\end{prop}

\begin{thm}\label{Thm: Definition of barOmegaJ}
If $J \in \mathcal{J}(M,\omega)$ is $A$-regular, then $\Omega_J$ descends to a closed $2$-form $\bar{\Omega}_J$ on $\mathcal{M}_g(A,J)$.
\end{thm}
\begin{proof}
If $\mathcal{M}_g(A,J)$ is a manifold, this is immediate from the descent argument we have just given. When $\mathcal{M}_g(A,J)$ is an orbifold, we must additionally remark that $\Omega^{CKP}$ is $Aut(\Sigma,j)$-invariant by Proposition \ref{Prop: CKP is Diff+ invariant}, and that $\Omega^{CKP}$ vanishes on $\mathfrak{aut}(\Sigma,j) \subseteq \ker D \bar{\partial}_J$ by Proposition \ref{Prop: Kernel of CKP is Tangent}. 
\end{proof}

\begin{prop}[Kernel of $\Omega^{CKP}$ on $\ker D\bar{\partial}_J$]\label{Prop: Kernel of CKP on tangent space of parametrized moduli space}
Let $u$ be a non-constant $(j,J)$-holomorphic map, and let $\mathcal{T}$ be a Teichm\"{u}ller slice through $j$, then
\begin{align*}
\ker \Omega^{CKP}|_{\ker \overline{\partial}_J} &\simeq \ker( G^{\mathcal{T}} + D_u^T) \oplus \ker (\Omega^{CKP}|_{\ker D_u^N})
\end{align*}
\end{prop}
\begin{proof}
Proposition \ref{Prop: Kernel of CKP is Tangent} implies that the exact sequence attested to by Theorem \ref{Thm: Wendl Theorem 3} has isotropic fibers. The conclusion is immediate.

\end{proof}

\begin{cor}\label{Cor: CKP degeneracy description}
If $[j,u] \in \mathcal{M}^*_g(A;J)$ is regular and non-constant, then
\[
\ker \bar{\Omega}_{[j,u]} \simeq \frac{\ker (G^{\mathcal{T}} + D^T_u)}{\mathfrak{aut}(\Sigma,j)} \oplus Null(\ker D^N_u, \bar{\Omega}).
\]
\end{cor}
\begin{proof}
Proposition \ref{Prop: Kernel of CKP on tangent space of parametrized moduli space} implies that we have the following exact sequence
\[
\begin{tikzcd}
0 \arrow[r]
  & \frac{\ker (G^{\mathcal{T}} + D^T_u)}{\mathfrak{aut}(\Sigma,j)} \arrow[r]
  & (T_{[j,u]} \mathcal{M}_g(A,J))^{\bar{\Omega}} \arrow[r, "\pi^{N_u}"]
  & Null(\ker D^N_u, \bar{\Omega}) \arrow[r]
  & 0,
\end{tikzcd}
\]
which proves the claim.
\end{proof}

\subsection{Hamiltonian $G$-actions and the CKP form}\label{Sec: Hamiltonian G actions}
Let $G$ be a Lie group, and $(M,\omega)$ a symplectic manifold. If $G$ acts on $(M,\omega)$ by symplectomorphisms $g \cdot p= \phi_g(p)$, then the induced action of $G$ on $W^{k,p}(\Sigma,M)$ by $g \cdot f = \phi_g \circ f$ preserves the CKP form by Proposition \ref{Prop: CKP under diffeo}. Thus, in such a situation, $(W^{k,p}(\Sigma,M),\Omega^{CKP})$ is a (Banach) $G$-manifold, equipped with a closed (but not necessarily non-degenerate) $G$-invariant $2$-form.
\\ \\
In \cite{GGK}, Ginzburg-Guillemin-Karshon define a \textbf{Hamiltonian $G$-manifold} to be a triple $(M,\omega,\Phi)$, where $M$ is an oriented manifold equipped with a $G$-action, $\omega$ is a closed $G$-invariant $2$-form, and $\Phi:M \rightarrow \mathfrak{g}^*$ is a moment map, in the sense that it is $G$-equivariant with respect to the $G$-action on $M$ and the coadjoint action on $\mathfrak{g}^*$, and moreover satisfies the relation
\[
d \Phi_{X} = \iota(X^M) \omega, \; for \; all \; X \in \mathfrak{g},
\]
where $\Phi_{X}(p) := \langle \Phi(p), X \rangle$, and $\xi^M$ denotes the fundamental vector field on $M$ associated to $X$ by the $G$-action. Note that the CKP form is perfectly well-defined even if $\omega$ is not non-degenerate, and it remains a closed form whenever $\omega$ is. So it is perfectly sensible to consider $(W^{k,p}(\Sigma,M),\Omega^{CKP})$ when $(M,\omega,\Phi)$ is a Hamiltonian $G$-manifold, and by the preceding paragraph, this is a Banach $G$-manifold. In fact, it is naturally a Hamiltonian $G$-manifold itself. 

\begin{prop}
Let $G$ be a Lie group and let $(M,\omega,\Phi^M)$ be a Hamiltonian $G$-manifold. Define the map
\begin{align*}
\Phi^W: W^{k,p}(\Sigma,M) &\rightarrow \mathfrak{g}^* \\
 f & \mapsto 2 \int_{\Sigma} (\Phi^M \circ f) f^*\omega.
\end{align*}
$(W^{k,p}(\Sigma,M),\Omega^{CKP},\Phi^W)$ is a Hamiltonian $G$-manifold with respect to the naturally induced $G$-action.
\end{prop}
\begin{proof}
We have already remarked that under these hypotheses, $W^{k,p}(\Sigma,M)$ is a $G$-manifold and $\Omega^{CKP}$ is closed and $G$-invariant, so it simply remains to see that $\Phi^W$ is a $G$-equivariant moment map. Equivariance follows immediately from the equivariance of $\Phi^M$ and the fact that the action of $G$ preserves $\omega$. To see that $\Phi^W$ is a moment map, remark that for $X \in \mathfrak{g}$, the fundamental vector field $X^W$ on $W^{k,p}(\Sigma,M)$ is given at $f \in W^{k,p}(\Sigma,M)$ by the vector field $X^W_f \in \Gamma^{k,p}(f^*TM)$, where
\[
X^W_f (z) = X^M(f(z)).
\]
Given $\eta \in T_f W^{k,p}(\Sigma,M)$, let $(f_t)_{t \in (-\epsilon,\epsilon)}$ be an infinitesimal variation of $f$ with $\frac{d}{dt}|_{t =0} f_t = \eta$, and compute
\begin{align*}
d \langle \Phi^W_X, \eta \rangle &= 2 \frac{d}{dt}|_{t=0} \int_{\Sigma} (\Phi^M_X \circ f_t) f_t^*\omega \\
&= 2 \int_{\Sigma} (d \Phi_X^M)(\eta) f^*\omega +f^* (\Phi^M_X d \iota_\eta \omega)
\end{align*}
Since $\Sigma$ is closed, Stokes' theorem gives
\[
 \int_{\Sigma} f^* (\Phi^M_X d \iota_\eta \omega) = -\int_{\Sigma}  f^*(d \Phi^M_X \wedge \iota_{\eta}) 
\]
so that
\begin{align*}
d \langle \Phi^W_X, \eta \rangle &= 2 \int_{\Sigma} (d \Phi_X^M)(\eta) f^*\omega - f^*(d \Phi^M_X \wedge \iota_{\eta} \omega) \\
&=  2 \int_{\Sigma} \omega(X^M,\eta) f^*\omega - f^*(\iota_{X^M} \omega \wedge \iota_{\eta} \omega) \\
&= \Omega^{CKP}_f(X^W, \eta).
\end{align*}
Thus, $\Phi^W$ is indeed a moment map.
\end{proof}
It is easy to see that $\Phi^W$ is invariant under the natural action of $Diff_+(\Sigma)$:
\begin{prop}
For any $f \in W^{k,p}(\Sigma,M)$ and any $\phi \in Diff_+(\Sigma)$,
\[
\Phi^W(f) = \Phi^W(f \circ \phi).
\]
\end{prop}
Any oriented $G$-invariant submanifold of a Hamiltonian $G$-manifold inherits the structure of a Hamiltonian $G$-manifold by restriction of the relevant structures. Consequently, we have the following.
\begin{prop}
Let $G$ be a Lie group and let $(M,\omega,\Phi^M)$ be a Hamiltonian $G$-manifold. If $S \subseteq W^{k,p}(\Sigma,M)$ is a $G$-invariant oriented submanifold, then
\[
(S,\iota_S^* \Omega^{CKP}, \iota_S^* \Phi^W)
\]
is a Hamiltonian $G$-manifold.
\end{prop}
Given $J \in \mathcal{J}(M,\omega)$, not necessarily $(g,A)$-regular, we denote by $\mathcal{M}^*_g(A,J)_{reg} \subseteq \mathcal{M}^*_g(A,J)$ the open subspace of regular somewhere injective curves. It is not hard to see that if $\phi \in Symp(M,\omega)$, then $[j,u]$ is regular if and only if $[j, \phi \circ u]$ is regular. The preceding results straightforwardly imply the following.
\begin{thm}
Let $(M,\omega,\Phi)$ be a Hamiltonian $G$-manifold, with $\omega$ a symplectic form, and let $J \in \mathcal{J}(M,\omega)$. If $J$ is $G$-invariant, then
\[
(\mathcal{M}^*_g(A,J)_{reg},\bar{\Omega}_J, \bar{\Phi})
\]
is a Hamiltonian $G$-manifold, where $\bar{\Phi}([j,u]):= \Phi^W(u)$.
\end{thm}
\begin{rmk}
If $G$ is compact, averaging the metric $g_J$ of any $J \in \mathcal{J}(M,\omega)$ with respect to the Haar measure on $G$ produces a $G$-invariant $\omega$-compatible metric $g_{J_*}$ for some $G$-invariant $J_* \in \mathcal{J}(M,\omega)$, so such almost complex structures exist on any symplectic $G$-manifold. What is less immediately clear is if one can expect $\mathcal{M}^*_g(A,J)_{reg} \neq \emptyset$, since $G$-invariance is a non-generic property. In fact, it is not so uncommon for this to be the case; for instance if $(M,\omega,J)$ is a compact K\"{a}hler manifold and $G$ acts transitively on $M$ by $J$-preserving diffeomorphisms, then $J$ is $(0,A)$-regular for every $A \in H_2(M,\Z)$ (see Proposition 7.4.3 in \cite{McDSa}, cf. also Remark 3 of \cite{CKP}, where the author learned of this fact).
\end{rmk}

\section{Stably folded Hamiltonian manifolds}\label{Sec: Stable folded Ham}
Let $(V,J)$ be a real vector space equipped with a linear complex structure $J$. A linear $2$-form $\omega \in \Lambda^2(V^*)$ is \textbf{$J$-invariant} if for all $v,w \in V$
\[
\omega(Jv,Jw) = \omega(v,w).
\]
$\omega$ is \textbf{$J$-semi-positive} if
\[
\omega(v,Jv) \geq 0, \;  for \; all \; v \in V.
\]

\begin{defn}\label{Def-compatible}
$\omega \in \Lambda^2(V^*)$ is \textbf{$J$-compatible} if it is both $J$-invariant and $J$-semi-positive.
\end{defn}
We collect here some basic linear algebraic facts about such bilinear forms. Recall that a linear $2$-form $\omega \in \Lambda^2(V^*)$ is \textbf{weakly symplectic} if the map $v \mapsto \omega(v,\cdot) \in V^*$ is an injection. We collect the following elementary facts for the convenience of the reader.
\begin{prop}
\leavevmode
\begin{enumerate}
\item For any $J$-compatible linear $2$-form $\omega \in \Lambda^2(V^*)$, 
\[
J \ker \omega = \ker \omega.
\]
\item  $\omega \in \Lambda^2(V^*)$ is $J$-compatible if and only if $J \ker \omega = \ker \omega$ and the induced form $\bar{\omega}$ on the quotient space $V/\ker \omega$ is a $\bar{J}$-compatible weakly symplectic structure, where $\bar{J}$ is the obvious induced linear complex structure on the quotient.
\item For any subspace $W \subseteq V$, write 
\[
W^\omega:= \lbrace v \in V: \omega(v,w)=0, \; for \; all \; w \in W \rbrace.
\]
For any $w \in W^\omega \cap W$, either $Jw \in W$ and $\langle w, Jw \rangle \subseteq  W^\omega \cap W$, or else $\bar{J} \bar{w} \in \bar{W}^{\perp} \subseteq (V/\ker{\Omega},\bar{J},\bar{\omega})$, where $\bar{W}^{\perp}$ is the orthogonal complement of $\bar{W}$ with respect to the inner product induced by $\bar{\omega}$ and $\bar{J}$. 
\item  If $W \subseteq V$ is a closed $J$-invariant subspace, then $\Omega|_{W}$ is $J|_{W}$-compatible. 
\end{enumerate}
\end{prop}
\begin{defn}
Let $W$ and $C$ be real vector spaces and let $J$ be a linear complex structure on $V= W \oplus C$. A $2$-form on $W$, $\omega \in \Lambda^2(W^*)$, will be said to be \textbf{$J$-folded} if there exists a $J$-compatible $\tilde{\omega} \in \Lambda^2(V^*)$ such that
\begin{enumerate}
\item $\omega=\iota_W^* \tilde{\omega}$, where $\iota_W: W \rightarrow V$ is the inclusion $\iota_W(w)=(w,0) \in W \oplus C$, and
\item $\ker \tilde{\omega} = J(\ker \omega) \cap W$.
\end{enumerate} 
\end{defn}

Let $(N,J^S)$ be a smooth manifold equipped with a stable almost complex structure. That is, $J^S$ is an almost complex structure on $TN \oplus \R^k$ for some $k \geq 0$. 
\begin{defn}
A $2$-form $\sigma \in \Omega^2(N)$ will be said to be \textbf{$J^S$-folded} if it is fiberwise $J^S$-folded.
\end{defn}
\begin{exmp}
\begin{enumerate}
\item 
Let $\Sigma$ be a surface and fix some complex structure $j$ on $\Sigma$. Let $Z \subseteq \Sigma$ be an embedded circle that separates $\Sigma$ into two connected pieces
\[
\Sigma \setminus Z = \Sigma_- \sqcup \Sigma_+.
\]
Let $U$ be a small tubular neighbourhood of $Z$, and write $O_\pm:= \Sigma_{\pm} \setminus U$. Let us construct an almost complex structure $J^S$ on $T\Sigma \times \C$ such that $J^S|_{O^+}= j \oplus i$ and $J^S|_{O^-}=-j \oplus -i$, as follows: first define $J^S|_{O^+}= j \oplus i$ and $J^S|_{O^-}=-j \oplus -i$, and then holomorphically identify 
\[
U \simeq (0, \pi) \times S^1,
\]
with $Z \simeq \lbrace \frac{\pi}{2} \rbrace \times S^1$, and let $T_{t,\theta} U \simeq \lbrace \partial_t, \partial_\theta \rbrace$ be the associated holomorphic frame of the tangent bundle, with $j \partial_t = \partial_\theta$. Write $z= x + iy$ for $z \in \C$. For any $(t,\theta) \in U$, there is an almost complex structure $K$ on $T_{t,\theta} U \times \C$ defined by the relations
\[
K(\partial_t):=x, \; K(\partial_\theta):=-iy, \; and \; K^2=-id.
\]
On $U$, we define
\[
J^S_{(t,\theta)} := \cos t  (j \oplus i) + \sin t K.
\]
With respect to such a stable complex structure, we can describe the $J^S$-folded semipositive symplectic forms as follows. Fix a reference area form $dvol_{\Sigma}$ that is compatible with $j$ and write $\sigma \in \Omega^2(\Sigma)$ as
\[
\sigma = f \cdot dvol_{\Sigma}.
\]
One can show that $\sigma$ is $J^S$-folded if and only if
\begin{enumerate}
\item $f \geq 0$ on $O^+$,
\item $f \leq 0$ on $O^-$, and
\item there exists some $C \geq 0$ such that for all $(t,\theta) \in (0, \pi) \times S^1 \simeq U$, we have 
\[
-C\sin^2(t) \leq f(t,\theta) \leq C \cos^2(\theta).
\]
\end{enumerate}
\end{enumerate}
\end{exmp}

\begin{rmk}
\begin{enumerate}
\item  To provide some justification for the above terminology, suppose that $N$ is $4$-dimensional and possesses a separating hypersurface $Z \subseteq N$, equipped with a rank $2$-distribution $D \subset TN|_{Z}$, that is transverse to $TZ$. Fix a tubular neighbourhood $U$ of $Z$ and suppose that $N \setminus U$ admits an almost complex structure $J_0$. Write $N \setminus Z = N^- \sqcup N^+$. In \cite{CdAGW}, V. Guillemin, A. Cannas da Silva, and C. Woodward explain how a stable almost complex structure $J^S_Z$ may be constructed on $TN \oplus \C$ that equals $J_0 \oplus \pm i$ over $N^\pm \setminus U$, and which over $Z$ satisfies $J_Z^S D = 0 \oplus \C$. Their discussion shows that $\sigma \in \Omega^2(N)$ is a \textbf{folded symplectic form} with \textbf{folding hypersurface $Z$} (in the terminology of \cite{CdAGW}), if and only if $\sigma$ is a closed $J^S_Z$-folded $2$-form with $K_p = \emptyset$ for all $p \in M$, in the language of the current paper. 

\item The above special case helps make clear the following intuitive picture of stably folded $2$-forms. The idea is that degeneracies of $\sigma$ come in two types, the invariant tangent degeneracies making up $K$, which are in some sense essential and admit an almost complex structure, and ``folded'' degeneracies $D$ which arise from the fact that they pair non-trivially with some stabilized direction. The stable complex structure $J^S$ is thought of as a structure which guides the pairing of the folded degenerate directions with the stabilized directions as one moves about in $N$. 
\end{enumerate}
\end{rmk}

\begin{defn}
A $2$-form $\sigma \in \Omega^2(N)$ will be said to be \textbf{stably folded} if there exists some stable almost complex structure $J^S$ on $N$ for which $\sigma$ is $J^S$-folded.
\end{defn}

Given a stable almost complex structure $J^S$ on $TM \oplus \R^k$, for any $r \geq 0$, we may always construct the stable almost complex structure $J^S \oplus i^{\oplus r}$ on $TM \oplus \R^k \oplus \C^r$.
\begin{prop}
$\sigma \in \Omega^2(N)$ is $J^S$-folded if and only if it is $(J^S \oplus i^{\oplus r})$-folded for every $r \geq 0$.
\end{prop}
\begin{proof}
One direction of the implication is completely tautological. Let us prove the not-entirely tautological direction. Suppose that $\sigma$ is a $J^S$-folded $2$-form and fix some $r \geq 0$. Let $\omega_0$ denote the standard linear symplectic form on $\C$, and let $\beta$ be a fiberwise linear $2$-form $\beta$ on $\R^k \times M \rightarrow M$ such that $\sigma \oplus \beta$ is $J^S$-compatible, and $\ker \sigma \oplus \beta = (J^S \ker \sigma) \cap TM$. If we let $\omega_0$ denote the standard linear symplectic form  on $\C$, then $\beta \oplus \omega_0^{\oplus r}$ is clearly is a  fiberwise linear $2$-form $\beta$ on $\R^k \oplus \C \times M \rightarrow M$, and $\sigma \oplus \beta \oplus \omega_0^{\oplus r}$ is $J^S \oplus i^{\oplus r}$-compatible, and $\ker (\sigma \oplus \beta \oplus \omega_0^{\oplus r}  = \ker (\sigma \oplus \beta)=  (J^S \ker \sigma) \cap TM$.
\end{proof}
In \cite{GGK}, Ginzburg-Guillemin-Karshon developed the notion of $G$-Hamiltonian manifold as a triple $(M,\omega,\Phi)$, where $M$ is an oriented manifold equipped with a $G$-action, $\omega$ is a closed $2$-form, and $\Phi: M \rightarrow \mathfrak{g}$ is a moment map for the $G$-action, and studied such spaces modulo stable complex cobordism (where the stable complex structure induces the given orientation on $M$). Note that there is no compatibility assumed between the given orientation of $M$ and the one induced by $\omega$. If $G=\mathds{1}$, this reduces to the notion of a smooth oriented manifold, equipped with a closed $2$-form. 
\begin{defn}
A \textbf{stably folded Hamiltonian manifold} is a triple $(N,J^S,\sigma)$ with $N$ a smooth manifold, $J^S$ a stable almost complex structure on $N$, and $\sigma \in \Omega^2(N)$ a closed $J^S$-folded $2$-form. 
\end{defn}
\begin{defn}
We will say that two stably folded Hamiltonian manifolds $(M_0,J^S_0,\sigma_0)$ and $(M_1,J^S_1,\sigma_1)$ are \textbf{diffeomorphic} if there exists a $\phi \in Diff(M_0,M_1)$ such that
\begin{align*}
J^S_1 &= (D \phi \oplus \id{\R^k}) \circ J^S_0 \circ (D \phi \oplus \id{\R^k})^{-1}, \; and \\
\phi^* \sigma_1 &= \sigma_0,
\end{align*}
where $J^S_0$ is a fiberwise linear complex structure on $TM_0 \oplus \R^k$.
\end{defn}

\begin{defn}
We say that two stably folded Hamiltonian manifolds $(N_i,J^S_i,\sigma_i)$, $i=1,2$, are \textbf{cobordant through a stably folded Hamiltonian cobordism}, notated $(N_1,J^S_1,\sigma_1) \sim (N_2,J^S_2,\sigma_2)$ if there exists a stably folded Hamiltonian manifold $(W,J^S_W,\sigma_W)$ such that $(W,J^S)$ is a stable complex cobordism from $(N_1,J^S_1)$ to $(N_2,J^S_2)$, and $(W,\sigma_W)$ is a Hamiltonian cobordism from $(N_1,\sigma_1)$ to $(N_2,\sigma_2)$.
\end{defn}

\subsection{Compatibility of $\bar{\Omega}_J$ with the canonical stable almost complex structure}\label{Subsection: Compatibility}
Let us establish the setting and notation for the duration of this section. For $i=0,1$, let $(V_i,J_i)$ be real linear Banach spaces equipped with linear almost complex structures. Let $\Omega \in \Lambda^2(V^*_0)$ be a linear $2$-form on $V_0$ that is $J_0$-compatible in the sense of Definition \ref{Def-compatible}.
\\ \\
Denote by $Hom_{\C}(V_0,V_1)$ the space of $(J_0,J_1)$-linear maps from $V_0$ to $V_1$, and let $\overline{Hom}_{\C}(V_0,V_1)$ be the space of $(J_0,J_1)$-anti-linear maps from $V_0$ to $V_1$. Let $D_0, D_1 \in Fred(V_0,V_1)$, and suppose that $D_0 \in Hom_{\C}(V_0,V_1)$, and that $D_1$ is surjective.
\begin{defn}
A homotopy $(D_t)_{t \in [0,1]} \subseteq  Fred(V_0,V_1)$ from $D_0$ to $D_1$ will be said to be \textit{$\Omega$-compatible} if $\dim \ker D_t \cap \ker \Omega$ is constant, and the restriction of $D_t$ to $\ker \Omega$ is complex linear for all $t \in [0,1]$.
\end{defn}
For an $\Omega$-compatible homotopy, we will write 
\[
K_t:=\ker D_t \cap \ker \Omega \subseteq V_0, \; and \; C_t:= D_t(\ker \Omega) \subseteq V_1.
\]
The following proposition is a straightforward consequence of the definition of an $\Omega$-compatible homotopy.
\begin{prop}
Let $(D_t)_{t \in [0,1]}$ be an $\Omega$-compatible homotopy. Then the subspaces $K_t$ and $C_t$ form locally trivial real vector bundles $K$ and $C$ over $[0,1]$, with fibers $K_t$ and $C_t$ over $[0,1]$ respectively.
\end{prop}
Note that $\Omega$ descends to a fiberwise skew-symmetric form $\bar{\Omega}$ on the quotient bundle  $\frac{V_0}{K}$, while the complex linearity of $D_t$ on $\ker \Omega$ implies that $J_0$ and $J_1$ descend to fiberwise complex structures $\bar{J}_0$ and $\bar{J}_1$ on $\frac{V_0}{K}$ and $\frac{V_1}{C}$, respectively. Write $\bar{J}_0^t$ for the linear complex structure on the fiber $\frac{V_0}{K}$. Since the quotient bundles $\frac{V_0}{K}$ and $\frac{V_1}{C}$ are clearly locally trivial over $[0,1]$ and $[0,1]$ is contractible, we may trivialize
\begin{align*}
\Phi: [0,1] \times (\frac{V_0}{K_0},\bar{J}^0_0,\bar{\Omega}_0) &\xrightarrow{\simeq} (\frac{V_0}{K},\bar{J}_0,\bar{\Omega}) \; and \\
\Psi: [0,1] \times (\frac{V_1}{C_0},\bar{J}_1^0) &\xrightarrow{\simeq} (\frac{V_1}{C},\bar{J}_1).
\end{align*}
The preceding notation will re-occur throughout this section. The following example motivates the definition of $\Omega$-compatible homotopies in the context of linear Cauchy-Riemann operators.
\begin{exmp}\label{Rmk: compatible homotopy}
\begin{enumerate}
\item If $\ker \Omega \subseteq \ker A$, then the linear homotopy $D_t:=D_0 + tA$ is $\Omega$-compatible and $K_t = K_0 = \ker D_0 \cap \ker \Omega$ for all $t \in [0,1]$.
\item Let $u: (\Sigma,j) \rightarrow (M,J)$ be a nonconstant pseudoholomorphic curve with generalized tangent and normal bundles $T_u$ and $N_u$, respectively. Split $\Gamma^{k,p}(u^*TM)= \Gamma^{k,p}(T_u) \oplus \Gamma^{k,p}(N_u)$. Write $D_u = D_u^\C + A_u$ with $D_u^{\C}$ complex-linear and $A_u$ complex anti-linear. Then 
\[
\ker \Omega^{CKP} = \Gamma^{k,p}(T_u) \subseteq \ker A_u,
\]
so that the linear homotopy $D_t= D_u^\C + tA_u$ is $\Omega^{CKP}$-compatible. Indeed, writing $D_u$ in block form
\[
D_u = \begin{pmatrix}
D_u^T & D^{NT}_u \\
D_u^{TN} & D^N_u
\end{pmatrix},
\]
Lemma 3.14 of \cite{Wendl} implies that $D_u^{TN} =0$, and that $D_u^T$ is complex-linear. It follows that $A^T = A^{TN} =0$.
\end{enumerate}
\end{exmp}
The goal of this subsection is to prove the following.
\begin{thm}\label{Thm: Omega-compatible stable complex structure}
Suppose that there exists an $\Omega$-compatible homotopy $(D_t)_{t \in [0,1]} \subseteq Fred(V_0,V_1)$ from $D_0$ to $D_1$. Then the stable complex structure on $\ker D_1$ induced by a generic homotopy from $D_0$ to $D_1$ is equivalent up to stable homotopy to a stable complex structure $J^S_0$ on $\ker D_1$ such that $\Omega|_{\ker D_1}$ is $J^S_0$-folded.
\end{thm}
It will be useful to recall how a generic homotopy from $D_0$ to $D_1$ induces a canonical stable complex structure. We recall the following standard fact.
\begin{prop}\label{Prop: Generic homotopy finite moments of cokernel}
For a generic homotopy $(D_t)_{t \in [0,1]} \subseteq  Fred(V_0,V_1)$ from $D_0$ to $D_1$, there are only finitely many times $t_1, \ldots, t_k \in [0,1]$ for which $\coker D_{t_i} \neq \lbrace 0 \rbrace$, $i=1, \ldots,k$.
\end{prop}
Given a generic homotopy $(D_t)_{t \in [0,1]} \subseteq  Fred(V_0,V_1)$ as in the preceding proposition, for each $t_i \in [0,1]$, $i=1, \ldots,k$ we may choose a splitting
\[
V_1 := \im D_{t_i} \oplus W_i,
\]
and define $W_i^{J} := W_i + J_1W_i \subseteq V_1$. Write 
\[
W^J := W_1^J + \ldots + W_k^J.
\]
For $t \in [0,1]$, we define $E_t:=D_t^{-1}(W^J)$. By construction, for every $t \in [0,1]$ we have an exact sequence
\[
0 \rightarrow \ker D_t \rightarrow E_t \xrightarrow{D_t} W^J \xrightarrow{\pi_t} \coker D_t \rightarrow 0,
\]
where $\pi_t: V_1 \rightarrow \coker D_t$ is the obvious projection map. It follows that $\dim_{\R} E_t = \ind_{\R} D_t + \dim_{\R} W^J$ is constant. Moreover, $E_1 \simeq \ker D_1 \oplus W^J$, by the surjectivity of $D_1$, and $E_0$ is $J_0$-invariant, since $D_0$ is complex-linear and $W^J$ is $J_1$-invariant. A complex structure on $E_1$ is then induced by fixing any connection on the vector bundle $E \rightarrow [0,1]$ whose fiber over $\lbrace t \rbrace$ is $E_t$, and transporting $J_0|_{E_0}$ via this connection to a complex structure $J^S_1$ on $E_1$. Changing the connection on $E$ gives a homotopic complex structure on $E_1$, while changing the generic homotopy or the subspace $W^J$ provides a stably equivalent complex space $(\tilde{E}_1,\tilde{J}^{S}_1)$. Consequently, the above construction provides a canonical stable complex structure on $\ker D_1$.
\begin{rmk}\label{rmk-relative-stable-complex}
It is also useful to note that the above construction can be carried out relatively, if one wishes to impose additional complex-linear constraints on the elements of $\ker D_1$; if $(X,J_X)$ is some auxilliary finite-dimensional (for simplicity) complex linear space and
\[
L: (V_0,J_0) \rightarrow (X,J_X)
\]
a complex-linear map. Then one may straightforwardly perform the above construction such that $E_t \cap \ker L$ provides a stabilization for the homotopy $(D_t \oplus L)_{t \in [0,1]}$. Choosing a connection which preserves the subbundle $E_t \cap \ker L$ allows us to provide $\ker D_1$ with a stable complex structure whose restriction to $E_1 \cap \ker L$ is precisely the stable complex structure provided by the homotopy $(D_t \oplus L)_{t \in [0,1]}$. Of course, this can be carried out parametrically for a family of Fredholm operators $\lbrace D^1_p \rbrace_{p \in P}$.
\end{rmk}

In order to prove Theorem \ref{Thm: Omega-compatible stable complex structure}, we will need the analogue of Proposition \ref{Prop: Generic homotopy finite moments of cokernel} for generic $\Omega$-compatible homotopies.

\begin{prop}
For a generic $\Omega$-compatible homotopy from $D_0$ to $D_1$, there are only finitely many times $t_1, \ldots, t_k \in [0,1]$ for which $\coker D_{t_i} \neq \lbrace 0 \rbrace$.
\end{prop}
\begin{proof}
If there are no $\Omega$-compatible homotopies from $D_0$ to $D_1$, then the proposition is vacuously true. So suppose that there exists some $\Omega$-compatible homotopy $(D_t)_{t \in [0,1]} \subseteq Fred(V_0,V_1)$, and recall that we have a trivialization
\[
\Phi: [0,1] \times (\frac{V_0}{K_0},\bar{J}^0_0,\bar{\Omega}_0) \xrightarrow{\simeq} (\frac{V_0}{K},\bar{J}_0,\bar{\Omega})
\]
Using this trivialization, $D_0$ and $D_1$ then induce maps $\bar{D}_0, \bar{D}_1 \in Fred(\bar{V}_0,V_1)$. The space of homotopies $(\bar{L}_t)_{t \in [0,1]}$ in $Fred(\bar{V}_0,V_1)$ from $\bar{D}_0$ to $\bar{D}_1$ satisfying
\[
\bar{L}_t \cap \Phi_t^{-1}(\frac{\ker \Omega}{K_t}) = 0
\]
is easily seen to be open in the space of all paths in $Fred(\bar{V}_0,V_1)$ with endpoints $\bar{D}_0$ and $\bar{D}_1$. Conversely, any such homotopy $(\bar{D}_t)_{t \in [0,1]}$ from $\bar{D}_0$ to $\bar{D}_1$ lifts to an $\Omega$-compatible homotopy $(D_t)_{t \in [0,1]}$ from $D_0$ to $D_1$. The proposition then follows from Proposition \ref{Prop: Generic homotopy finite moments of cokernel}.
\end{proof}

\begin{prop}\label{Prop: stabilization before symplectic enlargement}
Let $D_0 \in Hom_{\C}(V_0,V_1)$, and suppose that there exists an $\Omega$-compatible homotopy $(D_t)_{t \in [0,1]} \subseteq Fred(V_0,V_1)$ from $D_0$ to $D_1$. Then there exists a finite rank $J_1$-invariant subbundle $W^J \subseteq [0,1] \times V_1$ such that $\im D_t+ W^J_t = V_1$ and $W^J_t \cap C_t = 0$ for all $t \in [0,1]$. Moreover, the spaces $E_t:= D_t^{-1}(W^J_t)$ form a finite-rank bundle such that $E_0$ is $J_0$-invariant, $E_t \cap \ker \Omega = K_t$ and for every $t \in [0,1]$ we have an exact sequence
\[
0 \rightarrow \ker D_t \rightarrow E_t \xrightarrow{D_t} W^J_t \xrightarrow{\pi_t} \coker D_t \rightarrow 0.
\]
\end{prop}
\begin{proof}
Let $\bar{V}_0:=\frac{V_0}{\ker \Omega}$ which carries the quotient structures $\bar{J}_0$ and $\bar{\Omega}$, and use the trivialization 
\begin{align*}
\Psi: [0,1] \times (\frac{V_1}{C_0},\bar{J}_1^0) &\xrightarrow{simeq} (\frac{V_1}{C},\bar{J}_1),
\end{align*}
to identify $(\frac{V_1}{C_0},\bar{J}_1^0)$ with $(\frac{V_1}{C_t},\bar{J}^t_1)$ for $t \in [0,1]$. Then $(D_t)_{t \in [0,1]}$ descends to a homotopy 
\[
\bar{D}_t: (\bar{V}_0,\bar{J}_0) \rightarrow (\frac{V_1}{C_0},\bar{J}_1^0)
\]
from $\bar{D}_0$ to $\bar{D}_1$, with $\bar{D}_0$ complex linear. Note that
\[
\ker \bar{D}_t \simeq \frac{\ker D_t}{K_t}, \; and \; \coker \bar{D}_t \simeq \coker D_t,
\]
so that in particular, $\bar{D}_1$ is surjective. We may therefore apply the construction discussed following Proposition \ref{Prop: Generic homotopy finite moments of cokernel} to the homotopy $(\bar{D}_t)_{t \in [0,1]}$ to obtain a fixed $\bar{J}_1^0$-invariant subspace $\bar{W}^J \subseteq \frac{V_1}{C_0}$ and $\bar{E}_t:= \bar{D}_t^{-1}(\bar{W}^J)$.  Using the identification provided by $\Psi$, we may then lift $\bar{W}^J$ to a $J_1$-invariant subbundle $W^J \subseteq V_1$ such that $\im D_t+ W^J_t = V_1$ and $W^J_t \cap C_t = 0$ for all $t \in [0,1]$. The bundle $E_t:= D_t^{-1}(W^J)$ then immediately has the desired properties by construction.

\end{proof}

\begin{thm}\label{Thm-Fredholm Compatibility}
Let $D_0 \in Hom_{\C}(V_0,V_1)$, and suppose that there exists an $\Omega$-compatible homotopy $(D_t)_{t \in [0,1]} \subseteq Fred(V_0,V_1)$ from $D_0$ to $D_1$. Let $W^J \subseteq [0,1] \times V_1$ and $E_t = D_t^{-1}(W_t^J)$ be as in Proposition \ref{Prop: stabilization before symplectic enlargement}. Suppose that 
\[
\dim \frac{V_0}{\ker \Omega} \geq 2 rank (E) - \dim (\ker D_0 \cap \ker \Omega).
\]
Then there exists a vector bundle $\tilde{E} \rightarrow [0,1] \times V_0$ such that
\begin{enumerate}
\item $rank (\tilde{E}) = 2 rank (E) - \dim (\ker D_0 \cap \ker \Omega)$,
\item $E_t \subseteq \tilde{E}_t$ for all $t \in [0,1]$,
\item $\tilde{E}_0$ is $J_0$-invariant, and
\item $\ker \Omega|_{\tilde{E}_t}= \ker \Omega \cap E_t = \ker D_t \cap \ker \Omega = K_t$, for all $t \in [0,1]$.
\end{enumerate}
\end{thm}
\begin{proof}

Let us write $\bar{V}_0= \frac{V_0}{\ker \Omega}$ and $\bar{E}_t:= \frac{E_t}{E_t \cap \ker \Omega}=\frac{E_t}{K_t}$. Set $k:= rank(E) - rank (K)$. For each $t \in [0,1]$, consider the space $S_{2k}(\bar{V}_0,\bar{E}_t;\overline{\Omega})$ consisting of linear subspaces $\bar{Q} \subseteq \bar{V}_0$ of dimension $2k$ on which $\bar{\Omega}$ restricts to a symplectic form, and which contain $\bar{E}_t$. Since the spaces $\bar{E}_t$ vary continuously in $Gr_{k}(\bar{V}_0)$, and the space of symplectic $2k$-planes forms an open subset of $Gr_{2k}(\bar{V}_0;\bar{\Omega})$, a straightforward argument using Hom-charts shows that these spaces assemble into a locally trivial fiber bundle 
\[
S_{2k}(\bar{V}_0,\bar{E};\Omega) \rightarrow [0,1].
\]
We remark that for each $t \in [0,1]$, $S_{2k}(\bar{V}_0,\bar{E}_t;\bar{\Omega})$ is non-empty. Indeed, $\bar{E}_t + \bar{J}_0 \bar{E}_t$ is a symplectic subspace containing $\bar{E}_t$, and has dimension at most $2k$. If $\dim  \bar{E}_t + \bar{J}_0 \bar{E}_t < 2k$, then we may always choose a symplectic subspace $\bar{U} \subseteq \bar{V}_0$ of dimension $\dim (\bar{E}_t \cap \bar{J}_0 \bar{E}_t)$ that is symplectically orthogonal to $\bar{E}_t + \bar{J}_0 \bar{E}_t$, so that $(\bar{E}_t + \bar{J}_0 \bar{E}_t \oplus \bar{U} \in S_{2k}(\bar{V}_0,\bar{E}_t;\bar{\Omega})$. Since $S_{2k}(\bar{V}_0,\bar{E}_t;\bar{\Omega})$ forms a locally trivial bundle over $[0,1]$, for any $\bar{Q}_0 \in S_{2k}(\bar{V}_0,\bar{E}_0;\bar{\Omega})$, we may find a section 
\[
t \mapsto \bar{Q}_t S_{2k}(\bar{V}_0,\bar{E};\Omega), \; t \in [0,1],
\]
which begins at $\bar{Q}_0$. It is not hard to see that we may choose $\bar{Q}_0$ to be $\bar{J}_0$-invariant, so let us suppose going forward that this is the case. For each $t \in [0,1]$, we may then clearly choose a lift of $\bar{Q}_t$ to a subspace $Q_t \in Gr_{2k + rank (K)}(V_0,E_t)$, the space of $\big(2k+rank (K) \big)$-planes containing $E_t$, such that $\ker \Omega|_{Q_t} = K_t$. This lifting may be done continuously, and we may choose $Q_0$ to be $J_0$-invariant. Declaring $\tilde{E}:=Q$ provides the desired bundle.
\end{proof}
We now prove Theorem \ref{Thm: Omega-compatible stable complex structure}.
\begin{proof}[Proof of Theorem \ref{Thm: Omega-compatible stable complex structure}]
Proposition \ref{Prop: stabilization before symplectic enlargement} tells us that if $(D_t)_{t \in [0,1]} \subseteq Fred(V_0,V_1)$ is an $\Omega$-compatible homotopy, beginning at a complex linear operator, then we may find bundles $W^J \rightarrow [0,1]$ and $E \rightarrow [0,1]$, such that for each $t \in [0,1]$ we have an exact sequence
\[
0 \rightarrow \ker D_t \rightarrow E_t \xrightarrow{D_t} W_t^J \xrightarrow{\pi_t} \coker D_t \rightarrow 0
\]
and such that $E_t \cap \ker \Omega = \ker D_t \cap \ker \Omega=K_t$ for $t \in [0,1]$. Theorem \ref{Thm-Fredholm Compatibility} then provides us with a bundle $\tilde{E}$ over $[0,1]$ that contains $E$ as a sub-bundle, and such that $\ker \Omega|_{\tilde{E}_t} = K_t$, so that the quotient bundle $\frac{\tilde{E}}{K}$ is fiberwise symplectic. It follows that we may choose an $\Omega$-preserving connection $\nabla$ that also preserves the sub-bundle $K$. Let us write
\[
P^{\nabla}_t: \tilde{E}_0 \rightarrow \tilde{E}_t
\]
for the associated parallel transport map from $\tilde{E}_0$ to $\tilde{E}_t$. This map preserves both $\Omega$ and $K$ by construction, and $\tilde{E}_0$ is $J_0$-invariant, again by construction. We induce a complex structure $J_0^S$ on $\tilde{E}_1$ by parallel transport, by setting 
\[
J_0^S:= P^{\nabla}_1 \circ J_0|_{\tilde{E}_0} (P^{\nabla}_1)^{-1}.
\]
Since $D_1$ is surjective by hypothesis, the exact sequence above implies that $E_1$ splits as
\[
E_1 \simeq \ker D_1 \oplus W^J_1 ,
\]
and hence
\[
\tilde{E}_1 \simeq \ker D_1 \oplus W^J_1 \oplus B_1
\]
for some finite-dimensional vector space $B_1 \simeq \frac{\tilde{E}_1}{E_1}$. The theorem follows once we establish the following lemma.
\begin{lemma}
$\Omega|_{\ker D_1} \in \Lambda^2((\ker D_1)^*)$ is $J_0^S$-folded.
\end{lemma}
\begin{proof}
Let us write $\tilde{\Omega}:= \Omega|_{\tilde{E}_1} \in \Lambda^2(\tilde{E}_1^*)$. Clearly, $\tilde{\Omega}$ pulls back to $\Omega|_{\ker D_1}$ on $\ker D_1$. Moreover, $\tilde{\Omega}$ is $J^S_0$-compatible, because $(P_1^{\nabla})^*\tilde{\Omega} = \Omega|_{\tilde{E}_0}$, and $(P_1^{\nabla})^*J^S_0=(J_0)|_{\tilde{E}_0}$, and $\Omega|_{\tilde{E}_0}$ is $(J_0)|_{\tilde{E}_0}$-compatible. It remains to check that 
\[
\ker \tilde{\Omega} = J_0^S \ker (\Omega|_{\ker D_1}) \cap \ker D_1.
\] 
To see this, first note that $\ker \tilde{\Omega} = K_1 = \ker D_1 \cap \ker \Omega$ and $K_1$ is $J_0^S$-invariant, because $P_1^{\nabla}(K_0)=K_1$, and $K_0 = \ker D_0 \cap \ker \Omega$ is $J_0$-invariant. Thus, we see that $K_1 \subseteq \ker (\Omega|_{\ker D_1})$ and $J_0^S K_1 = K_1 \subseteq J_0^S \ker (\Omega|_{\ker D_1})$, so that 
\[
\ker \tilde{\Omega}=K_1 \subseteq J_0^S \ker (\Omega|_{\ker D_1}) \cap \ker D_1.
\]
To see that the reverse containment holds, let $\xi \in J_0^S \ker (\Omega|_{\ker D_1}) \cap \ker D_1$. Then we must have $J_0^S \xi \in \ker (\Omega|_{\ker D_1})$, and hence
\[
0 = \Omega(\xi,J_0^S \xi) = \tilde{\Omega}(\xi,J_0^S \xi).
\]
Since $\tilde{\Omega}$ is $J_0^S$-compatible, this implies that $\xi, J_0^S \xi \in \ker \tilde{\Omega}=K_1$.
\end{proof}

\end{proof}

The reasoning in the preceding section may easily be carried out parametrically in the standard way, in order to establish the following parametric version of Theorem \ref{Thm: Omega-compatible stable complex structure}
\begin{thm}\label{Thm: Parametric Omega-compatible stable complex structure}
Let $P$ be a compact Hausdorff space and let
\[
D: [0,1] \times P \rightarrow Fred(V_0,V_1)
\]
be a continuous map such that $D_{0,p} \in Hom_{\C}(V_0,V_1)$ for all $p \in P$, the homotopies $t \mapsto D_{t,p}$ are $\Omega$-compatible for each $p \in P$ and $\dim( \ker D_{t,p} \cap \ker \Omega)$ is constant in $(t,p) \in [0,1] \times P$. Then $\ker D_1 \rightarrow P$ is a finite-rank vector bundle with fiber $\ker D_{1,p}$ over $p \in P$, and there exists a stable complex structure $J^S_0$ that represents the canonical stable complex structure on each $D_{1,p}$. Moreover, $\Omega_0|_{\ker D_1}$ is $J^S_0$-folded.
\end{thm}

\section{Stratifications}\label{Sec: Stratifications}
\subsection{The iso-critical stratification}\label{SubSec-Iso-Critical}
For the remainder of this paper, in order to avoid orbi-mathematics, we will restrict our attention to \textit{somewhere injective} holomorphic curves $u: \Sigma \rightarrow M$. We write
\begin{align*}
\mathcal{M}^*_g(A,J)&:= \lbrace [j,u] \in \mathcal{M}_g(A,J): u \; is \;somewhere-injective \rbrace, \; and \\
\mathcal{M}^*_g(A,\mathcal{J})&:= \lbrace [j,u] \in \mathcal{M}_g(A,\mathcal{J}): u \; is \;somewhere-injective \rbrace.
\end{align*}
It will also be necessary to consider \textbf{unparametrized holomorphic curves with $m$ marked points}, defined as follows. For $m \geq 0$, we write
\[
C_m(\Sigma) := \lbrace (z_1, \ldots, z_m) \in \Sigma^m : z_i = z_j \Rightarrow i = j \rbrace
\] 
for the configuration space of $m$ distinct ordered points on $\Sigma$. This is acted upon by $Diff(\Sigma)$ via $\phi \cdot (z_1,\ldots,z_m) = (\phi^{-1}(z_1),\ldots,\phi^{-1}(z_m))$. We will frequently write $\vec{z}:=(z_1,\ldots,z_m)$. We define
\begin{align*}
\mathcal{M}_{g,m}(A,J) := (\bar{\partial}_J^{-1}(0)_A \times C_m(\Sigma))/ Diff_+(\Sigma), \;
\mathcal{M}_{g,m}(A,\mathcal{J}) := (\bar{\partial}^{-1}(0)_A \times C_m(\Sigma))/ Diff_+(\Sigma),
\end{align*}
where $\bar{\partial}_J^{-1}(0)_A$ denotes the component of $\bar{\partial}_J^{-1}(0)$ containing curves in the homology class $A$. $\mathcal{M}^*_{g,m}(A,J)$ and $\mathcal{M}^*_{g,m}(A,\mathcal{J})$ denote the corresponding spaces of somewhere injective marked curves.
\\ \\
For any $[j,u;\vec{z}] \in \mathcal{M}_{g,m}(A,J)$, by fixing a Teichm\"{u}ller slice $\mathcal{T}$ through $j$, we may lift any sufficiently small neighbourhood $\mathcal{V}$ of $[j,u;\vec{z}]$ to a neighbourhood $\tilde{\mathcal{V}}$ of $(j,u;\vec{z})$ in 
\begin{align}
\big(\bar{\partial}^{-1}_J(0) \times \lbrace \vec{z} \rbrace \big) \cap \big(\mathcal{T} \times W^{k,p}(\Sigma,M) \times \lbrace \vec{z} \rbrace \big) \subseteq \bar{\partial}^{-1}_J(0) \times C_m(\Sigma),
\end{align}
and identify $\mathcal{V}= \tilde{\mathcal{V}}/Aut(\Sigma,j,\vec{z})$ (recall that by definition every $j' \in \mathcal{T}$ agrees with $j$ inside some fixed neighbourhood $U \subseteq \Sigma$ of $Crit(u)$). Similarly, a neighbourhood $\mathcal{V}$ of $[j,u,J;\vec{z}] \in \mathcal{M}_{g,m}(A,\mathcal{J})$ may be lifted to neighbourhood $\tilde{\mathcal{V}}$ of $(j,u,J;\vec{z})$ in
\begin{align}\label{Eq: Univ moduli local model}
\big(\bar{\partial}^{-1}(0) \times \lbrace \vec{z} \rbrace \big) \cap \big(\mathcal{T} \times W^{k,p}(\Sigma,M) \times \mathcal{J} \times \lbrace \vec{z} \rbrace \big) \subseteq \bar{\partial}^{-1}(0) \times C_m(\Sigma),
\end{align}
For any $m \leq m'$, there is an obvious forgetful map
\[
\pi^{m'}_m: \mathcal{M}_{g,m'}(A,J) \rightarrow \mathcal{M}_{g,m}(A,J)
\]
given by retaining only the first $m$ marked points. This is a locally trivial fibration with fiber $C_{m'-m}(\Sigma \setminus \lbrace z_1, \ldots z_m \rbrace)$.
\\ \\
Given $J \in \mathcal{J}(M,\omega)$, and $\ell \geq 0$, we denote by $Jet_J^\ell(M)$ the space of $J$-holomorphic $\ell$-jets in $M$ (see \cite{Zem}), and write $Jet_{\mathcal{J}}^\ell(M)$ for the bundle over $\mathcal{J}_{\epsilon}$ whose fiber over $J \in \mathcal{J}_{\epsilon}$ is $Jet^{\ell}_J(M)$. For each $i = 1, \ldots,m$, the evaluation map at the $i$-th marked point
\begin{align*}
Ev^\ell_i: \mathcal{M}_{g,m}(A,\mathcal{J}) &\rightarrow Jet^{\ell}_{\mathcal{J}}(M) \\
[j,u,J;z_1,\ldots,z_m] &\mapsto (J,j^{\ell}_{z_i} u)
\end{align*}
is well defined. For any $\vl=(\ell_1,\ldots,\ell_m)$, $\ell_i \geq 0$, write $r= \max \lbrace \ell_1,\ldots,\ell_m \rbrace$. If $(k-r)p >2$ so that $W^{k,p}(\Sigma,M)$ embeds continuously into $C^r(\Sigma,M)$, we may define the $\vl$-jet evaluation map
\begin{align*}
 Ev^{\vl}:= Ev^{\ell_1}_1 \times \ldots \times Ev^{\ell_m}_m: \mathcal{M}_{g,m}(A,\mathcal{J})  &\rightarrow Jet^{\vl}_\mathcal{J}(M)  \\
 [j,u,J;\vec{z}] &\mapsto (J,j^{\ell_1}_{z_1} u, \ldots, j^{\ell_m}_{z_m} u),
\end{align*}
where we write $Jet^{\vl}_{\mathcal{J}}(M)$ for the bundle over $\mathcal{J}_\epsilon$ whose fiber over $J$ is $Jet^{\vl}_J(M):= Jet^{\ell_1}_J(M) \times \ldots \times Jet^{\ell_m}_J(M)$.
\\ \\
Write $Z_{\vl} \subseteq Jet^{\vl}_{\mathcal{J}}(M)$ for the set of $\vl$-jets of constant pseudoholomorphic maps. When working locally near a point $[j,u,J;\vec{z}] \in  \mathcal{M}_{g,m}(A,\mathcal{J})$, we will frequently work on a lifted neighbourhood $\tilde{\mathcal{V}}$ of $(j,u,J;\vec{z})$ as in \ref{Eq: Univ moduli local model} above. We may always fix a small neighbourhood $W \subseteq M$ of $\lbrace u(z_1), \ldots, u(z_m) \rbrace$, and consider only perturbations $J' \in \mathcal{J}$ of $J$ that agree with $J$ inside $W$. This lets us canonically identify $Jet^{\vl}_{J'}(W) \subseteq Jet^{\vl}_{J'}(M)$ with $Jet^{\vl}_{J}(W) \subseteq Jet^{\vl}_{J}(M)$, and as $Ev^{\vl}$ takes values in $Jet^{\vl}_{J'}(W)$ for $(j',u',J;\vec{z}) \in \tilde{V}$, it will prove a harmless abuse of notation to write 
\[
 Ev^{\vl}: \tilde{V} \rightarrow Jet^{\vl}_{J}(M),
\]
and $Ev^{\vl}: \mathcal{M}_{g,m}(A,\mathcal{J}) \rightarrow Jet^{\vl}_{J}(M)$, with this system of local identifications understood. 
\\ \\
A key point of folklore (see Lemma A.3 in \cite{Wendl23}) is that $Ev^{\vl}: \mathcal{M}^*_{g,m}(A,\mathcal{J}) \rightarrow Jet^{\vl}_{J}(M)$ is a submersion, and consequently the space
\[
\hat{\mathcal{M}}^*_{g,m}(A,\mathcal{J};\vl) := (Ev^{\vl})^{-1}(Z_{\vl})
\]
is a Banach submanifold of codimension $2n \sum_{i=1}^m \ell_i$ in $\mathcal{M}^*_{g,m}(A,\mathcal{J})$.
\[
\mathcal{M}^*_{g,m}(A,\mathcal{J};\vl):= \lbrace [j,u,J;\vec{z}] \in \hat{\mathcal{M}}^*_{g,m}(A,\mathcal{J}; \vl): Crit(u)= \lbrace z_1, \ldots, z_m \rbrace, \; ord(du;z_i) = \ell_i \rbrace
\]
is then easily seen to be an open subset of $\hat{\mathcal{M}}^*_{g,m}(A,\mathcal{J};\vl)$. Writing 
\[
\mathcal{M}^*_{g,m}(A,J;\vl):= \lbrace [j,u;\vec{z}] \in \mathcal{M}^*_{g,m}(A,J): Crit(u)= \lbrace z_1, \ldots, z_m \rbrace, \; ord(du;z_i) = \ell_i \rbrace
\]
we obtain by standard arguments
\begin{thm}[cf. Appendix A of \cite{Wendl23}]\label{Thm:marked iso-critical stratification}
For any $\vl$, there is a generic set $\mathcal{J}_{reg,\vl}(M,\omega) \subseteq \mathcal{J}(M,\omega)$ such that for any $J \in \mathcal{J}_{reg,\vl}$, 
\[
\mathcal{M}^*_{g,m}(A,J; \vl)
\]
is a submanifold of $\mathcal{M}^*_{g,m}(A,J)$ of codimension $2n \sum_{i=1}^m \ell_i$.
\end{thm}

Given $J_0, J_1 \in \mathcal{J}(M,\omega)$, we write $\mathcal{J}(J_0,J_1)$ for (some Banach space completion of) the space of $1$-parameter families $\lbrace J_t\rbrace_{t \in [0,1]} \subseteq \mathcal{J}(M,\omega)$ from $J_0$ to $J_1$, and we write
\begin{align*}
\mathcal{M}^*_{g,m}(A,\lbrace J_t \rbrace_{t \in [0,1]})&:= \lbrace (t,[j,u,J_t;\vec{z}]) \in [0,1] \times \mathcal{M}^*_{g,m}(A, J_t) \rbrace, \\
\mathcal{M}^*_{g,m}(A,\lbrace J_t \rbrace_{t \in [0,1]};\vl)&:= \lbrace (t,[j,u,J_t;\vec{z}]) \in [0,1] \times \mathcal{M}^*_{g,m}(A, J_t;\vl) \rbrace.
\end{align*}
By parametrized versions of the same arguments establishing Theorem \ref{Thm:marked iso-critical stratification} one can show
\begin{thm}\label{Thm:marked iso-critical stratification cobordism}
Fix some $\vl$ and suppose that $J_0, J_1 \in \mathcal{J}_{reg,\vl}(M,\omega)$. There exists a generic set $\mathcal{J}_{reg,\vl}(J_0,J_1)$ such that for any $\lbrace J_t \rbrace_{t \in [0,1]} \in \mathcal J_{reg,\vl}(J_0,J_1)$, 
\[
\big( \mathcal{M}^*_{g,m}(A,\lbrace J_t \rbrace_{t \in [0,1]}), \mathcal{M}^*_{g,m}(A,\lbrace J_t \rbrace_{t \in [0,1]}; \vl) \big),
\]
is a cobordism from $( \mathcal{M}^*_{g,m}(A,J_0), \mathcal{M}^*_{g,m}(A,J_0; \vl))$ to $( \mathcal{M}^*_{g,m}(A,J_1), \mathcal{M}^*_{g,m}(A,J_1; \vl))$.
\end{thm}
Writing
\begin{align*}
\mathcal{J}_{iso}(M,\omega):=\cap_{m \geq 0} \cap_{\substack{\vl = (\ell_1, \ldots, \ell_m): \\ \ell_i \geq 1}} \mathcal{J}_{reg,\vl}(M,\omega), \; and  \\
\mathcal{J}_{iso}(J_0,J_1):= \cap_{m \geq 0} \cap_{\substack{\vl = (\ell_1, \ldots, \ell_m): \\ \ell_i \geq 1}} \mathcal{J}_{reg,\vl}(J_0,J_1)
\end{align*}
defines residual sets for which the iso-critical moduli spaces and cobordisms are all simultaneously submanifolds.

Moreover, as we will remark in the course of this section
\begin{prop}
For $A \neq 0$ and $J \in \mathcal J_{reg,\vl}$, $\mathcal{M}^*_{g,m}(A,J;\vl) \subseteq \mathcal{M}^*_{g,m}(A,J)$ intersects the fibers of $\pi^m_0$ cleanly, i.e., $T_{[j,u;z]} \mathcal{M}^*_{g,m}(A,J;\vl) \cap \ker d \pi^m_0 = \lbrace 0 \rbrace$.
\end{prop}
Thus the space of unparametrized (unmarked) simple $\vl$-critical curves
\[
\mathcal{M}^*_g(A,J;\vl) := \pi^m_0(\mathcal{M}^*_{g,m}(A,J;\vl) )
\]
is a submanifold of $\mathcal{M}^*_g(A,J)$ of codimension
\[
\codim \mathcal{M}^*_g(A,J; \vl) = \codim \mathcal{M}^*_{g,m}(A,J;\vl) - 2m.
\]

Of course, these imply the obvious parallel statements in the space of unmarked curves:
\begin{cor}\label{Cor: Non-marked isocritical generic regularity}
For any $\vl$, there is a generic set $\mathcal{J}_{reg,\vl}(M,\omega) \subseteq \mathcal{J}(M,\omega)$ such that for any $J \in \mathcal{J}_{reg,\vl}$, 
\[
\mathcal{M}^*_{g}(A,J; \vl)
\]
is a submanifold of $\mathcal{M}^*_{g}(A,J)$ of codimension $(2n \sum_{i=1}^m \ell_i) - 2m$.
\end{cor}
and 
\begin{cor}
Fix some $\vl$ and suppose that $J_0, J_1 \in \mathcal{J}_{reg,\vl}(M,\omega)$. There exists a generic set $\mathcal{J}_{reg,\vl}(J_0,J_1)$ such that for any $\lbrace J_t \rbrace_{t \in [0,1]} \in \mathcal J_{reg,\vl}(J_0,J_1)$, 
\[
\big( \mathcal{M}^*_{g}(A,\lbrace J_t \rbrace_{t \in [0,1]}), \mathcal{M}^*_{g}(A,\lbrace J_t \rbrace_{t \in [0,1]}; \vl) \big),
\]
is a cobordism from $( \mathcal{M}^*_{g}(A,J_0), \mathcal{M}^*_{g}(A,J_0; \vl))$ to $( \mathcal{M}^*_{g}(A,J_1), \mathcal{M}^*_{g}(A,J_1; \vl))$.
\end{cor}

\begin{prop}
Let $J \in \mathcal{J}_{reg,iso}$. If $\mathcal{M}^*_{g}(A,J)$ is compact, then 
\[
\pi^m_0|_{\mathcal{M}^*_{g,m}(A,J;\vl)}: \mathcal{M}^*_{g,m}(A,J;\vl) \rightarrow \mathcal{M}^*_g(A,J)
\]
defines a pseudocycle in $\mathcal{M}^*_{g}(A,J)$. Moreover, for any $J_0, J_1 \in \mathcal{J}_{reg,iso}$, if there exists $\lbrace J_t \rbrace \in \mathcal{J}_{reg,iso}(J_0,J_1)$ such that $\mathcal{M}^*_g(A,\lbrace J_t \rbrace)$ is compact, then the two associated pseudocycles are bordant.
\end{prop}
\begin{proof}
This is morally obvious, and certainly known to experts, but we sketch a proof for the convenience of the reader. Let us prove that $\pi^m_0|_{\mathcal{M}^*_{g,m}(A,J;\vl)}: \mathcal{M}^*_{g,m}(A,J;\vl) \rightarrow \mathcal{M}^*_g(A,J)$ defines a pseudocycle under the given hypothesis. Suppose that $[j_n.u_n;\vec{z}_n] \in \mathcal{M}^*_{g,m}(A,J;\vl)$ has no convergent subsequence, and consider $[j_n,u_n] = \pi^{m}_0([j_n.u_n;\vec{z}_n]) \in \mathcal{M}^*_{g}(A,J)$. Since $\mathcal{M}^*_{g}(A,J)$ is compact by hypothesis, up to passing to a subsequence, $[j_n,u_n] \rightarrow [j_*,u_*] \in \mathcal{M}^*_{g}(A,J)$. $\pi^m_0$ is a locally trivial fibration with model fiber $C_m(\Sigma)$, so we may choose a neighbourhood $\mathcal{U} \subseteq \mathcal{M}^*_{g}(A,J)$ of $[j_*,u_*]$ and write 
\[
[j_n.u_n;\vec{z}_n] \in \mathcal{U} \times C_m(\Sigma) \simeq (\pi^{m}_0)^{-1}(\mathcal{U}).
\]
After passing to a subsequence, it is either the case that $z_n$ leaves every compact subset of $C_m(\Sigma)$, or else $\vec{z}_n$ converges to some $\vec{z}_* \in C_m(\Sigma)$. In this latter case, up to passing to another subsequence, $[j_n.u_n;\vec{z}_n] \rightarrow [j_*,u_*;\vec{z}_*] \in  \mathcal{M}^*_{g,m}(A,J)$. Recall that $\mathcal{M}^*_{g,m}(A,J;\vl) \subseteq \hat{\mathcal{M}}^*_{g,m}(A,J;\vl) = (Ev^{\vl})^{-1}(Z_{\vl})$, and $Z_{\ell}$ is closed. Thus, $[j_*,u_*;\vec{z}_*] \in \hat{\mathcal{M}}^*_{g,m}(A,J;\vl) \setminus \mathcal{M}^*_{g,m}(A,J;\vl)$, which implies that $Z(du_*) > Z(du_n) = \sum_{i=1}^m \ell_i$. That is, $[j_*,u_*;\vec{z}_*] \in \mathcal{M}^*_{g,m}(A,J;\ell_1',\ldots,\ell_m')$, with $\sum_{i=1}^m \ell_i' > \sum_{i=1}^m \ell_i$. Since
 \[
 \dim \mathcal{M}^*_{g,m}(A,J;\vl) - \dim \mathcal{M}^*_{g,m}(A,J;\ell_1',\ldots,\ell_m') = 2n(\sum_{i=1}^m (\ell_i - \ell_i'),
 \]
 this implies that the limits of such sequences in $\mathcal{M}^*_g(A,J)$ form a subset of dimension at most $\dim \mathcal{M}^*_{g,m}(A,J;\ell_1',\ldots,\ell_m') -2n$. 
 \\ \\
It remains to consider the limits of subsequences $[j_n,u_n;\vec{z}_n] \in \mathcal{U} \times C_m(\Sigma)$ such that $[j_n,u_n] \rightarrow [j_*,u_*]$, for which $\vec{z}_n$ leaves every compact subset of $C_m(\Sigma)$. This implies that some collection of the critical points of the $u_n$ collide in the limit. Suppose that some collection $\lbrace z_{i,n} \rbrace_{i \in I}$ collide at the point $z_*  \in \Sigma$ in the limit. We want to prove that
\begin{lemma}
\[
ord(z_*;du_*) \geq \sum_{i \in I} ord(z_{i,n};du_n) = \sum_{i \in I} \ell_i.
\]
\end{lemma}
\begin{proof}
To this end, we fix local holomorphic coordinates $\phi: (U,0) \rightarrow (\Sigma,z_*)$ and a compatible holomorphic trivialization $\Phi: U \times \C^n \rightarrow Hom_{\C}(T\Sigma,(u_*)^*TM)|_{U}$. Of course, the restriction of $du_*$ to $\phi(U)$ gives a holomorphic section in this trivialization. We then consider the bundle $\mathcal{Hom_{\C}} \rightarrow \mathcal{M}^*_g(A,J)$ whose fiber over $[j,u]$ is $Hom_{\C}(T\Sigma,,u^*TM)$, and choose a $J$-linear connection $\nabla$. Up to shrinking $\mathcal{U}$, we may trivialize $Hom_{\C}(T\Sigma,u^*TM)$ over $\mathcal{U}$ via parallel transport and obtain
\[
\Psi: Hom_{\C}(T\Sigma,,u^*TM)|_{\mathcal{U}} \xrightarrow{\simeq} \mathcal{U} \times Hom_{\C}(T\Sigma,(u_*)^*TM).
\]
In this trivialization, we have that $(D_u)_{loc} = \bar{\partial}$. Since $du_n$ is a holomorphic section of $Hom_{\C}(T\Sigma,(u_n)^*TM)$ for each $n \in \N$ (when equipped with its natural holomorphic structure), for sufficiently large $n$, $\Psi(u_n,du_n)=(u_n,\tau_n)$, where $\tau_n$ satisfies
\[
\bar{\partial}(\tau_n(\partial_s)) + C_n \tau_n(\partial_s) =0,
\]
and $(\Psi^{-1}C_n)$ is the complex anti-linear part of 
\[
(\Psi^{-1}D_n)(\xi):=P_n^{-1} \circ \nabla_\xi \circ P_n - \nabla_\xi,
\]
with $P_n: (u_*)^*TM \rightarrow u_n^*TM$ denoting parallel transport with respect to $\nabla$. The Carleman similarity principle then implies that for each $n \in \N$ up to shrinking $U \subseteq \Sigma$ to $U_n$ if necessary, there exists
\[
\Phi_n \in W^{1,p}(U,Hom_\R(\C^n,\R^{2n}), \; and \; \sigma_n: U \rightarrow \C^n,
\]
with $\Phi_n(z)$ invertible for all $z \in U$, and $\sigma_n$ holomorphic
\[
\tau_n = \Phi_n \circ \sigma_n.
\]
By repeating the proof of the Carleman similarity principle (as given in the proof of Theorem 2.3.5 in \cite{McDSa}, for example) while keeping track of the dependence of $\Phi_n$ on $C_n$ and the dependence of $\sigma_n$ on $C_n$ and $\tau_n$, together with the smoothness of the dependence of $C_n$ and $\tau_n$ on $n$, we may deduce that the diameter of $U_n$ is uniformly bounded below, and $\Phi_n$ and $\sigma_n$ depend continuously on $n$. It is easy to see that $ord(z_{i,n},\sigma_n) = ord(z_{i,n},\tau_n)$, and so the result follows from the corresponding statement that
\[
ord(z_*,\sigma_*) \geq \sum_{i \in I} ord(z_{i,n},\sigma_n),
\]
when $(\sigma_n)$ is a convergent sequence of holomorphic functions with zeroes $z_{i,n} \in U$ of order $ord(z_{i,n},\sigma_n) = \ell_i$.
\end{proof}
It follows that there exists some $0< m' < m$, and some $\vl'=(\ell_1',\ldots,\ell_{m'}')$ with 
\[
\sum_{i=1}^{m'} \ell_i' \geq \sum_{i=1}^m \ell_i
\]
such that $[j_*,u_*] \in \mathcal{M}^*_g(A,J;\vl')$. By Corollary \ref{Cor: Non-marked isocritical generic regularity} this is a submanifold of $\mathcal{M}^*_g(A,J)$ and
\begin{align*}
\dim \mathcal{M}^*_g(A,J; \vl) - \dim \mathcal{M}^*_g(A,J; \vl') &= \codim \mathcal{M}^*_g(A,J; \vl') - \codim \dim \mathcal{M}^*_g(A,J; \vl) \\
&= 2n(\sum_{i=1}^{m'} \ell_i' - \sum_{i=1}^m \ell_i) + 2(m-m') \\
&\geq 2(m-m') \geq 2,
\end{align*}
so it follows once more that such limits form a subset of dimension at most $\dim \mathcal{M}^*_g(A,J; \vl) -2$, and hence $\mathcal{M}^*_g(A,J; \vl)$ defines a pseudocycle as claimed. The claim that compact cobordisms define a cobordism of pseudocycles follows by the same line of argument.
\end{proof}

\subsection{The tangent degeneracy stratification of an iso-critical stratum}\label{SubSec-Tangent-Degen}
The results of the previous sections show that for $J \in \mathcal{J}_{reg,iso}(M,\omega;A)$, $\mathcal{M}^*_g(A,J)$ is a smooth manifold admitting a natural closed $2$-form $\bar{\Omega}$, and is stratified by the iso-critical pseudocycles $\mathcal{M}^*_{g}(A,J;\vl)$ as $\vl$ varies among admissible tuples. This stratification is crucial in studying the topology of $\bar{\Omega}$ on $\mathcal{M}^*_g(A,J)$, since the generalized tangent-normal splittings change topological type, and the normal Cauchy-Riemann operator does not vary smoothly along variations of curves that are not confined to a given stratum. 

\subsubsection{The bundle $\mathcal{K}$ and its natural filtration}\label{SubSubSec-the-bundle-K}
For $[j,u] \in \mathcal{M}^*_g(A,J)$, let us write
\[
\mathcal{K}_{[j,u]} := \ker \bigg( \bar{\pi}^{N_u}: \frac{\ker D \bar{\partial}_J(j,u)}{\mathfrak{aut}(\Sigma,j) \rightarrow \ker D^N_u} \bigg).
\]
If $[j,u]$ is regular, then $\mathcal{K}_{[j,u]} \subseteq T_{[j,u]} \mathcal{M}^*_g(A,J)$, and if we choose an $Aut(\Sigma,j)$-invariant Teichm\"{u}ller slice $\mathcal{T}$ through $j$, we have the identification
\[
\mathcal{K}_{[j,u]} \simeq \frac{\ker{G_u^\mathcal{T} + D^T_u}}{\mathfrak{aut}(\Sigma,j)}.
\]
In general, $\mathcal{K}_{[j,u]}$ does not vary smoothly with $[j,u]$. Indeed, $\mathcal{K}_{[j,u]}$ is a vector space of dimension $2 Z(du)$, and $Z(du) = \sum_{i=1}^m \ell_i$, so one cannot hope that this bundle should even be of constant rank if we vary across different iso-critical strata. However, in \cite{Wendl23}, Wendl has shown that inside of a given iso-critical stratum, these objects do vary smoothly \footnote{In fact, Wendl shows that they vary smoothly on \textit{iso-symmetric strata}, which is the appropriate setting when considering multiply-covered curves. Since we restrict to somewhere-injective curves in this article, we will not work in this level of generality.}. Using a symplectic connection when one transports vector fields, the argument for Lemma 6.4 in \cite{Wendl23} establishes 
\begin{lemma}[cf. Lemma 6.4 of \cite{Wendl23}]\label{Lemma: Wendl triv}
Any $[j,u,J] \in \mathcal{M}_g(A,\mathcal{J}_{\ep};\vl)$ admits an open neighbourhood $\mathcal{V} \subseteq {M}_g(A,\mathcal{J}_{\ep};\vl)$ with a smooth family of symplectic vector bundle isomorphisms 
\[
v^*TM \xrightarrow{\simeq} u^*TM, \; for \; v \in \mathcal{V},
\]
mapping $(N_v,\omega|_{N_{v}})$ isomorphically to $(N_{u},\omega|_{N_{u}})$.
\end{lemma}
\begin{cor}\label{Cor: Smooth variation over isocritical strata}
$\pi^{N_u}: (\Gamma(u^*TM),\Omega^{CKP}_u) \rightarrow (\Gamma(N_u),\Omega^{CKP}_u)$ and $D_u^N$ depend smoothly on $[j,u,J] \in \mathcal{M}^*_{g}(A,\mathcal{J};\vl)$.
\end{cor}
Together with the smoothness of $\Omega^{CKP}$, this immediately implies that the spaces $\mathcal{K}_{[j,u]}$ fit together to form a locally trivial fiber bundle $\mathcal{K}$ over $\mathcal{M}^*_{g}(A,\mathcal{J};\vl)$, whose fiber over $[j,u,J]$ is $\mathcal{K}_{[j,u]}$. In order to describe the behaviour of elements of $\mathcal{K}$ near critical points of the underlying pseudoholomorphic curve $[j,u]$, fix holomorphic coordinates on open neighbourhoods $U_i \subseteq \Sigma$ of each $z_i \in Crit(u)$, and holomorphic trivializations of $T \Sigma$ and $T_u$ over $U_i$, such that in the induced local coordinates, we have
\[
(du)_{loc}(z) = z^{\ell_i}.
\]
For any tuple $\vec{d}=(d_1,\ldots, d_m)$, $d_i \in \Z$, we may define 
\[
W^{k,p,\vec{d}}(T\Sigma,Crit(u))
\]
to be the space of sections $v$ of $T(\Sigma \setminus Crit(u))$ that are $W^{k,p}_{loc}$ on $\Sigma \setminus Crit(u)$, and such that in the above local coordinates the map
\[
z \mapsto z^{d_i}v_{loc}(z) 
\]
is in $W^{k,p}$ (cf. p. 382 of \cite{Wendl}). These choices can be made to vary smoothly with $[j,u,J] \in \mathcal{M}^*_g(A,\mathcal{J};\vl)$, so that we obtain a bundle $\mathcal{W}^{k,p,\vec{d}}(T\Sigma)$ over $\mathcal{M}^*_{g}(A,\mathcal{J};\vl)$.
\\ \\
Given $[j,u,J] \in \mathcal{M}_{g}(A,\mathcal{J}_{\ep};\vl)$, if we fix an $Aut(\Sigma,Crit(u),j)$-invariant Teichm\"{u}ller slice $\mathcal{T}$ through $j$, we may identify any sufficiently small neighbourhood $\mathcal{V} \subset \mathcal{M}_{g}(A,\mathcal{J}_{\ep};\vl)$ of $[j,u,J]$ with a neighbourhood $\tilde{\mathcal{V}}$ of $(j,u,J;\vec{z})$ in 
\begin{align}\label{Eqn: Fixed slice}
\big(\mathcal{T} \times W^{k,p}(\Sigma,M) \times \mathcal{J}_{\epsilon} \times  \lbrace \vec{z} \rbrace \big) \bigcap (Ev^{\vl})^{-1}(Z_{\vl}) &\subseteq \bar{\partial}^{-1}(0) \times \lbrace \vec{z} \rbrace,
\end{align}
where $\vec{z}=(z_1,\ldots,z_m)$ is some ordering of the critical points $\lbrace z_1, \ldots, z_m \rbrace = Crit(u)$. In particular, the critical points of a pseudoholomorphic curve do not move or change order as we vary in this chart for $\mathcal{V}$.  Consequently, we obtain a smooth local trivialization over $\mathcal{V}$ of the bundle $\mathcal{W}^{k,p,\vec{d}}(T\Sigma)$, whose fiber over $[j',u',J']$ is $W^{k,p,\vec{d}}(T\Sigma,Crit(u'))$:
\[
\Psi: \mathcal{W}^{k,p,\vec{d}}(T\Sigma)|_{\mathcal{V}} \xrightarrow{\simeq} \mathcal{V} \times W^{k,p,\vec{d}}(T\Sigma,Crit(u)).
\] 
Similarly, we obtain a smooth local trivialization over $\mathcal{V}$ of the bundle $\mathcal{W}^{k,p}(T)$ over $\mathcal{M}_g(A,\mathcal{J}_{\ep};\vl)$ whose fiber over $[j',u',J']$ is $W^{k,p}(T_{u'})$:
\[
\Phi: \mathcal{W}^{k,p}(T)|_{\mathcal{V}} \xrightarrow{\simeq} \mathcal{V} \times W^{k,p}(T_u).
\] 
Note that $du': W^{k,p,\vl}(T\Sigma,Crit(u')) \rightarrow W^{k,p}(T_{u'})$ is an isomorphism for every $[j',u',J'] \in \mathcal{M}_g(A,\mathcal{J}_{\ep};\vl)$. Following Wendl in Section 3.4 of \cite{Wendl}, we define a subspace 
\[
P \subset W^{k,p,\vl}(T\Sigma,Crit(u))
\]
spanned by smooth sections on $\Sigma \setminus Crit(u)$, supported near $Crit(u)$, and such that in our chosen holomorphic trivialization near $z_i \in Crit(u)$, any such section takes the form
\begin{align}\label{eq:principal_part}
&\sum_{j=1}^{\ell_i} \frac{c_j}{z^j}, \; c \in \C.
\end{align}
Note that $P$ obviously has $\dim_{\R} P = 2 Z(du)$. For any $[j',u',J'] \in \mathcal{V}$, following the proof of 3.15 in \cite{Wendl}, we see that any $(y,v) \in \ker (G_{u'} + D^T_{u'})$ must have $v= du'(\Psi^{-1}_{u'}v_\Sigma) \in W^{k,p}(T_{u'})$, with $v_\Sigma \in W^{k,p,\vl}(T \Sigma,Crit(u))$ meromorphic with principal part of the form given by Expression \ref{eq:principal_part} in our holomorphic trivialization near $z_i \in Crit(u)$, so there is a map
\begin{align}\label{Eqn: Principal part map}
pp_{(j',u')}=pp: \ker (G_{u'} + D^T_{u'}) &\rightarrow P
\end{align}
where $pp(v)$ is the unique element of $P$ such that $v_{\Sigma} - pp(v)$ extends holomorphically over a neighbourhood of $z_i \in Crit(u)$. This map is obviously linear and varies smoothly with $(j',u') \in \mathcal{V}$. 
We claim
\begin{prop}
\[
\ker pp = aut(\Sigma,j)
\]
\end{prop}
\begin{proof}
Without loss, we may assume that $(j',u')=(j,u)$. Clearly $aut(\Sigma,j) \subseteq \ker pp$, so it suffices to prove the reverse inclusion. Let $(y,v) \in \ker pp$. Thus $y \in T_j \mathcal{T}$ for a Teichm\"{u}ller slice through $j$, and $v=du(v_\Sigma)$ for $v_\Sigma \in  W^{1,p,\vl}(T \Sigma,Crit(u))$ with vanishing principal part. This implies that in fact $v_{\Sigma} \in  W^{k,p}(T \Sigma)$, with $v_{\Sigma}$ holomorphic on the neighbourhood $U$ of $Crit(u)$. It is not hard to verify that for any smooth vector field $X$ on $\Sigma$
\[ 
D_u^T(du(X)) = -J \circ du \circ \mathcal{L}_X j,
\]
so that 
\[
0= J \circ du \circ \mathcal{L}_{v_\Sigma} j + D_u^T(v).
\]
Consequently, since $(y,v) \in \ker(G_u + D_u^T)$,
\begin{align*}
J \circ du \circ (y - \mathcal{L}_{v_\Sigma} j) &= (J \circ du \circ y + D_u^T v) - (J \circ du \circ \mathcal{L}_{v_\Sigma} j + D_u^T(v)) \\
&= 0
\end{align*}
Since $u$ is an immersion on an open dense set
\[
0= J \circ du \circ (y - \mathcal{L}_{v_\Sigma} j)
\]
implies that $y = \mathcal{L}_{v_\Sigma} j \in \im(D^\Sigma)$, but $\mathcal{T}$ is a Teichm\"{u}ller slice through $j$, so this implies that $y=0$. Consequently, we deduce $0=D^T_u(v)= du(D^\Sigma v_{\Sigma})$, so that $(y,v) = (0,du(v_\Sigma)) \in aut(\Sigma,j)$, as claimed.
\end{proof}
Through dimensional considerations, this immediately implies
\begin{cor}\label{cor: principal-part-isomorphism}
The induced map
\[
\bar{pp} : \frac{\ker(G_u+D_u^T)}{aut(\Sigma,j)} \rightarrow P
\]
is an isomorphism.
\end{cor}
We have the following useful consequence
\begin{prop}
For $A \neq 0$ and $J \in J_{reg,iso}(M,\omega)$, $\mathcal{M}^*_{g,m}(A,J;\vl) \subseteq \mathcal{M}^*_{g,m}(A,J)$ intersects cleanly with the fibers of the forgetful map
\[
\pi^m_0:  \mathcal{M}^*_{g,m}(A,J) \rightarrow \mathcal{M}^*_g(A,J).
\]
\end{prop}
\begin{proof}
Suppose that $[y,X;\vec{v}] \in T_{[j,u;\vec{z}]} \mathcal{M}^*_{g,m}(A,J;\vl)$ lies in $\ker d\pi^m_0$. We want to show that $[y,X;\vec{v}]=0$. Since 
\[
d\pi^m_0([y,X;\vec{v}]) = [y,X],
\]
we see that $[y,X] = 0 \in T_{[j,u]}  \mathcal{M}^*_g(A,J)$, and so $(y,X) \in \T_{(j,u)} \bar{\partial}_J^{-1}(0)$ is tangent to the orbit $Diff_+(\Sigma) \cdot (j,u)$. Thus, $X=du(X_\Sigma)$ for $X_{\Sigma} \in \mathcal{X}(\Sigma)$ and $y= \mathcal{L}_{X_\Sigma} j$. This clearly implies that $X$ has no generalized normal component, with respect to the splitting $u^*TM = T_u \oplus N_u$, ie. we see that $X \in \ker \pi^{N_u}$. Thus, $(y,X) \in \ker(G_u+D_u^T)$. Moreover, if $pp(y,X) \neq 0$, then $X_{\Sigma} \not \in \mathcal{X}(\Sigma)$ does not infinitesimally generate a diffeomorphism, which would contradict that $(y,X) \in T_{(j,u)} \big(Diff_+(\Sigma) \cdot (j,u) \big)$. So $(0,X) \in \ker pp = aut(\Sigma,j)$. But then $y=\mathcal{L}_X j =0$. Consequently, $[\mathcal{L}_X j, X]=0 \in T_{[j,u]}  \mathcal{M}^*_g(A,J)$.
\end{proof}
\begin{cor}
$\mathcal{M}^*_{g}(A,J;\vl) = \pi^m_0(\mathcal{M}^*_{g,m}(A,J;\vl))$ is a submanifold of $\mathcal{M}^*_{g}(A,J)$ of codimension $(2n \sum_{i=1}^m \ell_i) -2m$.
\end{cor}
We will now use $\bar{pp}$ to stratify $\mathcal{K}$ by pulling back the stratification of $P$ induced by the order of the singularities near $Crit(u)$. Concretely, for $I \subseteq \lbrace 1, \ldots,m \rbrace$, we write
\[
P_I = \bigoplus_{i \in I} P_{z_i}, 
\]
where $P_{z_i}$ consists of those sections of $P$ which vanish away from a small neighbourhood of $z_i$, and we then write
\[
\mathcal{K}_{I}:= \bar{pp}^{-1}(P_{I})
\]
Clearly, $\mathcal{K}_{I}$ does not depend on the choice of sections satisfying \ref{eq:principal_part} chosen to define $P$. When $I= \lbrace i \rbrace$ is a singleton, we write $\mathcal{K}_i:= \mathcal{K}_{\lbrace i \rbrace}$. For each $i \in I$, $P_{z_i}$ is itself filtered by the degree of singularity:
\[
P_{z_i} = \bigoplus_{j=1}^{\ell_i} P_{i,j},
\]
where $P_{i,j}$ is composed of sections of $P_{z_i}$ which have the form
\[
\frac{c_j}{z^j}, \;  c_j \in \C.
\]
in our fixed holomorphic neighbourhood near $z_i$. Write 
\[
P_i^k:= \bigoplus_{j=1}^{k} P_{i,j},
\]
so that 
\[
P_i^1 \subsetneq P_i^2 \subsetneq \ldots \subsetneq P_i^{\ell_i-1} \subsetneq P_i^{\ell_i} = P_{z_i},
\]
and define the quotient
\[
\bar{P}_i^k := \frac{P_{z_i}}{P_i^k}.
\]
For $I \subseteq [m]$, we will write
\begin{align*}
P_I^{low} &:= \bigoplus_{i \in I} P_i^{\ell_i-1}, \; and \\
\bar{P}_I^{top}&:= \frac{P_I}{P_I^{low}}.
\end{align*}
In view of Corollary \ref{cor: principal-part-isomorphism}, we may pull this filtration back to the vector bundle $\mathcal{K}$ and write
\begin{align*}
\mathcal{K}_I^{low} &:= \bar{pp}^{-1}(P_I^{low}), \\
\bar{\mathcal{K}}_I^{top} &:= \frac{\mathcal{K}_{I}}{\mathcal{K}_I^{low}}.
\end{align*}
We will write $\mathcal{K}^{low}:=\mathcal{K}_{[m]}^{low}$, $\mathcal{K}_i^{low}:=\mathcal{K}_{\lbrace i \rbrace}^{low}$, and similarly $\bar{\mathcal{K}}^{top}:=\bar{\mathcal{K}}_{[m]}^{top}$, $\bar{\mathcal{K}}_i^{top}:=\bar{\mathcal{K}}_{\lbrace i \rbrace}^{top}$. The interest of this filtration will be justified shortly by Proposition \ref{prop: K intersection characterization}, which tells us that vectors in $\mathcal{K}_i^{low}$ are always normal to the iso-critical stratum, and gives a precise characterization of when vectors in $\mathcal{K}_i$ are tangent to the isocritical stratum --- roughly speaking, this occurs when $u$ is ``very flat near $z_i$''. We first require a definition and a preparatory lemma.
\begin{defn}
Given a pseudo-holomorphic map $u: (\Sigma,j) \rightarrow (M,J)$, recall from \cite{Zem} that a \textbf{local representation} (of $u$) \textbf{with source $z \in \Sigma$ and target $u(z) \in M$} consists of
\begin{enumerate}
\item a holomorphic chart
\[
\phi: (O,j) \rightarrow (U,i) \subseteq (\C,i),
\] 
with $\phi(z)=0$, where $O \subseteq \Sigma$ is a neighbourhood of $z$, and
\item a smooth chart
\[
\psi: \tilde{O} \rightarrow \R^{2n},
\]
with $\psi(u(z))=0$, and $(\psi_*J)_0 = i$, where $\tilde{O} \subseteq M$ is a neighbourhood of $u(z)$.
\end{enumerate}
Given such a local representation, we write $u_{loc}:= \psi \circ u \circ \phi^{-1}$. We will say that a local representation is \textbf{normalized} if in addition $(\psi_*J)_0=i$.
\end{defn}
\begin{lemma}\label{Lem: Local holomorphic estimate}
Let $u: (\Sigma,j) \rightarrow (M,J)$ be a pseudoholomorphic map, and suppose that $ord(du;z_i) = \ell$ for $z_i \in Crit(u)$. Then for any normalized local representation with source $z_i$ and target $u(z_i)$, there exists a holomorphic function $H: \C \rightarrow \C^n$ with $H(0) \neq 0$ such that
\[
u_{loc}(z) = \frac{z^{\ell+1}}{\ell+1} H(z) + O(z^{2\ell +2}).
\]
\end{lemma}
\begin{proof}
Fix any normalized local representation $((\phi,O),(\psi,\tilde{O}))$. The order of vanishing of $du_{loc}$ at $z_i$ is independent of this choice, so it is easy to see that
\[
du_{loc}(z) = O(z^{\ell}), \; and \; u_{loc}(z) = O(z^{\ell+1}).
\] 
The basic analytic point is that this implies that $(\bar{\partial} u_{loc})(z)= O(z^{2\ell+1})$. Indeed,
\[
\bar{\partial} u= \partial_s u + i \partial_t u = ((i-J)\circ u)\partial_t u,
\] 
with $J(u_{loc}(z))=i$, so the estimate follows directly from the orders of vanishing of $u_{loc}$ and $du_{loc}$ above. Consequently, if $P^{2 \ell+1}_{u,loc}: O \rightarrow \tilde{O}$ is the degree $2 \ell + 1$ Taylor polynomial of $u_{loc}$ based at $0$, then 
\[
(\bar{\partial} u_{loc})= \bar{\partial} P^{2 \ell+1}_{u,loc} + \bar{\partial} (u_{loc}- P^{2 \ell+1}_{u,loc}) = O(z^{2\ell+1}),
\]
and since $\bar{\partial} P^{2 \ell+1}_{u,loc}$ contains only terms of degree at most $2 \ell$, these must all vanish. Consequently, $P^{2 \ell+1}_{u,loc}$ is holomorphic. Since $u_{loc}$ vanishes to order $\ell+1$ at $0$, we may factor out a $\frac{z^{\ell+1}}{\ell+1}$ term and write
\[
u_{loc}(z) = P^{2 \ell +1}_{u,loc}(z) + O(z^{2 \ell+2}) = \frac{z^{\ell+1}}{\ell + 1}H(z) +  O(z^{2 \ell+2}), 
\]  
which proves the claim.
\end{proof}

\begin{prop}\label{prop: K intersection characterization}
Let $J \in \mathcal{J}_{reg,iso}(M,\omega)$, $[j,u] \in \mathcal{M}^*_g(A,J;\vl)$. For every $i \in [m]$,
\begin{enumerate}
\item $\mathcal{K}_i^{low} \cap T_{[j,u]} \mathcal{M}^*_g(A,J;\vl) = \lbrace 0 \rbrace$, and
\item 
\[
\mathcal{K}_i \cap  T_{[j,u]} \mathcal{M}^*_g(A,J;\vl) \neq \lbrace 0 \rbrace
\]
if and only if there exists a normalized local representative with source $z_i$ and target $u(z_i)$, such that
\[
du_{loc}(z) = z^{\ell_i} F(z) + O(|z|^{2 \ell_i +1})
\]
for $F: \C \rightarrow \C^n$ a holomorphic function with $j^{\ell}_0 F$ a constant jet.
\end{enumerate}
\end{prop}
\begin{proof}
Fix $i \in [m]$. We will write $\ell=\ell_i$ to simplify notation. Let $[j,u] \in \mathcal{M}^*_g(A,J;\vl)$. Recall that our definition of $P$ works at a lift $(j,u;\vec{z}) \in \bar{\partial}^{-1}(0) \times \lbrace \vec{z} \rbrace$ in a slice neighbourhood that keeps $\vec{z}=(z_1,\ldots,z_m)$ fixed, with $Crit(u) = \lbrace z_1, \ldots, z_m \rbrace$, as in \ref{Eqn: Fixed slice} above. In such a neighbourhood, variations are of the form $(y,\xi;\vec{0})$, which descend to $[y,\xi] \in T_{[j,u]} \mathcal{M}^*_g(A,J;\vl)$, and the differential of $Ev^{\ell_i}_i$ is simply evaluation of $\xi$ at $z_i$:
\[
d Ev^{\ell_i}_i((y,\xi;\vec{0})) = j_{z_i}^{\ell_i}\xi.
\]
Consequently, $dEv^{\ell_i}_i(y,\xi;\vec{0}) \in T Z_{\ell_i} = Z_{\ell_i}$ if and only if $j^{\ell_i}_{z_i} \xi$ is a constant jet.
\\ \\
Next, suppose that $[y,\xi] \in (\mathcal{K}_i)_{[j,u]}$, $[y,\xi] \neq 0$. We will pull $\xi$ back to $\Sigma$ and use this to choose coordinates for $\Sigma$ such that the jet evaluation is particularly simple. To do this, note that if $[y,\xi] \in \mathcal{K}_i$, then $\xi=du(v_\Sigma)$, where in our holomorphic coordinates near $z_i \in \Sigma$, identifying $z_i$ with $0$, any $v_\Sigma \in W^{1,p,\ell}(T \dot{\Sigma})$ takes the form
\[
v_{\Sigma}(z)=(\frac{c_1}{z} + \ldots + \frac{c_{d}}{z^{d}} +h(z)) \partial_z, \; c_1, \ldots, c_{d} \in \C,
\]
for $h$ a holomorphic function and $d \leq \ell$. Given such a meromorphic $v_{\Sigma}$, it is not hard to see that we may always find $\phi \in Diff_0(\Sigma)$, fixing $z_i$ and $j$ in a neighbourhood of $z_i$ such that $(\phi^* v_{\Sigma})(z)=z^{-d} \partial_z$ (here is a quick argument: the dual of $v_{\Sigma}$ is a holomorphic $1$-form $\alpha$ with a zero of order $d$, so it admits a local holomorphic primitive $g$ with a zero of order $(d+1)$. Any such holomorphic function can be brought into normal form $g(\psi(z))=\frac{z^{d+1}}{d+1}$ near its zero by some local biholomorphism $\psi$, and so $\psi^*\alpha = \psi^*dg = z^d$ and hence $\psi^*v_{\Sigma} = z^{-d} \partial_z$). Thus, after extending $\psi$ to a diffeomorphism $\phi \in Diff_0(\Sigma)$, we see that we may without loss of generality assume that $v_{\Sigma}(z)= z^{-d} \partial_z$ for some $d =1,\ldots,\ell$.
\\ \\
By Lemma \ref{Lem: Local holomorphic estimate}, if we fix any normalized target coordinates about $u(z_i)$, there is a holomorphic function $H: \mathcal{O} \rightarrow \tilde{\mathcal{O}}$ which is non-vanishing at $0$ such that
\[
u_{loc}(z) = \frac{z^{\ell+1}}{\ell+1} H(z) + O(|z|^{2 \ell +2}),
\]
and it follows readily that 
\[
du_{loc}(z) = z^{\ell} F(z) dz + O(|z|^{2 \ell +1})
\]
for $F: \C \rightarrow \C^n$ a holomorphic function with $F(0) \neq 0$. We may then compute
\[
\xi(z)=du_{z}(v_{\Sigma}) = (z^{\ell - d})F(z) + O(|z|^{2 \ell +1-d}),
\]
and so 
\[
j^{\ell}_0 \xi = \sum_{k=0}^{d}\frac{F^{(k)}(0)}{k!} z^{\ell - d+k} = z^{\ell -d} j^d_0 F.
\]
Thus, we see that if $d \leq \ell -1$, and $j^{\ell}_0 \xi$ is constant, then we must have $F(0)=0$, a contradiction. This proves item (1). To prove item (2), note that if $d=\ell$, then we have $j^{\ell}_0 \xi = j^{\ell}_0 F$, and so $j^{\ell}_0 \xi$ is constant if and only if $j^{\ell}_0 F$ is.
\end{proof}

\begin{prop}\label{prop: Complex invariance of intersection}
$T_{[j,u]} \mathcal{M}^*_{g}(A,J;\vl) \cap \mathcal{K}_{[j,u]}$ is $\mathbb{I} \oplus \tilde{J}$-invariant.
\end{prop}
\begin{proof}
Let $[y,X] \in  T_{[j,u]} \mathcal{M}^*_{g}(A,J;\vl) \cap \mathcal{K}_{[j,u]}$. ByProposition \ref{Prop: K is a complex invariant bundle}, we know that $[jy,JX] \in \mathcal{K}_{[j,u]}$. It remains to show that also $[jy,JX] \in T_{[j,u]} \mathcal{M}^*_{g}(A,J;\vl)$.
\\ \\
Since $y=0$ on a neighbourhood of the critical points by the definition of a Teichm\"{u}ller slice, this implies that $X$ is $J$-holomorphic on this neighbourhood. The map that takes the holomorphic $r$-jet at a point of a holomorphic section is $J$-holomorphic, so it follows that $j^r_{z_i} \tilde{J} X = J(z_i) j_{z_i}^r X$, so we see that $j_{z_i}^r J X$ is the jet of a constant map if and only if $j_{z_i}^r X$ is the jet of a constant map. Hence $dEv^{\vl}(JX) = j_{\vec{z}}^{\vl} J X$ is tangent to $Z_{\vl}$.
\end{proof}
We obtain the following immediate corollary of Propositions \ref{prop: K intersection characterization} Propositions \ref{Prop: K is a complex invariant bundle} and \ref{prop: Complex invariance of intersection}.
\begin{cor}\label{Cor: K dim alternative}
For any regular $[j,u] \in \mathcal{M}^*_{g}(A,J;\vl)$ and any $i=1,\ldots,m$,
\[
\dim \mathcal{K}^i \cap T_{[j,u]} \mathcal{M}_g(A,J;\vl) \in \lbrace 0, 2 \rbrace.
\]
\end{cor}

\begin{prop}
For $J \in \mathcal{J}_{iso}(M,\omega)$, $\mathcal{M}^*_{g}(A,J; \vl)$ is naturally a stably folded Hamiltonian manifold 
\[
\big(\mathcal{M}^*_{g}(A,J; \vl),J^S_{\vl},\bar{\Omega}|_{\mathcal{M}^*_{g}(A,J; \vl)} \big). 
\]
\end{prop}
\begin{proof}
Let us describe the stable almost complex structure $J^S_{\vl}$. Remark that the linearized Cauchy-Riemann operator at a constant map $c_p: \C \rightarrow (M,J)$, $c(z):=p$, is simply the ordinary Cauchy-Riemann operator for maps $\xi: \C \rightarrow (T_p M,J_p)$, and so it is not hard to see that the tangent bundle of $Jet^{\vl}_J(M)$ along $Z_{\vl}$ carries a natural almost complex structure $J_{jet}$ given by
\[
J_{jet} j^r_p \xi = j^r_p J \xi.
\]
The tangent bundle to $Z_{\vl}$ and its normal bundle are both easily seen to be invariant under $J_{jet}$. Let us write 
\[
q: TJet^{\vl}_J(M) \rightarrow \frac{TJet^{\vl}_J(M)}{ Z_{\vl}}
\]
for the quotient map so that for $[j,u;\vec{z}] \in \mathcal{M}^*_{g,m}(A,J;\vl)$,
\[
T_{[j,u;\vec{z}]} \mathcal{M}^*_{g,m}(A,J;\vl) = \ker q \circ dEv^{\vl}_{[j,u;\vec{z}]}.
\]

We may choose a finite cover $\lbrace B_{\alpha} \rbrace_{\alpha \in \Lambda} \subseteq \mathcal{M}^*_{g,m}(A,J;\vl)$ by open balls with compact closures, with $B_{\alpha}$ centered at $[j_{\alpha},u_{\alpha};\vec{z}_{\alpha}]$. For each $\alpha \in \Lambda$, we may choose an $Aut(\Sigma,j_{\alpha})$-invariant Teichm\"{u}ller slice $\mathcal{T}_{\alpha}$ and we may use an $\omega$- and $J$-preserving connection to trivialize $T \mathcal{B}^{k,p}$ and $\mathcal{E}^{k-1,p}$ over $B_{\alpha}$:
\begin{align*}
(T \mathcal{B}^{k,p}|_{B_{\alpha}}, \tilde{J},\Omega^{CKP}) &\simeq B_{\alpha} \times W^{k,p}(u^*TM,\tilde{J}_u,\Omega^{CKP}_u), \; and \\
(\mathcal{E}^{k-1,p}|_{B_{\alpha}}, \tilde{J}_{\mathcal{E}}) &\simeq B_{\alpha} \times \mathcal{E}_{(j,u)}^{k-1,p}, (\tilde{J}_{\mathcal{E}})_{(j,u)}).
\end{align*}
For any $[j',u';\vec{z}'] \in B_{\alpha}$, with respect to these trivializations we may write
\[
(D \bar{\partial}_J)_{(j',u'),loc} =: D_{(j',u')} \in Fred(T_j \mathcal{T}_{\alpha} \oplus W^{k,p}(u^*TM),\mathcal{E}_{(j,u)}^{k-1,p}),
\]
and $D_{(j',u')} \oplus (q \circ dEv^{\vl})$ is homotopic through Fredholm operators to the complex linear operator $D^{\C}_{(j',u')} \oplus (q \circ dEv^{\vl})$. Moreover, this homotopy is easily seen to be $\Omega$-compatible for $\Omega=0 \oplus \Omega^{CKP}_u \oplus 0$ by Example \ref{Rmk: compatible homotopy}. Consequently, the bundle $\ker D_{(j',u')} \oplus (q \circ dEv^{\vl})$ over $\mathcal{M}^*_{g,m}(A,J;\vl)$ admits a stable complex structure that is compatible with $\Omega$, and since $\mathfrak{aut}(\Sigma,j) \subseteq \ker D_{(j,u)} \oplus (q \circ dEv^{\vl})$ is a complex subbundle, lying in the kernel of $\Omega$, this induces a stable complex structure $J^S_{\vec{l},m}$ on the quotient
\[
\frac{\ker D_{(j,u)} \oplus (q \circ dEv^{\vl})}{\mathfrak{aut}(\Sigma,j)} \simeq T \mathcal{M}^*_{g,m}(A,J;\vl)
\]
that is $\bar{\Omega}_J \oplus 0$-compatible, and similarly, we may quotient out by the complex and isotropic subbundle $(T C_m(\Sigma),j)$ to obtain a stable complex structure $J^S_{\vl}$ on $T_{[j,u]} \mathcal{M}^*_{g,m}(A,J;\vl)$ that is $(\bar{\Omega}_J)_{[j,u]}$-folding. Along an iso-critical stratum $\mathcal{M}^*_g(A,J;\vl)$, $\mathcal{K} = \ker \bar{\Omega}_J$ has constant rank, and so we may apply the parametric compatible stabilization theorem given by Theorem \ref{Thm: Parametric Omega-compatible stable complex structure} on a finite covering in order to show that the pullback of $\bar{\Omega}_J$ to $\mathcal{M}^*_g(A,J;\vl)$ is stably folded.
\end{proof}

\begin{cor}
For $J \in \mathcal{J}_{iso}(M,\omega)$, $(\mathcal{M}^*_{g}(A,J),\tilde{J}^S,\bar{\Omega}_J)$ is a stably folded Hamiltonian manifold.
\end{cor}
\begin{proof}
There are two issues to overcome in applying the above strategy directly to $\mathcal{M}^*_{g}(A,J)$ (and in some sense, these two issues are the same issue in different guises). The first is that, since the generalized tangent-normal splitting does not vary smoothly across strata, it is impossible to symplectically trivialize $(\Gamma(u^*TM),\Omega^{CKP})$ across strata, so we cannot simply work in a single weakly Hermitian Banach vector space $(V_0,J_0,\Omega_0)=(V_{(j,u)},\tilde{J}_{j,u},\Omega_{j,u}^{CKP})$, but must instead allow $\Omega_0$ to vary with $p =[j_p,u_p] \in P = \mathcal{V} \cap \mathcal{M}^*_g(A,J)$, for $\mathcal{V}$ some small neighbourhood. This is not so much of an issue, since the arguments of Section \ref{Subsection: Compatibility} adapt straightforwardly to this parameter dependence \textit{assuming that the rank of $K_{p} = \ker D_{p,1} \cap \ker \Omega_p$ does not vary with $p \in P$}. Unfortunately, the rank of $\mathcal{K}_p$ does vary with $p \in P$, precisely because the complex degeneracies of $\bar{\Omega}_J$ jump across strata. Consequently, given a smooth family $\lbrace D_{p,t} \rbrace$, $(p,t) \in P \times [0,1]$ of $\Omega_p$-compatible homotopies as in Section \ref{Subsection: Compatibility}, let us write $P_{\vl}:= \widehat{\mathcal{M}}^*_{g}(A,J;\vl) \cap \mathcal{V}$ for the curves $[j,u] \in \mathcal{M}^*_{g}(A,J)$ having at least $m$ critical points $\lbrace z_1,\ldots, z_m \rbrace \subseteq Crit(u)$ with $ord(z_i;du) \geq \ell_i$. We introduce the partial ordering $(\ell_1,\ldots,\ell_m) \preceq (\ell_1',\ldots,\ell_{m'}')$ if $m \leq m'$ and $\ell_i \leq \ell_i'$, for $i \leq m$. Thus $\mathcal{M}^*_g(A,J;\vl)$ is an open and dense subset of $P_{\vl}$, whose closure contains $P_{\vl'}$ for all $\vl' \succeq \vl$. Note that 
\[
T_{[j,u]} \mathcal{M}^*_{g,m}(A,J;\vl) = \ker \bar{D}_{[j,u]} \cap \ker q^{\vl} \circ d \bar{Ev}^{\vl},
\]
where the overlines denote passing to the quotient by $Aut(\Sigma,j)$. The essential points to remark are that $q^{\vl} \circ d \bar{Ev}^{\vl}$ is complex-linear with respect to $\tilde{J}$ and the natural fiberwise complex structure $J^{\nu}_{\vl}$ on $T Jet^{\vl}_J(M)/TZ_{\vl}$, and also that if $\vl \preceq \vl'$, then 
\[
\ker q^{\vl'} \circ d \bar{Ev}^{\vl'} \subseteq \ker q^{\vl} \circ d \bar{Ev}^{\vl}.
\]
Consequently, we may construct a stabilizing bundle $(\tilde{E},\tilde{\nabla},\Omega)$, over $P \times [0,1]$ whose fiber $(\tilde{E}_{p,t},\tilde{\nabla}_{p},\Omega_p)$ contains $\ker D_{p,t}= \ker  \bar{D}_{[j_p,u_p],t}$, and that carries an $\Omega_p$-preserving connection $\tilde{nabla}_p$ in the $t$-direction inductively by starting at the deepest strata, say $\vl_*$ and constructing such a stabilizing bundle $(\tilde{E}^{\vl_*},\tilde{\nabla}^{\vl_*},\Omega)$ for the homotopies $\bar{D}_{(p,t)} \oplus  \ker q^{\vl_*} \circ d \bar{Ev}^{\vl_*}$ by a direct application of Theorem \ref{Thm: Parametric Omega-compatible stable complex structure} for all $p \in P^{\vl_*}$. Moving up a level in the partial order, to the next $P_{\vl} \supseteq P_{\vl'}$ then simply involves choosing a stabilization $(\tilde{E}^{\vl},\tilde{\nabla}^{\vl},\Omega)$ with $\tilde{E}^{\vl}_{p,t} \supseteq \bar{D}_{(p,t)} \oplus  \ker q^{\vl} \circ d \bar{Ev}^{\vl}$ which extends the bundle $(\tilde{E}_{p,t}^{\vl_*},\tilde{\nabla}_p^{\vl_*},\Omega)$ already defined along $P_{\vl_*}$. The complex linearity of the maps $q^{\vl} \circ d \bar{Ev}^{\vl}$ and the containment relationship between their kernels noted above allow us to choose the larger complex stabilizations $E^{\vl}_{p,t} = ( \bar{D}_{(p,t)} \oplus  \ker q^{\vl} \circ d \bar{Ev}^{\vl})^{-1}(W^J_{\vl})$ such that $E^{\vl}_{p,t} \supseteq E^{\vl_*}_{p,t} =  \ker q^{\vl_*} \circ d \bar{Ev}^{\vl_*})^{-1}(W^J_{\vl_*})$, and the proof of Theorem \ref{Thm-Fredholm Compatibility} adapts straightforwardly to show that the symplectic enlargement constructed therein may be chosen to extend the prescribed enlargement $(\tilde{E}_{p,t}^{\vl_*},\tilde{\nabla}_p^{\vl_*},\Omega)$ already defined along the closed set $P_{\vl_*}$. Proceeding inductively to the top stratum $P_{\vec{0}}$ provides the stabilizing bundle $(\tilde{E},\tilde{\nabla},\Omega)$ such that transport of $\tilde{J}_{p}$ by $\nabla$ from $\tilde{E}_{p,0}$ to $\tilde{E}_{p,1} \simeq \ker \bar{D}_{[j,u]} \oplus \R^k$ provides $ T_{[j,u]} \mathcal{M}^*_{g,m}(A,J)$ with a stable complex structure $\tilde{J}^S$ such that $\bar{\Omega}_J$ is $\tilde{J}^S$-folded, and which restricts to the stable complex structures provided by the homotopies $\lbrace \bar{D}_{p,t} \oplus d q^{\vl} \circ d \bar{Ev}^{\vl} \rbrace$ over $P_{\vl}$.
\end{proof}

\subsubsection{The tangent degeneracy stratification}\label{Section: Tangent degen}
We will stratify the iso-critical moduli space according to which critical points contribute to the intersection of $\mathcal{K}_u$ with $T_{[j,u]} \mathcal{M}_g(A,J;\vl)$ by defining
\[
\mathcal{F}^*_i(A,J;\vl):= \lbrace [j,u] \in \mathcal{M}_g^*(A,J;\vl): \; \mathcal{K}_i \cap T_{[j,u]} \mathcal{M}_g(A,J; \vl) \neq \lbrace 0 \rbrace \rbrace.
\]
In view of Corollary \ref{Cor: K dim alternative}, we have the identity
\[
\mathcal{F}^*_i(A,J;\vl)= \lbrace [j,u] \in \mathcal{M}_g^*(A,J;\vl): \; \dim (\mathcal{K}_i)_{[j,u]} \cap T_{[j,u]} \mathcal{M}_g(A,J; \vl) =2 \rbrace.
\]
The goal of this subsection is to prove the following transversality result.
\begin{thm}\label{thm: tangent-degen-strat}
For any $\vl$, there is a generic set $\mathcal{J}_{reg,flat}(M,\omega) \subseteq \mathcal{J}_{reg,iso}(M,\omega)$ such that for any $J \in \mathcal{J}_{reg,flat}$, and any $i =1,\ldots,m$
\[
\mathcal{F}^*_i(A,J;\vl)
\]
is a submanifold of $\mathcal{M}_g(A,J;\vl)$ of codimension $2\ell_i(n-1)$, and  for any $I \subseteq \lbrace 1 , \ldots, m \rbrace$ the intersection
\[
\mathcal{F}^*_I(A,J;\vl):= \bigcap_{i \in I} \mathcal{F}^*_i(A,J;\vl)
\]
is transverse, and hence defines a submanifold of codimension $(2\sum_{i \in I} \ell_i)(n-1)$. Moreover, for any $I \subseteq \lbrace 1,\ldots,m \rbrace$, 
\[
(\mathcal{F}^*_I(A,J;\vl),\tilde{J}^S,\bar{\Omega}_J)
\]
is a stably folded Hamiltonian manifold.
\end{thm}

We will also establish that generic homotopies of the almost complex structures give rise to stably folded Hamiltonian cobordisms.
\begin{thm}\label{thm: tangent-degen-cobord}
For any $\vl$, and any $I \subseteq [m]$, if $J_0,J_1 \in \mathcal{J}_{reg,flat}(M,\omega)$, then for a generic homotopy $\lbrace J_t \rbrace_{t \in [0,1]} \subset \mathcal{J}(M,\omega)$, 
\[
(\mathcal{F}^*_I(A,J_0;\vl),\tilde{J}_0^S,\bar{\Omega}_{J_0}) \; and \; (\mathcal{F}^*_I(A,J_1;\vl), \tilde{J}_1^S,\bar{\Omega}_{J_1})
\]
are cobordant through a stably folded Hamiltonian cobordism.
\end{thm}
Before proving Theorems \ref{thm: tangent-degen-strat} and \ref{thm: tangent-degen-cobord}, we establish some preparatory lemmas. 

\begin{lemma}\label{lem: tangent-degeneracy-jet-characterization}
Let $J \in \mathcal{J}_{reg,iso}(M,\omega)$ and $[j,u] \in \mathcal{M}^*_g(A,J;\vl)$. For any $i=1, \ldots,m$,
\[
\dim (\mathcal{K}_i)_{[j,u]} \cap T_{[j,u]} \mathcal{M}_g(A,J; \vl) =2
\]
if and only if there exists a local representative $\big( (O,\phi), (\tilde{O},\psi) \big)$ for $u$ with source $z_i$ and target $u(z_i)$ for which
\[
j^{2 \ell_i + 1}_{0} (\psi \circ u \circ \phi^{-1})  = (a_0,a_1,\ldots,a_{2 \ell_i +1}),\]
with $a_i=0$ for all $i \neq \ell_i +1$ and $a_{\ell_i+1} \neq 0$.
\end{lemma}
\begin{proof}
Recall that $[j,u] \in \mathcal{M}^*_g(A,J;\vl)$ if and only if there exist holomorphic coordinates on a neighbourhood of $z_i$ and a holomorphic trivialization of $Hom_{\C}(T\Sigma,TM)$ over this neighbourhood in which
\[
du_{loc}(z) = z^{\ell_i} F(z) +O(|z|^{2\ell_i+1},
\]
for $F: \C \rightarrow \C^n$ a holomorphic function with $F(0) \neq 0$.  Of course, the holomorphic trivialization of $Hom_{\C}(T\Sigma,TM)$ need not arise from a local representation, but it follows easily from this that any local representation with source $z$ and target $u(z)$ will satisfy
\[
\|du_{loc}(z)\| = O(\|z\|^{\ell_i}), \; and \; \|u(z) \| = O(\|z\|^{\ell_i+1}).
\]

Moreover, Proposition \ref{prop: K intersection characterization} and Corollary \ref{Cor: K dim alternative} together imply that 
\[
 \dim (\mathcal{K}_i)_{[j,u]} \cap T_{[j,u]} \mathcal{M}_g(A,J; \vl) =2
\]
if and only if $j_{z_i}^{\ell_i} F$ is the jet of a constant map. The lemma then follows easily from this characterization.
\end{proof}

Given $r \geq 1$, define the subspace $\mathcal{F}_{r} \subseteq Jet^{2r+1}_J(M)$ of holomorphic $(2r +1)$-jets of germs of pseudoholomorphic maps $u: (\Sigma,j) \rightarrow (M,J)$ admitting a local representation 
\[
j^{2r+1}_0 u_{loc} := j^{2r+1}_0 (\psi \circ u \circ \phi^{-1}) = (a_0,a_1,\ldots,a_{2r+1}) \in (\C^n)^{2r+2}
\]
such that $a_{r +2} = \ldots = a_{2 r +1} =0$.
\begin{lemma}\label{lem: false-branch-jet-locus}
\[
\mathcal{F}_{r} \cap \bigg( (\pi^{2 r+1}_{r})^{-1} (Z_{r})  \setminus (\pi^{2 r+1}_{r +1})^{-1} (Z_{r+1}) \bigg) \subseteq Jet^{2r +1}_J(M)
\]
is a submanifold of $\bigg( (\pi^{2 r+1}_{r})^{-1} (Z_{r})  \setminus (\pi^{2 r+1}_{r +1})^{-1} (Z_{r+1}) \bigg)$ of real codimension $2r(n-1)$ in $\bigg( (\pi^{2 r+1}_{r})^{-1} (Z_{r})  \setminus (\pi^{2 r+1}_{r +1})^{-1} (Z_{r+1}) \bigg)$.
\end{lemma}
\begin{proof}
We first remark that the natural projection maps
\begin{align*}
\pi^{2 r+1}_{r+1}: Jet^{2r+1}_J(M) &\rightarrow Jet^{r+1}_J(M), \; and \\
\pi^{2 r+1}_{r}: Jet^{2r+1}_J(M) &\rightarrow Jet^{r}_J(M)
\end{align*}
are submersions, so that $(\pi^{2 r+1}_{r})^{-1} (Z_{r})$ is a submanifold of codimension $2nr$, while $(\pi^{2 r+1}_{r +1})^{-1} (Z_{r+1})$ is a submanifold of codimension $2n(r+1)$. Consequently, $(\pi^{2 r+1}_{r})^{-1} (Z_{r})  \setminus (\pi^{2 r+1}_{r +1})^{-1} (Z_{r+1})$ is a submanifold of codimension $2nr$. 
\\ \\
Next, note that if $u$ is the germ of a $J$-holomorphic map with $j^{r}_z u \in Z_{r} \subset Jet^r_J(M)$ but $j^{r+1}_z u \not \in Z_{r+1}$, then from the fact that in a holomorphic trivialization of $Hom_{\C}(T\Sigma,TM)$ over a neighbourhood of $z$ we have
\[
du_{loc}(w) = w^r F(w) +O(|w|^{2r+1}), 
\]
with $F: \C \rightarrow \C^n$ a holomorphic function with $F(0) \neq 0$, we readily see that in any local representation with source $z$ and target $u(z)$, $u_{loc}(w)=O(w^{r+1})$. The basic analytic point is that this implies that $(\bar{\partial} u)(w)= O(w^{2r+1})$, since 
\[
\bar{\partial} u= \partial_s u + i \partial_t u = ((i-J)\circ u)\partial_t u,
\] 
with $J(u(z))=i$. Consequently, for any local representation, the $(2r+1)$-jet of $u_{loc}$ is holomorphic and we may write
\[
u_{loc}(w)= \sum_{k=0}^{2r+1} a_k w^k +O(w^{2r+2}) = \sum_{k=r+1}^{2r+1} a_k w^k +O(w^{2r+2}),
\]
where the second equality follows from the fact that $u_{loc}(0)=0$ and $j^ru_z \in Z_r$. Consequently, in such a local representation, 
\[
u_{loc}(w) = w^{r+1} \sum_{k=0}^{r} \cdot a_{r+1+k} w^{k} +O(w^{2r+2}).
\] 
If $j^{2r+1}_z u \in \mathcal{F}_r$ then by definition, we may choose a local representation such that $a_{r+2}=\ldots=a_{2r+1}=0$. Let us now seek to understand the orbit of this privileged local representation under a change of local representations.
\\ \\
If $\phi: (U,i) \rightarrow (U,i)$ is a biholomorphism fixing $0 \in U$, then, in general for $k \geq 1$
\[
\partial_z^{(k)} (u \circ \phi)(z) = \sum_{i=1}^k (\partial_z^{(i)} u)(\phi(z)) B_{k,i}\big( (\partial_z \phi)(z),\ldots, (\partial_z^{(k-i+1)} \phi)(z) \big),
\] 
where $B_{k,i}(z_1,\ldots,z_{k-i+1})$ is a polynomial in its entries. Thus if $u(w)=w^{r+1}a_{r+1} +O(w^{2r+2})$, we compute
\begin{equation*}
\partial_z^{(k)} (u \circ \phi)(0) = \begin{cases}
0 & for \; 1 \leq k \leq r \\
(r+1)!a_{r+1} B_{k,r+1}\big( (\partial_z \phi)(0),\ldots, (\partial_z^{(k-r)} \phi)(0) \big) & for \; r+1 \leq k \leq 2r+1.
\end{cases}
\end{equation*}
Thus for $(z,p) \in \Sigma \times M$,
\[
\mathcal{F}_{r} \cap \bigg( (\pi^{2 r+1}_{r})^{-1} (Z_{r})  \setminus (\pi^{2 r+1}_{r +1})^{-1} (Z_{r+1}) \bigg) \simeq \lbrace (a_0,\ldots,a_{2r+1}) \in (\C^n)^{2r+1}: a_1 = \ldots = a_{r}=0, a_{r+1} \neq 0, a_i \in \C \cdot a_{r+1}, \; i \geq r+2 \rbrace 
\]
This is clearly a submanifold of $(\pi^{2 r+1}_{r})^{-1} (Z_{r})  \setminus (\pi^{2 r+1}_{r +1})^{-1} (Z_{r+1})$ of codimension $2(n-1)r$, which proves the claim.
\end{proof}
Recall that $(Ev^{\vl})^{-1}(Z_{\vl})=\widehat{\mathcal{M}}^*_{g,m}(A,\mathcal{J}_{\ep};\vl)$ is the universal moduli space of simple pseudoholomorphic curves with $m$ critical points with orders $ord(z_i) \geq \ell_i$. In \cite{Wendl23}, Wendl proves that the universal $\ell$-jet evaluation map $Ev^{\vl}: \bar{\partial}^{-1}(0) \rightarrow Jet^{\vl}_J(M)$ is a submersion, so that $\widehat{\mathcal{M}}^*_{g,m}(A,\mathcal{J}_{\ep};\vl)$ is a Banach manifold, containing $\mathcal{M}^*_{g,m}(A,\mathcal{J}_{\ep};\vl)$ as an open submanifold. Consider now the $(2 \vl +1)$-jet evaluation map, restricted to $\widehat{M}^*_{g,m}(A,\mathcal{J}_{\ep};\vl)$. Clearly, this takes values in $(\pi_{\vl}^{2 \vl +1})^{-1}(Z_{\vl})$. An identical proof to the one carried out in \cite{Wendl23} for Lemma A.3, replacing $\bar{\partial}^{-1}(0)$ with $\mathcal{M}^*_g(A,\mathcal{J}_{\ep};\vl)$, and the $\vl$-jet evaluation map with the $(2 \vl +1)$-jet evaluation map shows the following. 
\begin{prop}\label{prop: higher jet map is submersion on universal critical moduli space}
The map
\begin{align*}
Ev^{2\vl+1}: \mathcal{M}^*_{g,m}(A,\mathcal{J}_{\ep};\vl) &\rightarrow (\pi_{\vl}^{2 \vl +1})^{-1}(Z_{\vl}) \subseteq Jet^{2\vl+1}_J(M)
\end{align*} 
is a submersion.
\end{prop}
Theorems \ref{thm: tangent-degen-strat} and \ref{thm: tangent-degen-cobord} then follow from standard arguments, which we will sketch here for the convenience of the reader.
\begin{proof}[Proof of Theorem \ref{thm: tangent-degen-strat}]
For any $[j,u] \in \mathcal{M}^*_g(A,J;\vl)$, writing $\vec{z}=(z_1,\ldots, z_m)$ for an appropriate ordering of the critical points of $u$, we must have $Ev^{\vl}([j,u;\vec{z}]) \in Z_{\ell_1} \times \ldots \times Z_{\ell_m}$ but $Ev^{\ell_i+1}_{z_i}([j,u;z_i]) \not \in Z_{\ell_i +1}$ for any $i=1,\ldots,m$. Moreover, $\mathcal{F}_i^*(A,J;\vl) \subseteq \mathcal{M}^*_g(A,J;\vl)$ is defined by the condition that $\dim \big(\mathcal{K}_i \cap  T_{[j,u]} \mathcal{M}^*_g(A,J;\vl) \big)=2$. By Lemma \ref{lem: tangent-degeneracy-jet-characterization} this is the case if and only if 
\[
Ev^{2 \ell +1}_{z_i}([j,u;\vec{z}]) \in \mathcal{F}_{\ell_i} \cap \big( (\pi_{\ell_i}^{2\ell_i+1})^{-1}(Z_{\ell_i}) \setminus (\pi^{2 \ell_i +1}_{\ell_i+1})^{-1}(Z_{\ell_i+1}) \big).
\]
By Lemma \ref{lem: false-branch-jet-locus} with $r=\ell_i$, this space is a submanifold of $\bigg( (\pi^{2 r+1}_{r})^{-1} (Z_{r})  \setminus (\pi^{2 r+1}_{r +1})^{-1} (Z_{r+1}) \bigg)$ of codimension $2 \ell_i (n-1)$, and it is obviously contained in $(\pi_{\ell_i}^{2 \ell_i +1})^{-1}(Z_{\ell_i})$. Thus, Proposition \ref{prop: higher jet map is submersion on universal critical moduli space} implies that
\[
(Ev^{2 \ell +1}_{z_i})^{-1}\bigg( \mathcal{F}_{\ell_i} \cap \big( (\pi_{\ell_i}^{2\ell_i+1})^{-1}(Z_{\ell_i}) \setminus \pi^{2 \ell_i +1}_{\ell_i+1}(Z_{\ell_i+1}) \big) \bigg)
\]
is a submanifold of $\mathcal{M}^*_{g,m}(A, \mathcal{J}_{\ep}; \vl)$ of codimension $2 \ell_i (2n-1)$. Projection down to $\mathcal{M}^*_g(A,\mathcal{J}_{\ep};\vl)$ provides a submanifold $\mathcal{F}^*_i(A,\mathcal{J}_{\ep};\vl)$ of the same codimension, and whose fiber over any $J \in \mathcal{J}_{\ep}$ is precisely $\mathcal{F}^*_i(A,J;\vl)$. By the Sard-Smale theorem, there is a generic set of $J \in \mathcal{J}_{\ep}$ for which $\mathcal{F}^*_i(A,J;\vl)$ is a submanifold of the expected codimension. The natural stable complex structure on $\mathcal{M}^*_{g}(A,J)$ restricts to a stable complex structure on $\mathcal{F}^*_i(A,J;\vl)$, since the normal bundle to $\mathcal{F}^*_i(A,J;\vl)$ in $\mathcal{M}^*_g(A,J;\vl)$ is complex, and so the restriction of $\bar{\Omega}_J$ to $\mathcal{F}^*_i(A,J;\vl)$ gives a stably-folded form with respect to it. Transversality of the intersection $\mathcal{F}^*_I(A,J;\vl)$ follows from this together with the submersivity guaranteed by Proposition \ref{prop: higher jet map is submersion on universal critical moduli space}. Recalling that $Ev^{2 \vl +1} = \prod_{i=1}^m Ev^{2 \ell_i}_{z_i}$, establishes the claim for the transversality of the intersections of such submanifolds.
\end{proof}

\begin{proof}[Proof of Theorem \ref{thm: tangent-degen-cobord}]
The substantive part here is to show that we can upgrade the usual stably complex cobordism to a stably folded Hamiltonian cobordism. The standard codordism argument applied to a homotopy of almost complex structures $\lbrace J_t \rbrace$ between two regular almost complex structures $J_0$ and $J_1$ gives rise to a stably complex cobordism, and the form $0 \oplus \Omega^{CKP} \oplus 0$ on the universal moduli space then descends to a closed $2$-form $\bar{\Omega}_{\lbrace J_t \rbrace}$ on this cobordism by the results in the CKP form section. The issue is to show that the stable complex structure is compatible with $\bar{\Omega}_{\lbrace J_t \rbrace}$. The point is simply that given a generic homotopy $\lbrace J_t \rbrace_{t \in [0,1]}$, the associated $\vl$-critical moduli space 
\[
\mathcal{W}^*_g(A,\lbrace J_t \rbrace_{t \in [0,1]};\vl):= \bigcup_{t \in [0,1]} \lbrace t \rbrace \times \mathcal{M}^*_g(A,J_t;\vl)
\]
admits a stable complex structure by homotoping the operator to its complex linear part, at each $(t,[j,u])$, and to remark that this homotopy is $\Omega$-compatible. The results of Section \ref{Sec: Stable folded Ham} then provide the cobordism with a stably folded Hamiltonian structure.
\end{proof}

\subsubsection{Stratification by higher tangencies of $\mathcal{K}$}\label{Sec:Higher tangencies}
It turns out to be useful to then stratify $\mathcal{F}^*_I(A,J;\vl)$ according to the amount of tangency that $\mathcal{F}^*_I(A,J;\vl)$ has with $ \mathcal{K}_I$, and one can then repeat this stratification process with the new strata. Concretely, for any $i=1, \ldots,m$, let us define
\[
\mathcal{F}^*_{i,0}(A,J;\vl):= \mathcal{M}_g(A,J;\vl),
\]
and for any $q \geq 1$ we recursively define
\[
\mathcal{F}^*_{i,q}(A,J;\vl) := \lbrace [j,u] \in \mathcal{F}^*_{i,q-1}(A,J;\vl): \mathcal{K}_i \cap T_{[j,u]} \mathcal{F}^*_{i,q-1}(A,J;\vl) \neq 0 \rbrace.
\]
Of course, since $\mathcal{K}^{low}$ is never tangent to $\mathcal{M}^*_g(A,J;\vl)$, the quotient map $\mathcal{K}_i \rightarrow \bar{\mathcal{K}}^{top}$ restricts to an injection on $ \mathcal{K}_i \cap T_{[j,u]} \mathcal{F}^*_{i,q-1}(A,J;\vl)$. Note that $\mathcal{F}^*_{i,1}(A,J;\vl)=\mathcal{F}^*_{i}(A,J;\vl)$, and that we have a stratification
\[
\mathcal{F}^*_{i}(A,J;\vl) = \sqcup_{q \geq 1} \mathcal{F}^{\circ}_{i,q}(A,J;\vl),
\]
where $\mathcal{F}^{\circ}_{i,q}(A,J;\vl):= \big( \mathcal{F}^*_{i,q}(A,J;\vl) \setminus \mathcal{F}^*_{i,q+1}(A,J;\vl) \big)$. We will prove
\begin{thm}\label{thm: higher-tangent-degen-strat}
There is a generic set $\mathcal{J}_{false}(M,\omega) \subseteq \mathcal{J}_{iso}(M,\omega)$ such that for any $\vl=(\ell_1,\ldots,\ell_m)$, $\ell_i \geq 1$, for any $J \in \mathcal{J}_{false}$, and any $q \geq 1$,
\[
\mathcal{F}^*_{i,q}(A,J;\vl)
\]
is a submanifold of $\mathcal{F}^*_{i,q-1}(A,J;\vl)$ of codimension $2(n-1)\ell_i$, and of codimension $2(n-1)q \ell_i$ in $\mathcal{M}^*_g(A,J;\vl)$. Moreover, for any $\vec{q}=(q_1,\ldots,q_m)$, $q_i \geq 0$, the intersection
\[
\mathcal{F}^*_{\vec{q}}(A,J;\vl):= \bigcap_{i=1}^m \mathcal{F}^*_{i,q_i}(A,J;\vl)
\]
is transverse, and hence a submanifold of $\mathcal{M}^*_g(A,J;\vl)$ of codimension $2(n-1)\sum_{i=1}^mq_i \ell_i$. Moreover,
\[
\big( \mathcal{F}^*_{\vec{q}}(A,J;\vl),\tilde{J}^S,\iota_{\vec{q},\vl}^*\bar{\Omega}_J \big)
\]
is a stably folded Hamiltonian manifold.
\end{thm}\
For $\vec{q}=(q_1,\ldots,q_m)$ and $\vec{q}'=(q_1',\ldots,q_m')$, let us write $\vec{q} \preceq \vec{q}'$ if $q_i \leq q_i'$ for all $i=1,\ldots,m$, and $\vec{q} \prec \vec{q}'$ if $\vec{q} \preceq \vec{q}'$ and $\vec{q} \neq \vec{q}'$. We write
\[
\mathcal{F}^\circ_{\vec{q}}(A,J;\vl):= \mathcal{F}^*_{\vec{q}}(A,J;\vl) \setminus \bigcup_{ \vec{q} \prec \vec{q}' } \mathcal{F}^*_{\vec{q}'}(A,J;\vl)
\]
for the open stratum of $\mathcal{F}^*_{\vec{q}}(A,J;\vl)$. These provide a stratification of the $\vl$-critical moduli space
\[
\mathcal{M}^*_g(A,J;\vl) = \bigcup_{\substack{\vec{q}=(q_1,\ldots,q_m): \\ q_i \geq 0}} \mathcal{F}^\circ_{\vec{q}}(A,J;\vl)
\]
This stratification behaves well with respect to generic homotopies of almost complex structures
\begin{thm}\label{thm: higher-tangent-degen-cobord}
If $J_0,J_1 \in \mathcal{J}_{reg,false}(M,\omega)$, then for a generic homotopy $\lbrace J_t \rbrace_{t \in [0,1]} \subset \mathcal{J}(M,\omega)$, 
\[
\bigg( \mathcal{M}^*_g(A,J_0;\vl),\big\lbrace \mathcal{F}^\circ_{\vec{q}}(A,J_0;\vl) \big\rbrace_{\vec{q} \succeq \vec{0}} \bigg), and \; \bigg( \mathcal{M}^*_g(A,J_1;\vl),\big\lbrace \mathcal{F}^\circ_{\vec{q}}(A,J_1;\vl) \big\rbrace_{\vec{q} \succeq \vec{0}} \bigg)
\]
are cobordant through a stratified stably folded Hamiltonian cobordism.
\end{thm}
When $q=1$, then the above results for $\mathcal{F}^*_{i,q}(A,J;\vl)$ are given by the preceding section. In principle, one could follow a similar strategy as adopted there to prove the above theorems, but the local computations involved in this approach become somewhat tedious, so we present here a more conceptual and coordinate-free approach using \textit{iterated generalized Gauss maps}. This has the added advantage of clarifying the relationship between the constancy of iterated generalized Gauss maps and the ``false branch point behaviour'' of a somewhere-injective pseudoholomorphic map near a critical point.
\\ \\

For any $J \in \mathcal{J}(M,\omega)$, write
\[
\mathbb{P}(TM,J) := \bigg( Hom_{\C}\big( (T_z \C,i),(T_x M,J) \big) \setminus \lbrace 0 \rbrace \bigg)/ \C^*
\]
for the projectivized tangent bundle of $(M,J)$. On non-constant pseudoholomorphic maps, we may define the \textbf{generalized Gauss map}
\begin{align*}
\mathbb{G}_J: \bar{\partial}_J^{-1}(0) \setminus \mathcal{Z} &\rightarrow W^{k-1,p}(\Sigma,\mathbb{P}(TM,J)) \\
(j,u) &\mapsto \lbrace z \mapsto \big( u(z),(T_u)_z \big) \rbrace=: G_u,
\end{align*}
where $\mathcal{Z}$ denotes the set of constant maps. We remark that $\mathbb{G}_J$ is not smooth or even continuous on all of $\bar{\partial}_J^{-1}(0) \setminus \mathcal{Z}$, since the generalized tangent bundle changes topology if we leave an iso-critical stratum. However, the restriction of $\mathbb{G}_J$ to any iso-critical stratum is smooth, since generalized tangent bundles vary smoothly an an isocritical stratum (Corollary \ref{Cor: Smooth variation over isocritical strata}). The naturality of the generalized tangent bundle shows
\begin{prop}\label{prop: Gauss naturality}
For any holomorphic map $\phi \in Hol((\Sigma_1,j_1),(\Sigma_2,j_2))$, and any non-constant pseudo-holomorphic map $f:(\Sigma_2,j_2) \rightarrow (M,J)$,
\[
G_{f \circ \phi} = G_f \circ \phi.
\]
\end{prop}
Recall from \cite{Ga94} that, if $(M_1,J_1)$ and $(M_2,J_2)$ are almost complex manifolds, then the space of pseudoholomorphic $1$-jets between them $Jet_{J_1,J_2}^1(M_1,M_2)$ carries a canonical almost complex structure, $\mathbb{J}_{J_1,J_2}$. By definition, $Jet^1_J(M):=Jet^1_{i,J}(\C,M)$, so this space carries a canonical almost complex structure $\mathbb{J}_{i,J}$. Viewing $Jet^1_J(M)$ as the bundle over $\C \times M$ whose fiber over $(z,x)$ is 
\[
Hom_{\C}\big( (T_z \C,i),(T_x M,J) \big), 
\] 
the space of $(i,J)$-linear maps from $T_z \C$ to $T_xM$. It is easy to see that $\C^*$ acts on $Jet^1_J(M)$ by multiplication, and $\mathbb{J}_{i,J}$ descends to an almost complex structure $J^{\mathbb{P}}$ on the quotient $\mathbb{P}(TM,J)$. It is not hard to check that $G_u$ is pseudo-holomorphic whenever $u$ is (cf. Proposition A.2.10 in \cite{Ga94}), so that $\mathbb{G}_J$ takes values in $\bar{\partial}_{J^\mathbb{P}}^{-1}(0)$, and in fact defines a section of the projection
\[
pr_{\mathbb{P},M}: \bar{\partial}_{J^\mathbb{P}}^{-1}(0) \rightarrow \bar{\partial}_{J}^{-1}(0). 
\]
Clearly, we may iterate this procedure, by defining for $r \geq 1$, $\mathbb{P}^r(TM,J):= \mathbb{P}(T\mathbb{P}^{r-1}(TM,J),J^{\mathbb{P}^{r-1}})$, where $J^{\mathbb{P}^{r}}:= (J^{\mathbb{P}^{r-1}})^{\mathbb{P}}$. We write 
\begin{align*}
\mathbb{G}^r_J : \bar{\partial}_J^{-1}(0) &\rightarrow  W^{k-r,p}(\Sigma,\mathbb{P}^r(TM,J)) 
\end{align*}
for the $r$-th iterated Gauss map of a curve $(j,u)$. This takes values in $\bar{\partial}_{J^{\mathbb{P}^k}}^{-1}(0)$ from our preceding discussion. If we add a marked point $z_0 \in \Sigma$, then for any $k \geq 0$, the $k$-jet evaluation map
\begin{align*}
Ev^k_{J^{\mathbb{P}},z_0}:  \bar{\partial}_{J^\mathbb{P}}^{-1}(0) &\rightarrow Jet^k_{J^{\mathbb{P}}}(\mathbb{P}(TM,J))
\end{align*}
is defined in the obvious way. Viewing $\mathbb{P}^{r+1}(TM,J)$ as the space of complex lines in $T\mathbb{P}^r(TM,J)$ makes it clear that the projection $pr_{\mathbb{P}^r(TM,J)}: T\mathbb{P}^r(TM,J) \rightarrow \mathbb{P}^r(TM,J)$ induces a projection
\begin{align*}
pr_{\mathbb{P}^r(TM,J)}: Jet^\ell_{J^{{\mathbb{P}^{r+1}}}}(\mathbb{P}^{r+1}(TM,J))  \rightarrow Jet^\ell_{J^{{\mathbb{P}^r}}}(\mathbb{P}^r(TM,J)).
\end{align*}
These projections may be composed for decreasing $r \geq 0$, in order to obtain a map
\[
pr_{\mathbb{P}^r,M}: Jet^\ell_{J^{{\mathbb{P}^r}}}(\mathbb{P}(TM,J))  \rightarrow Jet^\ell_J(M).
\]
Similarly, for each $r \geq 0$ we have an induced projection
\begin{align*}
pr_{\mathbb{P}^r(TM,J)}: \bar{\partial}_{J^{\mathbb{P}^r}}^{-1}(0) &\rightarrow  \bar{\partial}_{J^{\mathbb{P}^{r-1}}}^{-1}(0) \\
(j;u,[L_1],\ldots,[L_r];\vec{z}) &\mapsto (j;u,[L_1],\ldots,[L_{r-1}];\vec{z}), 
\end{align*}
which may be composed into the projection
\[
pr_{\mathbb{P}^r,M}: \bar{\partial}_{J^{\mathbb{P}^r}}^{-1}(0) \rightarrow  \bar{\partial}_{J}^{-1}(0).
\]
For each $r =0, \ldots, k-1$, these fit into the commutative diagram
\[
\begin{tikzcd}
\bar{\partial}_{J^{\mathbb{P}^r}}^{-1}(0) \arrow[r, "Ev^\ell_{J^{\mathbb{P}^r}}"] \arrow[d,"pr_{\mathbb{P}^r,M}"]& Jet^\ell_{ J^{\mathbb{P}^r}}(\mathbb{P}^r(TM,J)) \arrow[d, "pr_{\mathbb{P}^r,M}"] \\
\bar{\partial}_{J}^{-1}(0) \arrow[r, "Ev^\ell_{J}"] & Jet^\ell_{ J}(M),
\end{tikzcd}
\]
and $\mathbb{G}^r$ gives a section of the left column of the diagram. 
\begin{rmk}
In general, elements of $\bar{\partial}_{J^{\mathbb{P}^r}}^{-1}(0)$ need not be iterated lifts of pseudoholomorphic maps into $M$. Indeed, non-constant maps contained entirely in a fiber of the projection $\bar{\partial}_{J^{\mathbb{P}^r}}^{-1}(0)$ will project to constant maps in $\bar{\partial}_{J}^{-1}(0)$.
\end{rmk}
In fact, the generalized Gauss map gives a map on non-constant pseudo-holomorphic germs.  Since any two $J$-holomorphic maps that agree to infinite order are identical, we will identify $Jet^{\infty}_J(M)$ with the space of germs of maps $f: \C \rightarrow M$, and simply write elements of $Jet^{\infty}_J(M)$ as germs $[f]$ of $J$-holomorphic maps $(\C,0) \rightarrow M$. Let $Z_{\infty} \subseteq J^{\infty}_J(M)$ denote the set of germs of constant functions. We have
\begin{align*}
\mathcal{G}: J^{\infty}_J(M) \setminus Z_{\infty} &\rightarrow J^{\infty}_{J^{\mathbb{P}}}(\mathbb{P}(TM,J)) \\
j^\infty_z f &\mapsto j^\infty_z G_f.
\end{align*}
\begin{rmk}
\begin{enumerate}
\item Let 
\begin{align*}
\pi_{\mathbb{P},M}: J^{\infty}_{J^{\mathbb{P}}}(\mathbb{P}(TM,J)) \rightarrow J^{\infty}_J(M)  \\
[f: \C \rightarrow \mathbb{P}(TM,J)] &\mapsto [\pi_{\mathbb{P},M} \circ f]
\end{align*}
be the map on germs induced by the projection $\pi_{\mathbb{P},M}: \mathbb{P}(TM,J) \rightarrow M$. It is not hard to see that $\mathcal{G}$ is a section of $\pi_{\mathbb{P},M}$ along 
\[
J^{\infty}_{J^{\mathbb{P}}}(\mathbb{P}(TM,J)) \setminus \pi_{\mathbb{P},M}^{-1}( Z_{\infty}).
\]
In particular, $\mathcal{G}$ is an embedding.

\item 
Note that for every $r \geq 0$, we also have the distinguished subsets $Z_\infty^{\mathbb{P}^r} \subseteq J^{\infty}_{J^{\mathbb{P}^r}}(\mathbb{P}^r(TM,J))$, consisting of constant germs into $\mathbb{P}^r(TM,J)$, and the obvious maps
\[
\mathcal{G}= \mathcal{G}^{\mathbb{P}^r}: J^{\infty}_{J^{\mathbb{P}^r}}(\mathbb{P}^r(TM,J)) \setminus Z_\infty^{\mathbb{P}^r}  \rightarrow J^{\infty}_{J^{\mathbb{P}^{r+1}}}(\mathbb{P}^{r+1}(TM,J)).
\]
\end{enumerate}
\end{rmk}

The following is basically the definition of $k$-th order contact
\begin{prop}
For $f,g: (\Sigma,j) \rightarrow (M,J)$ pseudo-holomorphic, any $z \in \Sigma$ and any $k \geq 0$, $j^k_z f = j^k_z g$ if and only if for some (hence any) Riemannian metric,
\[
d(f(w),g(w)) = O(d(w,z)^{k+1}).
\]
\end{prop}

\begin{defn}
We will say that a jet $j^k_z f \in J^k_{J_0}(N)$ is an \textbf{$(\ell+1)$-branched jet} if there exists  a pseudoholomorphic immersion $v: (\C,i) \rightarrow (N,J_0)$ and an $(\ell+1)$-branched map  $\phi: (\C,i) \rightarrow (\C,i)$ such that $j^k_z f = j^k_z v \circ \phi$. 
\end{defn}
Note that if $k \leq \ell$, then $j^k_z f$ is an $(\ell+1)$-branched jet if and only if $j^k_z \ell f$ is a constant jet. The previous section shows:
\begin{prop}\label{Prop: Invar Gauss tangent char}
For any almost complex manifold $(N,J)$, if $f: (C,i) \rightarrow (N,J)$ is a pseudoholomorphic map with $j_z^{\ell} f$ a constant jet, and $j_z^{\ell+1} f$ a non-constant jet, then $j^{2 \ell +1}_z f$ is an $(\ell+1)$-branched jet if and only if $j^{ell}_z G_f$ is a constant jet.
\end{prop}

We will need the following relative version of Lemma \ref{Lem: Local holomorphic estimate}.
\begin{lemma}\label{Lem: relative holomorphic estimate}
Let $u_1, u_2: (\Sigma,j) \rightarrow (M,J)$ be pseudoholomorphic maps with $ord(du_i;z) = \ell$, $i=1,2$. Suppose that $j_z^{k} u_1 = j_z^{k} u_2$. Then for any normalized local representation with source $z$ and target $p=u_1(z)=u_2(z)$, there exists a holomorphic function $H: \C \rightarrow \C^n$ such that
\[
w(z) = z^{k+1} H(z) + O(\| z\|^{\ell+k+2}),
\]
where $w(z):=(u_1)_{loc}(z)-(u_2)_{loc}(z)$.
\end{lemma}
\begin{proof}

\begin{align*}
\bar{\partial} w &= \partial_s w +i \partial_t w \\
&= -J(u_1) \partial_t u_1 +J(u_2)\partial_t u_2 + i(\partial_t u_1 -\partial_t u_2) \\
&= (i-J(u_1)) \partial_t w - (J(u_1) - J(u_2)) \partial_t u_2.
\end{align*}
Since $ord(du_1;z) = ord(du_2;z)= \ell$, $\|(i-J(u_1))(z) \| = O(\|z\|^{\ell+1})$, and $\| \partial_t u_2(z) \| = O(\|z \|^{\ell})$, while the fact that $j_z^{k} u_1 = j_z^{k} u_2$ implies that $\|(J(u_1)-J(u_2))(z) \| = O(\|w(z)\|= O(\|z\|^{k+1})$ and $\| \partial_t w(z) \| = O(\|z\|^{k})$. It follows that
\[
\| (\bar{\partial} w) (z) \| = O(z^{\ell+k+1}).
\] 
It follows as in the proof of Lemma \ref{Lem: Local holomorphic estimate} that the order $(\ell+k+1)$-Taylor polynomial $P_{w,loc}^{\ell+k+1}$ is holomorphic, and since $j_z^{k} u_1 = j_z^{k} u_2$, we may write
\[
P_{w,loc}^{\ell+k+1}(z) = z^{k+1} H(z),
\]
for a holomorphic map $H$, which proves the lemma.
\end{proof}

This has the following corollary, whose proof is straightforward.
\begin{cor}\label{cor: Gauss map definedness}
Let $u_1, u_2: (\Sigma,j) \rightarrow (M,J)$ be pseudoholomorphic maps with $ord(du_i;z) = \ell$, $i=1,2$. Suppose that $j_z^{k} u_1 = j_z^{k} u_2$. Then 
\[
j_z^{k- (\ell+1)} G_{u_1} = j_z^{k - (\ell+1)} G_{u_2}.
\]
\end{cor}

\begin{prop}\label{Prop: relative normalization}
Let $f ,g \in J^{\infty}_J(M)$. Suppose that $g \not \in Z_{\ell +1}$, $j^{\ell}_0 f = j^{\ell}_0 g \in Z_{\ell}$, and let $k \geq \ell+1$ be the minimal order at which $j^k_0 f \neq j^k_0 g$. If $k \geq \ell+2$ then, with $p=f(0)=g(0)$, for any smooth chart 
\[\psi: M \supseteq \tilde{O}  \rightarrow \R^{2n}\]
with $\psi(p)=0, (\psi_*J)_0=i$, there exists a biholomorphism $\phi:(\C,0) \rightarrow (\C,0)$ such that 
\[
f_{loc}(z) - g_{loc}(\psi(z)) = c_k z^k + O(|z|^{k+1}) \in \C^n
\]
for $c_k \in ( G_{g_{loc}}(0) )^{\perp}, c_k \neq 0$
\end{prop}
\begin{proof}
Lemma \ref{Lem: relative holomorphic estimate}, applied at order $(k-1)$, implies that 
\[
f_{loc}(z) - g_{loc}(z) = c_k z^k + O(|z|^{k+1}).
\]
Writing $c_k= c_k^T + c_k^N$, with $c_k^T \in G_{g_{loc}}(0)$, $c_k^N \in ( G_{g_{loc}}(0) )^{\perp}$, we will show that we may find $\psi$ such that $f_{loc}(z) - g_{loc}(\psi(z)) = c_k^N z^k + O(|z|^{k+1})$. Indeed, since $j^{\ell}_0 g \in Z_{\ell}$, $g \not \in Z_{\ell +1}$ there exists a holomorphic vector field $v_{\Sigma}$ on $\C$ with a zero of order $k-\ell$ such that 
\[
(dg_{loc})_0(v_{\Sigma}(z))= c^T_k z^k,
\] 
so that more invariantly
\[
(dg_{loc})(v_{\Sigma})(z)= c^T_k z^k +O(|z|^{k+1}),
\]
and so the flow $\phi_t$ of $v_{\Sigma}$ satisfies $\phi_t(z)= z + O(|z|^{k-\ell})$, and $\frac{d}{dt}g_{loc}(\phi_t(z)) = c^T z^k +O(|z|^{k+1})$, whence integrating shows that if we write $\phi=\phi_1$, then we have
\[
g_{loc}(\phi(z))-g_{loc}(z)= c^T z^k +O(|z|^{k+1}), 
\]
and so
\begin{align*}
f_{loc}(z) - g_{loc}(\phi(z)) &= \big( f_{loc}(z) - g_{loc}(z) \big) - \big( g_{loc}(\phi(z))- g_{loc}(z) \big) \\
&= c_k^N z^k + O(|z|^{k+1}),
\end{align*}
as claimed.

\end{proof}

The following shows that $(\ell+1)$-branchedness to finite order can be characterized in terms of the constancy of the $\ell$-jet of the iterated generalized Gauss map.
\begin{prop}\label{Prop: branching and constant Gauss maps}
Let $(N,J)$ be an arbitrary almost complex manifold. Let $\mathcolor{red}{f}$ be a pseudoholomorphic germ.  Suppose that $j_z^\ell f \in Z_{\ell} \subseteq Jet^{\ell}_J(N)$ and $j^{\ell+1}_z f \not \in Z_{\ell+1}\subseteq Jet^{\ell}_J(N)$. Then for $q \geq 1$, the following are equivalent
\begin{enumerate}
\item  $j^{(q+1) (\ell+1)-1}_z f$ is $(\ell+1)$-branched,
\item  $j^{ q(\ell+1)-1}_z G_f$ is $(\ell+1)$-branched,
\item $j^{\ell}_z G^r_f$ is constant for all $0 \leq r \leq q$
\end{enumerate}
\end{prop}
\begin{proof}
We will prove the proposition by induction on $q \geq 1$. Write $P(q,(N,J))$ for the proposition under consideration. Proposition \ref{Prop: Invar Gauss tangent char} establishes $P(1,(N',J'))$ for any almost complex manifold $(N',J')$ (in particular, it holds for $(N',J')=\mathbb{P}^r(TN,J)$, for any $r \geq 1$). We now induct on $q$. Suppose that $P(q,(N',J'))$ holds for all $1 \leq q \leq q_0$ and any $(N',J')$. We fix an arbitrary almost complex manifold $(N,J)$, and seek to show $P(q_0+1,(N,J))$. Let us first prove the equivalence $(2)_{(q_0+1)} \Leftrightarrow (3)_{(q_0+1)}$. We apply $P(q_0,\mathbb{P}(N,J))$ to $G_f$ in order to deduce that $j^{(q_0+1) (\ell+1)-1}_z G_f$ is $(\ell+1)$-branched if and only if $j^{\ell}_z G^{r}_{G_f}$ is constant for all $1 \leq r \leq q_0$. But $G^{r}_{G_f} = G^{r+1}_f$ by definition, so $j^{ (q_0+1)(\ell+1)-1}_z G_f$ is $(\ell+1)$-branched if and only if $j^{\ell}_z G^{r}_f$ is constant for all $0 \leq r \leq q_0 +1$, which is precisely the equivalence we seek.
\\ \\
Let us now turn our attention to the equivalence $(1)_{(q_0+1)} \Leftrightarrow (2)_{(q_0+1)}$. Suppose that $j^{(q_0+2) (\ell+1)-1}_z f$ is $(\ell+1)$-branched, then by definition, there exists an immersed pseudoholomorphic germ $v: \C \rightarrow N$ and an $(\ell+1)$-branched map  $\phi: \C \rightarrow \C$ such that $j^{\ell+1}_z f = j^{\ell+1}_z v \circ \phi$. By naturality of the generalized Gauss map, $G_{f}=G_v \circ \phi$, and so $j^{ (q_0+1)(\ell+1)-1}_z G_f= j^{ (q_0+1)(\ell+1)-1}_z (G_v \circ \phi)$ is $(\ell+1)$-branched. Contrariwise, suppose that $j^{ (q_0+1)(\ell+1)-1}_z G_f$ is $(\ell+1)$-branched, then there exists an immersed pseudoholomorphic germ $V: \C \rightarrow \mathcal{P}(TN,J)$ and an $(\ell+1)$-branched map $\phi: \C \rightarrow \C$ such that $j^{(q_0+1)(\ell+1)-1}_z G_f = j^{(q_0+1)(\ell+1)-1}_z (V \circ \phi)$. Projecting gives 
\[
j^{(q_0+1)(\ell+1)-1}_z f = \pi_{\mathbb{P},N} j^{(q_0+1)(\ell+1)-1}_z G_f = j^{(q_0+1)(\ell+1)-1}_z  \pi_{\mathbb{P},N}(V \circ \phi) = j^{(q_0+1)(\ell+1)-1}_z (v \circ \phi),
\]
for $v=\pi_{\mathbb{P},N} \circ V :  \C \rightarrow N$ a pseudoholomorphic immersion, since if $v$ were not an immersion then $j^{\ell+1} f = j^{\ell+1} (v \circ \phi) $ would be constant in contradiction to our standing hypothesis that $j_z^\ell f \in Z_{\ell}$. 
\end{proof}
Given $\ell,q \geq 1$, let us write $K_{\ell,q}:=q(\ell+1)-1$, and abbreviate $K_q:=K_{\ell,q}$ when $\ell$ is fixed. Corollary \ref{cor: Gauss map definedness} implies that for all $0 \leq r \leq q-1 $, the map
\begin{align*}
(j^\ell \mathbb{G}^r)_{(K_{\ell,q})}: Jet^{K_{\ell,q}}_J(M) &\rightarrow Jet^{\ell}_{J^{\mathbb{P}^r}}(\mathbb{P}^r(TM,J)) \\
j^{K_{\ell,q}}_z f &\mapsto j^{\ell}_z G^r_f
\end{align*}
is well-defined (recall that by convention, we understand $G^0_f := f$). Given $\ell, q \geq 1$, for each $r =0, 1,\ldots, q-1$, we define the sets
\begin{align*}
F_{\ell,r}^{K_{\ell,q}} &:= (j^\ell \mathbb{G}^r)_{(K_{\ell,q})}^{-1}(Z_\ell^{\mathbb{P}^r}) \subseteq Jet^{K_q}_J(M), \; and \\
F_{\ell}^{K_{\ell,q}} &:= \bigcap_{r=0}^{q} F_{\ell,r}^{K_{\ell,q}} \subseteq Jet^{K_q}_J(M).
\end{align*}
Thus, $F_{\ell,r}^{K_{\ell,q}}$ is the space of $K_{\ell,q}$-jets of pseudoholomorphic curves whose $r$-th iterated Gauss map has a constant $\ell$-jet, while $F_{\ell}^{K_{\ell,q}}$ denotes the space of $K_{\ell,q}$-jets such that all well-defined iterated Gauss $\ell$-jets are constant. It is not strictly necessary, but in connecting this section to the previous one, the reader may find it useful to remark that when $q=1$, $r=0$, 
\[
F_{\ell,0}^{K_{\ell,1}} = Z_{\ell} \subseteq Jet^{\ell}_J(M).
\]
It will also be useful to define the space of non-constant $(\ell+1)$-jets whose $\ell$-jet is constant,
\[
\hat{Z}^{\ell+1}_{\ell} := (\pi_{\ell+1,\ell})^{-1}(Z_{\ell}) \setminus Z_{\ell +1},
\]
and for $q \geq 2$, we set
\[
\hat{F}_{\ell}^{K_{\ell,q}}:=F_{\ell}^{K_{\ell,q}}  \cap \pi_{K_{\ell,q},\ell+1}^{-1}(\hat{Z}^{\ell+1}_{\ell})
\]
The main point is the following:
\begin{thm}
For all $\ell,1 \geq 1$,
\begin{enumerate}
\item $\hat{F}_{\ell}^{K_{\ell,q}} \subseteq J^{K_{\ell,q}}_J(M)$ is the space of $(\ell+1)$-branched $K_q$-jets,
\item 
\[
\hat{F}_{\ell}^{K_{\ell,q}} = (j^{K_{\ell,q-1}} \mathbb{G})^{-1}\big((\hat{F}_{\ell}^{K_{\ell,q}})^{\mathbb{P}} \big),
\]
\item if $q \geq 2$, then
\[
\hat{F}_{\ell}^{K_{\ell,q}} \subseteq (\pi_{K_q, K_{q-1}})^{-1}(\hat{F}_{\ell}^{K_{\ell,q-1}}) ,
\]
and $\hat{F}_{\ell}^{K_{\ell,q}}$ is a submanifold of codimension $2 \ell(n-1)$ in $(\pi_{K_q, K_{q-1}})^{-1}(\hat{F}_{\ell}^{K_{\ell,q-1}})$, and of codimension $2q \ell(n-1)$ in $Jet^{K_{\ell,q}}_J(M)$.
\end{enumerate}
\end{thm}
\begin{proof}
Points (1) and (2) follow directly from Proposition \ref{Prop: branching and constant Gauss maps}. Indeed, they essentially just restate the proposition in somewhat more structural language. For item (3), we induct on $q \geq 2$. The base case has been handled in the preceding section (though a slight variant on the following argument works as well). For the induction step, let us suppose that $(3)$ holds for $q \geq 2$ and prove it holds for $q+1$. Note that 
\[
(\pi_{K_{\ell,q+1}, K_{\ell,q}})^{-1}(\hat{F}_{\ell}^{K_{\ell,q}})
\]
is a manifold, since by hypothesis $\hat{F}_{\ell}^{K_{\ell,q}}$ is a manifold, and $\pi_{K_{\ell,q+1}, K_{\ell,q}}$ is a locally trivial fibration. Note that by definition $(\pi_{K_{\ell,q+1}, K_{\ell,q}})^{-1}(\hat{F}_{\ell}^{K_{\ell,q}})$ consists of $K_{\ell,q}$-jets $j^{K_{\ell,q}}_z f$ with $j^{\ell}_z G^r_f$ constant for all $1 \leq r \leq q$. Thus
\[
(\pi_{K_{\ell,q+1}, K_{\ell,q}})^{-1}(\hat{F}_{\ell}^{K_{\ell,q}}) = \bigcap_{r = 0}^{q} (j^\ell \mathbb{G}^r)^{-1}(Z_{\ell}^{\mathbb{P}}).
\]
Let $j^{K_{\ell,q}}_z f \in \hat{F}_{\ell}^{K_{\ell,q}}$, and consider the fiber $(\pi_{K_{\ell,q+1}, K_{\ell,q}})^{-1}(f)$ over it. Proposition \ref{Prop: relative normalization} shows that this fiber has dimension $2(\ell+1)(n-1)$, since any two distinct jets $j^{K_{\ell,q+1}}_z g , j^{K_{\ell,q+1}}_z g \in (\pi_{K_{\ell,q+1}, K_{\ell,q}})^{-1}(f)$ must have
\[
j^{K_{\ell,q}}_z f = j^{K_{\ell,q}}_z g =j^{K_{\ell,q}}_z h,
\]
but since they are distinct, they must differ at some minimal order $k = K_{\ell,q} +1, K_{\ell,q} +2, \ldots, K_{\ell,q+1} = K_{\ell,q} + (\ell+1)$. Proposition \ref{Prop: relative normalization} then implies that at each level, this gives a vector space of dimension 
\[
\dim \big(G_{g_{loc}}(0) \big)^{\perp} =2(n-1)
\]
worth of possibilities, and hence the fiber has dimension $2 \ell (n-1)$. To see that $\hat{F}_{\ell}^{K_{\ell,q+1}}$ is a submanifold with codimension $2\ell(n-1)$ in $\pi_{K_{\ell,q+1}, K_{\ell,q}})^{-1}(\hat{F}_{\ell}^{K_{\ell,q}})$, we remark that $\hat{F}_{\ell}^{K_{\ell,q+1}}$ intersects each such fiber in a vector space of dimension $2(n-1)$. Indeed, the same reasoning we just executed implies that if two jets $j^{K_{\ell,q+1}} f, j^{K_{\ell,q+1}} g \in \hat{F}_{\ell}^{K_{\ell,q+1}}$ lie in the same fiber, then they must differ at some minimal order $k = K_{\ell,q} +1, K_{\ell,q} +2, \ldots, K_{\ell,q+1} = K_{\ell,q} + (\ell+1)$, but since all jets in $\hat{F}_{\ell}^{K_{\ell,q+1}}$ are $(\ell+1)$-branched jets, they must differ at order $K_{\ell,q+1}$, and it is easy to see that every such difference is realized. This shows that $\bar{F}^{K_{\ell,q+1}}_{\ell}$ has codimension $2\ell(n-1)$ in $(\pi_{K_{\ell,q+1}, K_{\ell,q}})^{-1}(\hat{F}_{\ell}^{K_{\ell,q}})$. The codimension count in $Jet^{K_{\ell},q}_J(M)$ then simply follows by adding the codimensions at each iteration.

\end{proof}

\begin{proof}[Proofs of theorems \ref{thm: higher-tangent-degen-strat} and \ref{thm: higher-tangent-degen-cobord}]
The proofs are identical to the proofs of Theorems \ref{thm: tangent-degen-strat} and \ref{thm: tangent-degen-cobord} in the preceding section, only we use universal jet evaluation maps into $Jet^{K_{\ell,q}}_{\mathcal{J}}(M)$ to define the universal false branching strata
\[
\mathcal{F}^*_{\vec{q}}(A,\mathcal{J};\vl) := \big( \prod_{i=1}^{m} \bar{Ev}_i^{K_{\ell_i,q_i+1}} \big)^{-1} \big( \bar{F}_{\ell_1}^{K_{\ell_1,q_1+1}} \times \ldots \times \bar{F}_{\ell_m}^{K_{\ell_m,q_m+1}}  \big).
\]
The only additional point to remark is that since the map $\mathbb{G}_J$ sends $J$-pseudoholomorphic maps to $J^{\mathbb{P}}$-pseudoholomorphic maps, then it is easy to see that the composition $d Ev^{\ell}_i \circ d \mathbb{G}^q_J$ is holomorphic along $(Ev^{\ell}_i \circ \mathbb{G}^q_J)^{-1}(Z^{\mathbb{P}^q}_{\ell})$ with respect to the canonical almost complex structure along $Z^{\mathbb{P}^q}_{\ell}$, so that the normal bundle to $\mathcal{F}^*_{\vec{q}}(A,J;\vl)$ inherits its natural stably folded Hamiltonian structure through the restriction of that of $\mathcal{M}^*_g(A,J;\vl)$.
\end{proof}

\subsection{The normal degeneracy stratification of an iso-critical stratum}\label{Sec-Normal-Degen}
Fix $m \geq 0$, $\vl=(\ell_1,\ldots,\ell_m)$, with $\ell_i \geq 1$ and suppose $J \in \mathcal{J}_{\vl}$. We are interested in studying the nullity of $\bar{\Omega}_J$ along $\ker D^N_u$ for $[j,u] \in \mathcal{M}^*_g(A,J;\vl)$. To that end, for $d \geq 0$, we define
\begin{align*}
\mathcal{D}_d(A,J; \vl) &:= \lbrace [j,u] \in \mathcal{M}^*_g(A,J;\vl): \; \dim \ker \bar{\Omega}|_{\ker D^N_u} = d  \rbrace.
\end{align*}

In this section we aim to prove
\begin{thm}\label{thm-moduli-strat}
For any $\vl = (\ell_1, \ldots, \ell_m)$, $\ell_i \geq 1$, there is a residual set $\mathcal{J}_{deg}\subseteq \mathcal{J}_{false}$ such that for any $J \in \mathcal{J}_{deg}(M$, the set $\mathcal{D}_d^*(A,J; \vl)$ is a smooth submanifold of codimension $\binom{d}{2}$ in $\calM^*(A,J;\vl)$ for every $d=0,1,\ldots, k + 2m - 2n\sum_{i=1}^m \ell_i$. These submanifolds $\lbrace \mathcal{D}_d^*(A,J) \rbrace_{d=0}^ {k + 2m - 2n\sum_{i=1}^m \ell_i}$ stratify $\mathcal{M}^*(A,J;\vl)$ in the sense that
\begin{align*}
\overline{\mathcal{D}_{d'}^*(A,J;\ell_1,\ldots,\ell_m)} &= \sqcup_{d  \geq d'} \mathcal{D}_d^*(A,J;\ell_1,\ldots,\ell_k) 
\end{align*}
for each $d'=0,\ldots, k + 2m - 2n\sum_{i=1}^m \ell_i$. Moreover, $\mathcal{D}_d^*(A,J;\vl)$ is transverse to $\mathcal{F}^*_I(A,J; \vl)$ for every $I \subseteq \lbrace 1, \ldots, m \rbrace$. 
\end{thm} 
Before undertaking the proof of Theorem \ref{thm-moduli-strat}, it will be helpful to do discuss the basic framework of the proof and to do a certain amount of table-setting, in order to present things clearly.
\\ \\
Consider the universal simple iso-symmetric moduli space
\[
\mathcal{M}^*_{g,m}(A,\mathcal{J}_{\epsilon}; \vl),
\]
together with its Grassmannian bundle $\mathcal{G} \rightarrow \mathcal{M}^*_{g}(A,\mathcal{J}_{\epsilon}; \vl)$, whose fiber over $[j,u,J]$ is $Gr(\Gamma^{k,p}(N_u))$. Each fiber may be equipped with the almost complex structure $(\tilde{J} \xi)(z)= J \xi(z)$, as well as the CKP-form $\Omega^{CKP}_u$, making it a weakly symplectic Banach space with a compatible $\tilde{J}$. By Lemma \ref{Lemma: Wendl triv} this is a weakly Hermitian Banach bundle. Given $d \in \Z_{\geq 0}$, we define the \textbf{universal normal $d$-degeneracy stratum} $\mathcal{D}_d \subseteq \mathcal{G}$ as the submanifold $Gr_{k,d}(\Gamma^{k,p}(N_u),\Omega^{CKP})$ over $[j,u,J;\vec{z}]$. Since $k$ is always even, this is a submanifold of codimension $\binom{d}{2}$, for $d =0 ,2, \ldots, k-2, k$, and is empty for $d$ odd (cf. Theorem \ref{Thm-Grass-Degen} in the appendix).
\\ \\
Let $\mathcal{M}^*_{g}(A,\mathcal{J}_{\epsilon}; \vl)_{reg}$ denote the open set of \textit{regular curves}. On it, we may define the normal Gauss map of the moduli space as a section
\begin{align*}
G^N: \mathcal{M}^*_{g,m}(A,\mathcal{J}_{\epsilon}; \vl)_{reg} &\rightarrow \mathcal{G} \\
[j,u,J;\vec{z}] &\mapsto \ker D^N_u = \ker (D^N_J)_u.
\end{align*}
The claim will follow by the usual Sard-Smale-type arguments if we can show that $G^N$ is transverse to $\mathcal{D}_d$. 
\\ \\
To this end, it will be necessary to understand how the kernel of the normal Cauchy-Riemann operator at $[j,u,J] \in \mathcal{M}^*_g(A,\mathcal{J})_{reg}$ varies if the perturb $J$ around $u(\Sigma)$, while keeping it fixed along $u(\Sigma)$. To that end, we record the following straightforward computation.
\begin{prop}
Let $J \in \mathcal{J}^r(M,\omega)$, $(j,u)$ a non-constant $J$-holomorphic map, and let $B \in T_J \mathcal{J}^r(M,\omega)$ vanish on the generalized tangent bundle of $u$. Then for any $\xi \in \Gamma^{k,p}(u^*TM)$,
\[
\nabla_B D_u^{N}(\xi) = \frac{1}{2} \pi_{N_u}(B \circ \nabla \xi \circ j + \nabla_\xi B \circ du \circ j).
\]
\end{prop}
\begin{proof}
Let $(J_\tau)_{\tau \in (-\epsilon,\epsilon)} \subseteq \mathcal{J}^r(M,\omega)$ be a family such that $J_0 = J$, and $\cdot{J}_0 =B$. Since $B|_{T_u} =0$, we may choose $J_\tau$ so that it is constant along $\im u$. Consequently, $(j,u)$ is $J_\tau$-holomorphic for all $\tau \in (-\epsilon,\epsilon)$, and both $T_u$ and $N_u$ are fixed and do not vary with $\tau$. Since $D^N_{j,u,J_{\tau}}= \pi^{N_u} \circ D_{j,u,J_\tau}$, differentiating gives
\begin{align*}
(\nabla_B D^N_{j,u,J_0} )(\xi) &= \pi^{N_u} ( \nabla_B D_{j,u,J_0} \xi) \\
&= \frac{1}{2} \pi_{N_u}(B \circ \nabla \xi \circ j + (\nabla_{\xi} B) \circ du \circ j).
\end{align*}
\end{proof}
The basic idea is to use variations of the form $B_Y:=[0,0,Y;0]$, with $Y$ vanishing along $u(\Sigma)$, but which varies in a prescribed way in the normal directions near a collection of appropriately chosen points. The workhorse lemma which we use for this purpose is Lemma 5.27 of \cite{Wendl23}, which we reproduce here in the current paper's notation for the reader's convenience.
\begin{lemma}[Lemma 5.27 in \cite{Wendl23}]\label{Lem: Wendl Normal Var}
Let $J \in \mathcal{J}_{\ep}$ and $u \in \mathcal{M}^*_g(A,\mathcal{J})$. Given any $A \in \Omega^{0,1}(\Sigma,End_{\R}N_u)$ with $supp(A) \subseteq \Sigma \setminus Crit(u)$, there exists $Y \in T_J \mathcal{J}_{\ep}$, with $Y_z(\xi)=0$ for all $\xi \in T_u$, such that if we set $B_Y:=[0,0,Y;0]$, then for all $\xi \in \Gamma^{k,p}(N_u)$,
\[
\nabla_{B_Y} D_u^N \xi = A \xi.
\] 
\end{lemma}
When $G^N([j,u,J;\vec{z}]) \in \mathcal{D}_d$, this means that the kernel $K \subseteq \ker D^N_u$ of $\bar{\Omega}_J$ on $\ker D^N_u$ is $d$-dimensional, and transversality of $G^N$ to $\mathcal{D}_d$ amounts to showing that for any non-zero tensor $T= \sum_i \xi_i \wedge \eta_i \in \Lambda^2(K)$, we may find a perturbation $Y \in T_J \mathcal{J}_{\ep}$ as above so that the variation of $\bar{\Omega}_J$
\[
\delta_{B_Y}\bar{\Omega}_J(T) = \sum_{i} \Omega^{CKP}(Q \nabla_{B_Y} D^N \xi_i, \eta_i) - \Omega^{CKP}(Q \nabla_{B_Y} D^N \eta_i,\xi_i) 
\]
is non-vanishing. Here $Q: \Gamma^{k-1,p}(\overline{Hom}_{\C}(T\Sigma,N_u)) \rightarrow \Gamma^{k,p}(N_u)$ is some right-inverse to $D^N_u$. It turns out that vector fields $\xi \in K$ satisfy some nice additional analytic properties that are not shared by general elements of $\ker D^N_u$. These are explored in subsection \ref{SubSubSec-Degen-Strata}, and allow us to ultimately conclude that $\delta_{B_Y} \bar{\Omega}_J (T)$ vanishing for all normal perturbations would force the point-wise relation
\begin{equation}
\sum_{i} \omega_{u(z)}(\xi_i(z),\eta(z)) =0 \label{eqn-pointwise-sum-vanish}
\end{equation}
to hold at every $z \in \Sigma$. It is useless to hope to rule this out altogether; one can construct collections of holomorphic vector fields along curves where non-trivial alternating tensors of the vector fields \textit{do} satisfy \ref{eqn-pointwise-sum-vanish}. However, one may reasonably hope that this behaviour is non-generic. Indeed, this is the case, and in subsection \ref{SubSubSec-Petri}, we show how Wendl's proof that Cauchy-Riemann operators generically satisfy the local Petri condition can be used to gain control of the generic behaviour of the point-wise evaluation maps
\begin{align*}
E_{j,u,J;z}=E_z : \ker D^N_u &\rightarrow N_u \\
\xi &\mapsto \xi(z).
\end{align*}
This allows us to show that there is an open and dense subset $\mathcal{M}^*_g(A,\mathcal{J}_{\ep};\vl)_{reg,eval} \subseteq \mathcal{M}^*_g(A,\mathcal{J}_{\ep};\vl)_{reg,eval} $ consisting of curves such that any generic collection of sufficiently many points $z_1,\ldots,z_k$ will have evaluation maps pulling back the ambient symplectic form $\omega$ to bilinear forms $E_{z_i}^* \omega \in \Lambda^2(K^*)$ which span $\Lambda^2(K^*)$. When this is the case, it follows easily that the relation \ref{eqn-pointwise-sum-vanish} holding at every point causes $T$ to vanish, which allows us to conclude the proof of Theorem \ref{thm-moduli-strat} via a standard Sard-Smale argument.
\subsubsection{The local Petri condition and the behaviour of $\ker D^N_u$ in $M$}\label{SubSubSec-Petri}
Consider the section
\begin{align*}
E: \mathcal{M}^*_{g,k}(A,\mathcal{J}_{\ep};\vl) &\rightarrow Hom(\ker D^N,N) \\
[j,u,J;\vec{z};\vec{w}] &\mapsto E_{\vec{w}} \in Hom(\ker D^N_{j,u,J}, N_{u,\vec{w}}),
\end{align*}
which sends a $k$-marked $\vl$-curve $[j,u,J;\vec{z};\vec{w}]$, where $\vec{z}$ is some ordering of $Crit(u)$, to the evaluation map of elements $\xi \in \ker D^N_u$ at the points $\vec{w}$, with
\[
\xi(\vec{w}) = (\xi(w_1),\ldots,\xi(w_k)) \in \oplus_{i=1}^k N_{u,w_i} =: N_{\vec{w}}.
\]
For fixed $[j,u]$ and $\vec{w}$, trivializing the bundle $Hom(\ker D^N,N)$ near $[j,u,J;\vec{z},\vec{w}]$ allows us to identify the fibers
\begin{align*}
\Phi_{[j',u',J';\vec{z}',\vec{w}']}: Hom(\ker D_{j',u',J'}^N,N_u) \xrightarrow{\cong} Hom( \ker D^N_{j,u,J},N_u),
\end{align*}
and view variations of $J$ among the almost complex structures $\mathcal{J}_{\ep}([j,u]) \subseteq \mathcal{J}_{\ep}$ that keep $[j,u]$ holomorphic as providing a map
\begin{align*}
E_{[j',u';\vec{z}',\vec{w}]}: \mathcal{J} &\rightarrow Hom(\ker D^N_{j,u,J},N_{u,\vec{w}}) \\
J' &\mapsto E \circ \Phi_{[j',u',J';\vec{z}',\vec{w}']}
\end{align*}
which allows us to consider the effect on $E_{\vec{w}}(\ker D^N_{j,u,J}) \subseteq N_{u,\vec{w}}$ as we vary $J$ while keeping $[j,u]$ holomorphic. We want to show that this map is a submersion, so that we may apply general position arguments to these subspaces. It turns out that Wendl's local Petri condition in \cite{Wendl23} provides precisely the right tool for this. For $z \in \Sigma$, we write
\begin{align*}
&(D^N_u)_z : \Gamma^{k,p}(N_u)_z \rightarrow \Gamma^{k-1,p}(\overline{Hom}_{\C}(T\Sigma,N_u))_{z}, \; and \\ 
&(D^N_u)^*_z: \Gamma^{k-1,p}(\overline{Hom}_{\C}(T\Sigma,N_u))^*_{z} \rightarrow \Gamma^{k,p}(N_u)_z^*
\end{align*}
for the operators induced by $D^N_u$ and $(D^N_u)^*$, respectively, on germs at $z$ of sections of the relevant bundles.
\begin{defn}[Definition 5.1 in \cite{Wendl23}]
\begin{itemize}
\item $D^N_u$ is said to \textbf{satisfy the local Petri condition at} $z \in \Sigma$ if the map
\begin{align*}
\Pi_z : \ker (D^N_u)_z \otimes \ker (D^N_u)_z^* &\rightarrow \big(\Gamma^{k,p}(N_u) \otimes \Gamma^{k-1,p}(\overline{Hom}_{\C}(T\Sigma,N_u))^* \big)_z \\
[\xi]_z \otimes [\alpha^*]_z &\mapsto [\xi \otimes \alpha^*]_z
\end{align*}
is injective.
\item $D^N_u$ is said to \textbf{satisfy Petri's condition to infinite order at} $z$ if there is no non-zero tensor $T \in  \ker (D^N_u)_z \otimes \ker (D^N_u)_z^*$ such that $\Pi_z(T)$ vanishes to infinite order. 
\item For a set $U \subseteq \Sigma$, we say that $D^N_u$ \textbf{satisfies Petri's condition over} $U$ if there is no non-trivial element $T \in  \ker (D^N_u)_z \otimes \ker (D^N_u)_z^*$ such that $\Pi_z(T)=0$ for all $z \in U$. 
\end{itemize}
\end{defn}
In \cite{Wendl23} (Theorem 5.26, cf. also Theorem 5.9 and Corollary 5.10), Wendl proves in particular that for any $z_0 \in \Sigma \setminus Crit(u)$, there is a comeagre set $\mathcal{J}_{Petri} \subseteq \mathcal{J}(M,\omega)$ such that the operators $D^N_{j,u,J}$ satisfy the local Petri condition over some neighbourhood of $z$. \\ \\
The goal of this section is to prove the following theorem.
\begin{thm}\label{Thm-Eval-Generic-Petri}
There is a comeagre set $\mathcal{J}_{Petri} \subseteq \mathcal{J}(M,\omega)$ such that, for any any $J \in \mathcal{J}_{Petri}$ and any fixed $[j,u;\vec{w}] \in \mathcal{M}^*_{g,k}(A,J;\vl)$, where $\vec{w} \in C_k(\Sigma \setminus Crit(u))$, the map
\begin{align*}
E_{j,u;\vec{w}}: \mathcal{J}_{\ep}([j,u])  &\rightarrow Hom(D_{j,u,J}^N,N_{u,\vec{w}}) \\
J'  &\mapsto E \circ \Phi_{[j,u,J';\vec{z},\vec{w}]} = E_{loc}
\end{align*}
is a submersion.
\end{thm}
\begin{proof}
Let $z_0 \in \Sigma \setminus Crit(u)$ be a point distinct from the fixed points $\vec{w}=(w_1,\ldots,w_k)$, and let $J \in \mathcal{J}_{Petri}$ be such that there is a neighbourhood $U \subseteq \Sigma \setminus Crit(u)$ of $z_0$, still disjoint from the points $\vec{w}$, on which $D^N_u$ satisfies the local Petri condition to infinite order. Since elements of $\ker D^N_u$ have dense support, we may find points $v_1,\ldots,v_p \in \Sigma \setminus Crit(u)$, distinct from the points of $\vec{w}$ and not contained in $U$, such that $E_{\vec{v}}: \ker D^N_u \rightarrow N_{u,\vec{v}}$ is injective. Fix once and for all some left inverse 
\[
L : N_{u,\vec{v}} \rightarrow \ker D^N_u
\]
for $E_{\vec{v}}$. We will write $ev_{\vec{v}}: \Gamma^{k,p}(N_u) \rightarrow N_{u, \vec{v}}$ for the general evaluation map on sections of $N_u$, so that $E_{\vec{v}} = ev_{\vec{v}}|_{\ker D^N_u}$. Define the projection map
\[
P_{\ker}=L \circ ev_{\vec{v}},
\]
which projects onto $\ker D^N_u$, and so we may fix a right inverse $Q: \Gamma^{k-1,p}(\overline{Hom}_{\C}(T\Sigma,N_u)) \rightarrow \ker P_{\ker}$ such that 
\[
QD^N_u=Id-P_{\ker}
\]
Next, for $Y \in T_{J} \mathcal{J}_{\ep}([j,u])$ and $B_Y=[0,0,Y;0] \in T_{[j,u,J;\vec{z}]} \mathcal{M}^*_{g}(A,\mathcal{J}_{\ep};\vl)$, we have
\[
(d E_{loc})(Y) = -E_{\vec{w}}Q  \nabla_{B_Y} D^N \in Hom(\ker D^N_{[j,u,J]},N_{u, \vec{w}}),
\]
which is simply the map that evaluates a the variation $\dot{\xi}$ of $\xi \in \ker D^N_{j,u,J}$ at the points $\vec{w}=(w_1,\ldots,w_k)$ as we vary the structure $J \in \mathcal{J}_{\ep}([j,u])$ in the direction prescribed by $Y$. Suppose that this map were not surjective. Then its adjoint 
\[
d E_{loc}^*: Hom(\ker D^N_{[j,u,J]},N_{u, \vec{w}})^* \rightarrow T_J \mathcal{J}_{\ep}([j,u])^*,
\] 
must have non-trivial kernel. It may be useful to keep in mind that under the isomorphism $Hom(\ker D^N_{[j,u,J]},N_{u, \vec{w}})^*  \simeq N_{u,\vec{w}}^* \otimes \ker D^N_{j,u,J}$, we have
\begin{align*}
\langle dE_{loc}^*(\lambda \otimes \xi), Y \rangle &= \langle \lambda, dE_{loc}(Y) \cdot \xi \rangle \\
&= \langle \lambda, (Q  \nabla_{B_Y} D^N \xi)_{\vec{w}} \rangle \\
&= \sum_{i=1}^k \langle \lambda_{w_i}, (Q  \nabla_{B_Y} D^N \xi)(w_i) \rangle,
\end{align*}
where we write $\lambda=(\lambda_1,\ldots,\lambda_k) \in \oplus_{i=1}^k N_{u,w_i}^*$. Let $\lambda \in \ker d E_{loc}^*$ be a witness to the failure of injectivity of $d E_{loc}^*$. Letting $\lambda$ be a rank $r$ tensor, we may write
\[
\lambda = \sum_{i=1}^r \xi_i \otimes \lambda_i \in \ker D^N_u \otimes N_{u,\vec{w}}^*,
\]
and for any $B \in Hom(\ker D^N_u,N_u)$, we have
\[
\lambda(B) = \sum_{i=1}^r \langle \lambda_i, B \xi_i\rangle.
\]
By hypothesis, $\lambda$ vanishes against $\im d E_{loc} = \lbrace E_{\vec{w}}Q  \nabla_{B_Y} D^N : Y \in T_J \mathcal{J}_{\ep} \rbrace$, and consequently if $\nabla_{B_Y} D^N \xi = A \xi$ for some $A \in End_{\R}(N_u)$, then 
\begin{align*}
0= \lambda(E_{\vec{w}}Q\nabla_{B_Y} D^N ) &= \sum_{i=1}^r \langle \lambda_i, E_{\vec{w}}Q A\xi_i \rangle\\
&= \sum_{i=1}^r \langle (E_{\vec{w}} Q)^*\lambda_i, A\xi_i \rangle.
\end{align*}
For $i=1, \ldots, r$, we define
\[
\alpha_{\lambda_i}^* := (ev_{\vec{w}} \circ Q)^*\lambda_i \in \Gamma^{k-1,p}(\overline{Hom}_{\C}(T\Sigma,N_u))^*.
\]
The fundamental point that enables our application of the local Petri condition is the following.
\begin{lemma}
For each $i=1,\ldots r$, $(D^N_u)* \alpha^*_{\lambda_i} =  \lambda_i \circ E_{\vec{w}} - \lambda_i \circ E_{\vec{w}} \circ L \circ ev_{\vec{v}}$ in the sense of distributions. In particular, 
\[
(D^N_u)^* \alpha_{\lambda_i}^* =0 
\]
away from $\vec{z}$ and $\vec{w}$, and so defines a smooth function with dense support on $\Sigma \setminus \lbrace \vec{v}, \vec{w} \rbrace$.
\end{lemma}
\begin{proof}
This is mostly a matter of untangling definitions. We compute, for $\eta \in \Gamma^{k,p}(N_u)$,
\begin{align*}
\langle (D^N_u)^*\alpha^*_{\lambda_i},\eta \rangle &= \langle \alpha^*_{\lambda_i}, D^N_u \eta \rangle \\
&=\langle (ev_{\vec{w}} \circ Q)^*\lambda_i , D^N_u \eta \rangle \\
&= \langle \lambda_i, (ev_{\vec{w}} \circ Q \circ D^N_u) \eta \rangle \\
&= \langle \lambda_i, \eta - P_{\ker} \eta \rangle \\
\end{align*}
Consequently, since $\lambda_i$ is supported at the points $\lbrace w_1,\ldots,w_k \rbrace$ and $ev_{\vec{v}}$ vanishes on sections in $\Gamma^{k,p}(N_u)_{\vec{v}}$, $(D^N_u)^* \alpha_{\lambda_i}^*$ vanishes against elements of $\Gamma^{k,p}(N_u)$ with support away from $\vec{w}$ and $\vec{v}$, and so by elliptic regularity, $\alpha_{\lambda_i}^*$ is smooth on $\Sigma \setminus \lbrace \vec{w}, \vec{v} \rbrace$, and since $(D^N_u)^*$ is a Cauchy-Riemann operator, $(D^N_u)^* \alpha_{\lambda_i}^* =0 $ on $\Sigma \setminus \lbrace \vec{v}, \vec{w} \rbrace$, the Carleman similarity principle implies that $\alpha_{\lambda_i}$ has dense support there.
\end{proof}
Now by hypothesis, $\lambda = \sum_{i=1}^r \xi_i \otimes \lambda_i \neq 0$, and so clearly,
\[
\sum_{i=1}^r \xi_i \otimes \alpha_{\lambda_i}^* \neq 0 \in \ker D^N_u \otimes (\ker D^N_u)^*,
\]
since $(ev_{\vec{w}} \circ Q)^*$ is injective. Moreover, since $\lbrace \xi_1, \ldots, \xi_r \rbrace \subseteq \ker D^N_u$ are linearly independent as sections, their germs at $z_0 \in U$
\[
\lbrace [\xi_1]_{z_0}, \ldots, [\xi_r]_{z_0} \rbrace \subseteq (\ker D^N_u)_{z_0}
\]
are linearly independent (as germs--- to order $0$, the vectors $\xi_1(z_0), \ldots, \xi_r(z_0) \in N_{u,z_0}$ may well be linearly dependent, but their germs will become linearly independent at some finite order by unique continuation. This is the crucial point that necessitates our use of Petri's condition). Moreover, at least one of the $\alpha^*_{\lambda_i}$ are non-zero, and since they have dense support whenever non-zero, we may suppose up to replacing $z_0$ with some arbitrarily nearby point, that at least one germ $[\alpha_{\lambda_i}^*]_{z_0} \neq 0$. It follows that
\[
\sum_{i=1}^r [\xi_i]_{z_0} \otimes [\alpha_{\lambda_i}^*]_{z_0} \neq 0 \in \big( \ker D^N_u \otimes (\ker D^N_u)^* \big)_{z_0},
\]
but we will soon see that this is in contradiction with the fact that the $\lambda = \sum_{i=1}^r \xi_i \otimes \lambda_i$ vanishes against normal variations in the complex structure supported near $U$. Indeed, for any suppose that $A \in \Omega^{0,1}(\Sigma,End_\R(N_u))$, let $Y \in T_J \mathcal{J}_{\ep}([j,u])$ be such that $\nabla_{B_Y} D^N_u \xi = A \xi$, so that on the one hand, the fact that $\lambda$ annihilates $\im dE_{loc}$ gives us
\begin{align*}
0 = \lambda(E_{\vec{w}} Q \nabla_{B_Y}D^N_u) &= \sum_{i=1}^r \langle \lambda_i, E_{\vec{w}} Q \nabla_{B_Y}D^N_u \xi_i \rangle \\
&=\sum_{i=1}^r \langle \alpha_{\lambda_i}^*,A \xi_i \rangle_{L^2} \\
&=\sum_{i=1}^r \int_U \langle \alpha_{\lambda_i}(z), A \xi_i(z) \rangle_{J} u^\omega,
\end{align*}
and since this holds for arbitrary $A \in \Omega^{0,1}(U,End_\R(N_u))$, this implies that 
\[
\sum_{i=1}^r \xi_i(z) \otimes \alpha_{\lambda_i}^*(z) =0, \; on \; U,
\]
which is the contradiction we seek.
\end{proof}

\begin{cor}\label{Cor-Good-Evaluation-Points}
For any $m \geq 0$, and any $\vl=(\ell_1,\ldots,\ell_m)$, $\ell_i \geq 1$, there is comeagre subset $\mathcal{J}_{eval} \subseteq \mathcal{J}_{iso,\vl}$ such that for any $k \geq 1$, all $J \in \mathcal{J}_{eval}$, and every regular curve $[j,u] \in \mathcal{M}^*_g(A,J)$, there is an open and dense set of tuples $\vec{w} \in C_k(\Sigma \setminus Crit(u))$ for which every
\[
E_{j,u;w_i} \in Hom(\ker D^N_{j,u},N_{u,w_i})
\]
is of maximal rank, and every $2$-form $\sigma_i:= E_{j,u;w_i}^*\omega$ has maximal rank. Moreover, if
 $k \geq \binom{\dim \ker D^N_u }{2}$, then these tuples
satisfy
\[
\langle \sigma_1,\ldots,\sigma_k \rangle =\Lambda^2 \big( (\ker D^N_u)^* \big).
\] 
\end{cor}
\begin{rmk}
Of course, one can do better than this and actually stratify the universal marked moduli spaces by submanifolds which measure the failure for these conditions to hold, and compute their codimensions. We will not need anything but the codimension $0$ part of these stratifications, so we do not bother with this here, though such stratifications could presumably be interesting in a deeper study of pseudoholomorphic curves.
\end{rmk}
\begin{proof}
We sketch the proof. The basic central remark is simply that for any point $z \in \Sigma \setminus Crit(u)$, non maximal rank of $E_{j,u;z}$ or of $E_{j,u,z}^*\omega$ is a positive codimensional condition in $Hom(\ker D^N_u,N_{u,z})$, and is linear dependence among $E_{j,u,w_1}^*\omega, \ldots,E_{j,u,w_k}^* \omega$ is a positive codimensional condition in $Hom(\ker D^N_u,\oplus_{i=1}^k N_{u,w_i})$, when $2k \leq \dim \ker D^N_u$. Working iso-critical stratum by iso-critical stratum, this is sufficient to guarantee an open and dense set $\mathcal{O}$ of $k$-marked curves $\mathcal{M}^*_{g,k}(A,J;\vl)$ satisfying such that the evaluation maps have the desired properties at the marked points, but there is no reason in general that $\mathcal{O}$ should intersect every fiber of the projection
\[
\pi_{k,0}: \mathcal{M}^*_{g,k}(A,J;\vl) \rightarrow \mathcal{M}^*_{g}(A,J;\vl) 
\]
in an open and dense set of points, which is what the corollary claims. In order to bridge this gap, let $d = \dim \mathcal{M}^*_g(A,J)$ and apply Theorem \ref{Thm-Eval-Generic-Petri} with $k+(d+1)$ points. Since a failure of any of the stated conditions at a given point costs at least one codimension, we obtain comeagre set of almost complex structures $J$ such that any for any regular $J$-curve $[j,u]$, a generic collection of $(k+d+1)$-marked points has at most $d+1$ points that do not verify the desired properties, and so $k$ of them do.
\end{proof}

\subsubsection{Transversality to the degeneracy strata}\label{SubSubSec-Degen-Strata}
In this section we study the functional
\[
\Omega^{CKP}(Q \nabla_{B} D^N_u \xi,\eta) = \int_{\Sigma} \omega(Q \nabla_B D^N_u \xi,\eta) u^*\omega,
\]
where $Q$ is the $L^2$-orthogonal right-inverse to $D^N_u$ (using the measure $u^\omega$). This allows us to study the adjoint problem
\[
\Omega^{CKP}(Q \nabla_{B} D^N_u \xi,\eta) = - \langle \nabla_B D^N_u \xi, \alpha_{\eta} \rangle_{L^2}
\] 
for the adjoint form $\alpha_{\eta} \in \Omega^{0,1}(T\Sigma,N_u)$ associated to $\eta$. When $\eta \in K$, $\alpha_{\eta}$ has some useful analytic properties not shared by general adjoint forms $\alpha_{\xi}$ when $\xi \not \in K$. We record these fundamental properties, and culminate in a proof of Lemma \ref{Lem-Tensor-vanishing-pointwise} which controls the point-wise symplectic behaviour of any tensor $T \in \Lambda^2(K)$ against which every variation $\delta_B \Omega^{CKP}$ vanishes. With this in hand, we then prove Theorem \ref{thm-moduli-strat}.
\\ \\
Since $(\Gamma^{k,p}(N_u),\tilde{J},\Omega^{CKP})$ is a weakly Hermitian Banach space, we have the induced inner product $\langle \xi, \eta \rangle_{\tilde{J}}$ in the usual way, and
\[
 \Omega^{CKP}( Q\nabla_B D^N_u \xi, \eta) = -\langle Q\nabla_B D^N_u \xi, \tilde{J} \eta \rangle_{L^2(\Sigma,u^*\omega)}
\]
Taking $Q:= (D^N_u)^* C$, with $C:= (D_u^N (D_u^N)^*)^{-1}$, we have
\begin{align*}
\langle Q\nabla_B D^N_u \xi, \tilde{J} \eta \rangle
&= \langle \nabla_B D^N_u \xi, C^* D^N_u \tilde{J} \eta \rangle 
\end{align*}
The virtue of this formulation is that it allows us to localize the effect of the variation $B$ to its support. Indeed, note that if $\supp \nabla_B D^N_ u \xi =U$, then
\[
\Omega^{CKP}( Q\nabla_B D^N_u \xi, \eta) = -\int_{\Sigma} g_J(\nabla_B D^N_u \xi, C^* D^N_u \tilde{J} \eta) u^*\omega = -\int_{U} g_J(\nabla_B D^N_u \xi, C^* D^N_u \tilde{J} \eta) u^*\omega.
\]
Writing $\alpha_{\eta}:=C^* D^N_u \tilde{J} \eta$ for $\eta \in \ker D_u^N$, we have the following
\begin{prop}
For any $\xi \in K$, $(D^N_u)^*\alpha_{\xi} = \tilde{J} \xi$.
\end{prop}
\begin{proof}
By definition, for any $\beta \in \Omega^{0,1}(\Sigma,N_u)$
\[
\langle \beta, \alpha_{\xi} \rangle_{L^2} = \langle Q \beta, \tilde{J} \eta \rangle,
\]
where we recall that we use $u^*\omega$ as our measure to define the $L^2$-inner product. Since $Q$ is a right inverse to $D^N_u$, for any $X \in \Gamma^{k,p}(N_u)$, we have that $(QD^N_u X - X) \in \ker D^N_u$, and so, since $\xi \in K$, we have by definition that
\[
0= \Omega^{CKP}(QD^N_uX -X,\xi) \qquad \Leftrightarrow \qquad \Omega^{CKP}(QD^N_u X,\xi) = \Omega^{CKP}(X,\xi).
\]
Since $X, \xi \in \Gamma^{k,p}(N_u)$, this gives
\begin{align*}
\langle X,\tilde{J}\xi \rangle_{L^2} &= \langle QD^N_u X,\tilde{J}\xi \rangle_{L^2}= \langle X,  (QD^N_u)^* \tilde{J}\xi \rangle_{L^2} = \langle X, (D^N_u)^* \alpha_{\xi} \rangle_{L^2},
\end{align*}
which is what we wanted.
\end{proof} 
this implies
\begin{lemma}\label{lem: 1-forms are non-vanishing}
For any non-zero $\xi \in K$, $\supp \alpha_{\xi}$ is dense in $\Sigma$.
\end{lemma}
\begin{proof}
Suppose toward a contradiction that $\supp \alpha_{\xi}$ is not dense, then we may take a positive function $f \in C^\infty(\Sigma)$ with support in some set $U$ that is disjoint from $\supp \alpha_{\xi}$. Setting $X:= f \tilde{J} \xi$, and noting that $\supp D^N_u X \subseteq U$, this gives
\begin{align*}
0< \langle f \tilde{J}\xi, \tilde{J}\xi \rangle_{L^2} &= \langle X, (D^N_u)^* \alpha_{\xi} \rangle_{L^2}=\langle  (D^N_u) X, \alpha_{\xi} \rangle_{L^2} = \int_{U} g_J((D^N_u) X, \alpha_{\xi}) u^*\omega =0, 
\end{align*}
a contradiction.
\end{proof}

\begin{prop}\label{Prop-CKP-function-Mult}
For any $\xi \in K$, $\eta \in \ker D^N_u$ and any $f \in C^{\infty}(\Sigma)$,
\[
\Omega^{CKP}(\xi,f \cdot \eta) = \Omega^{CKP}(\xi,\bar{\partial} f \cdot \eta)
\]
\end{prop}
\begin{proof}
For any right inverse $Q: \Gamma^{k-1,p}(\overline{Hom}_{\C}(T\Sigma,N_u)) \rightarrow \Gamma^{k,p}(N_u)$  and any $\eta \in \Gamma^{k,p}(N_u)$, we have
\[
(QD^N_u - Id)\eta \in \ker D^N_u,
\]
and so, for $\xi \in K$, we have 
\[
0 = \Omega^{CKP}(\xi,(QD^N_u - Id)f \dot \eta)  \qquad \Leftrightarrow \qquad \Omega^{CKP}(\xi,f \cdot \eta)  = \Omega^{CKP}(\xi,(QD^N_u)f \cdot \eta).
\]
Since $\eta \in \ker D^N_u$, the Leibniz rule for Cauchy-Riemann operators gives us
\[
D^N_u (f \eta) = \bar{\partial} f \cdot \eta + f D^N_u \eta = \bar{\partial} f \cdot \eta,
\]
and hence $\Omega^{CKP}(\xi,f \cdot \eta) = \Omega^{CKP}(\xi,\bar{\partial} f \cdot \eta)$, as claimed.
\end{proof}

\begin{lemma}\label{Lem-Tensor-vanishing-pointwise}
If $T= \sum_{i=1}^r \xi_i \wedge \eta_i \in \Lambda^2(K)$ is such that
$\delta_{B_Y} \Omega^{CKP}(T) =0$ for all $Y \in \mathcal{J}_{\ep}([j,u])$, then 
\[
\sum_{i=1}^r \omega(\xi_i(z),\eta_i(z)) =0, \; for \; all \; z \in \Sigma.
\]
\end{lemma}
\begin{proof}
Since both $\xi, \eta \in K$, by Proposition \ref{Prop-CKP-function-Mult}, for any function $f \in C^{\infty}(\Sigma)$, we have
\begin{align*}
\Omega^{CKP}(\bar{\partial}f \cdot \xi,\eta)  - \Omega^{CKP}(\bar{\partial} f \cdot \eta,\xi)= \Omega^{CKP}(f \xi,\eta) - &\Omega^{CKP}(f\eta,\xi) = \int_{\Sigma} \omega(f\xi,\eta) - \omega(f \eta, \xi) u^*\omega = \int_{\Sigma}2f \cdot \omega(\xi,\eta) u^*\omega.
\end{align*}
Next, on any open set $U \subseteq \Sigma \setminus Crit(u)$, for any $f \in C^{\infty}(U)$, Lemma \ref{Lem: Wendl Normal Var} allows us to choose $Y \in T_J \mathcal{J}_{\ep}([j,u])$ such that $\nabla_{B_Y} \xi = \bar{\partial}f \xi$, and so
\[
\delta_{B_Y} \Omega^{CKP}(T) = \sum_{i=1}^r \Omega^{CKP}(\bar{\partial}f \xi_i,\eta_i) - Omega^{CKP}(\bar{\partial}f \eta_i,\xi_i) = 2 \int_{\Sigma}f \cdot \sum_{i=1}^r \omega(\xi_i,\eta_i) u^*\omega.
\] 
By hypothesis, this vanishes for all open sets $U$ and all function $f \in C^\infty(\Sigma)$, so it follows that $\sum_{i=1}^r \omega(\xi_i(z),\eta_i(z)) =0$ for all $z \in \Sigma$.
\end{proof}
We may now prove the transversality of $G^N$ to the universal degeneracy strata.
\begin{proof}
Fix $k \geq \binom{\dim \ker D^N_u}{2}$. Corollary \ref{Cor-Good-Evaluation-Points} asserts the existence of a comeagre subset $\mathcal{J}_{eval} \subseteq \mathcal{J}_{iso,\vl}$ such that for every $J \in \mathcal{J}_{eval}$ and every regular $[j,u;\vec{z}] \in \mathcal{M}^*_g(A,J;\vl)$, a generic $k$-tuple of distinct points $\vec{w}=(w_1,\ldots,w_k)$, has its pulled-back forms $\sigma_i:=E_{u,w_i}^*\omega \rbrace_{i=1}^k$ spanning $\Lambda^2\big( (\ker D^N_u)^* \big)$. Inside the regular universal $\vl$-critical locus $\mathcal{M}^*_g(A,\mathcal{J}_{ep};\vl)_{reg}$, consider the space 
\[
\mathcal{M}^*_g(A,\mathcal{J}_{ep};\vl)_{reg,eval}
\]
consisting of regular curves $[j,u,J;\vec{z}]$ such that $u$ admits $k$ distinct regular points $w_1,\ldots,w_k \in \Sigma \setminus Crit(u)$ such that $\langle \sigma_1, \ldots, \sigma_k \rangle = \Lambda^2\big( (\ker D^N_u)^* \big)$. Since both regularity and the condition that the pulled back forms span are open, $\mathcal{M}^*_g(A,\mathcal{J}_{ep};\vl)_{reg,eval}$ is open and hence a Banach manifold. We run our transversality argument with $\mathcal{D}_d$ here. Let $[j,u,J;\vec{z}] \in \mathcal{M}^*_g(A,\mathcal{J}_{ep};\vl)_{reg,eval} \cap \mathcal{D}_d$, so that $K= \ker (\Omega^{CKP},\ker D^N_u)$ has dimension $d$. We need to show that given any $T \in \Lambda^2(K)$, we can find some variation $Y \in T_J \mathcal{J}_{\ep}$ such that 
\[
\delta_{B_Y} \Omega^{CKP} (T) \neq 0.
\]
Seeking a contradiction, suppose that there were some $T \in \Lambda^2(K)$ for which $\delta_{B_Y} \Omega^{CKP} (T) $ for all $Y \in T_J \mathcal{J}_{\ep}$. Then by Lemma \ref{Lem-Tensor-vanishing-pointwise}, we must have $\omega_z(T_z) =0$ for all $z \in \Sigma$. But this asserts precisely that
\[
(E_{u,z}^*\omega)(T)=0
\]
for all $z \in \Sigma$, and hence, in particular $0= \sigma_i(T) = (E_{u,w_i}^*\omega)(T) $ for all $i=1,\ldots,k$. But by hypothesis, the $\sigma_i$ span $\Lambda^2(\ker D^N_u)^*$, so this forces $T=0$. Thus, the intersection
\[
\mathcal{M}^*_g(A,\mathcal{J}_{ep};\vl)_{reg,eval} \pitchfork \mathcal{D}_d
\] 
is transverse for all $d$.  To see that we can easily do the same thing for the false branching strata, it suffices to note that the marked points $w_1, \ldots, w_k$ are disjoint from the critical points by hypothesis already, and all of our perturbations are supported away from them. The importance of working one iso-critical stratum at a time was simply to ensure the smoothness of $D^N_u$, and to be able to symplectically trivialize $(\Gamma(N_u,\Omega^{CKP})$, which cannot be done across strata. Thus the pullbacks $\mathcal{D}_d^*(A,\mathcal{J}_{\ep};\vl)_{reg,eval}:= (G^N)^{-1}(\mathcal{D}_d)$ are submanifolds of codimension $\binom{d}{2}$, intersecting the universal false branching strata transversally. We then apply the Sard-Smale theorem as usual to the projection of $\mathcal{D}_d^*(A,\mathcal{J}_{\ep};\vl)_{reg,eval} \rightarrow \mathcal{J}_{\ep}$ and take $\mathcal{J}_{deg}$ to be the set of regular values.
\end{proof}

Since the degeneracy strata $\mathcal{D}_d(A,J;\vl)$ have codimension $1$ for $d \geq 2$, applying Theorem \ref{thm-moduli-strat} to every non-empty iso-critical moduli space shows that $\bar{Omega}_J$ in non-degenerate on $\mathcal{M}^*_g(A,J)$ on an open and dense subset, as claimed in Theorem \ref{MainThm: stable folded ham on total moduli space}. To deduce the analogous statements for the pulled-back forms $\iota^*_{\vl} \bar{\Omega}_J$ and $\iota^*_{\vl,\vec{q}} \bar{\Omega}_J$ asserted in Theorems \ref{MainThm: iso-critical symplectic} and \ref{MainThm-False-Branching-Moduli}, one can simply recapitulate the above argument, replacing the operator $D^N_u$ with $D^N_u \oplus d\Pi_{i=1}^m \bar{Ev}_{i}^{K_{\ell_i},q_i+1}$. An alternate argument that is available (which is basically morally equivalent, however) is simply to remark since $d\Pi_{i=1}^m \bar{Ev}_{i}^{K_{\ell_i},q_i+1}$ is a complex linear map,  one can take $\tilde{J}^S$ to be an extension to $\ker D^N_u$ of the stable complex structure on 
\[
\ker T_{[j,u]} \mathcal{F}^*_{\vec{q}}(A,J;\vl) = \ker \big( D^N_u \oplus d\Pi_{i=1}^m \bar{Ev}_{i}^{K_{\ell_i},q_i+1} \big)
\]
as in Remark \ref{rmk-relative-stable-complex}, so that the stabilization of $\mathcal{M}^*_g(A,J;\vl)$ splits along $\mathcal{F}^*_{\vec{q}}(A,J;\vl)$ as
\[
(T \mathcal{M}^*_g(A,J;\vl) \oplus \R^k)|_{ \mathcal{F}^*_{\vec{q}}} = T \mathcal{F}^*_{\vec{q}}(A,J;\vl) \oplus \R^{k'} \oplus \nu  (\mathcal{F}^*_{\vec{q}}) \oplus \R^{k''},
\]
where $k'+k''=k$, $\nu  (\mathcal{F}^*_{\vec{q}})$ denotes the normal bundle to $\mathcal{F}^*_{\vec{q}}$ in $\mathcal{M}^*_g(A,J;\vl)$, and $T \mathcal{F}^*_{\vec{q}}(A,J;\vl) \oplus \R^{k'} $ is $\tilde{J}^S$-invariant.  Since $\bar{\Omega}_J$ is $\tilde{J}^S$-compatible, the dimension of its kernel cannot increase when we restrict it to $T \mathcal{F}^*_{\vec{q}}(A,J;\vl)$.

\section{Consequences for K\"{a}hler manifolds}\label{Sec-Kahler}
The following theorem controls the behaviour of the iso-critical and false branching strata when $(M,\omega,J)$ is K\"{a}hler, even when these strata are not cut out transversally. It implies in particular that as soon as an integrable $J \in \mathcal{J}(M,\omega)$ is $(g,A)$-regular, then the space of immersed curves is an open and dense submanifold of $\mathcal{M}^*_g(A,J)$, without any further genericity hypotheses on $J$.
\begin{prop}\label{thm:Kahler strat}
Let $(M,\omega,J)$ be a K\"{a}hler manifold. If $J$ is $(g,A)$-regular, then:
\begin{enumerate} 
\item For any $\vl \succeq 1$, and every $\vec{q} \succeq 0$, $\mathcal{M}^*_g(A,J;\vl)$ and $\mathcal{F}_{\vec{q}}^*(A,J;\vl)$ are complex analytic subsets. 
\item Writing $d = \dim \mathcal{M}^*_g(A,J)$, if $\vl=(\ell_1,\ldots,\ell_m)$ satisfies $2 \sum_{i=1}^m \ell_i > d$, then $\mathcal{M}^*_g(A,J;\vl) = \emptyset$.
\item For any compact set $K \subseteq \mathcal{M}^*_g(A,J)$, there is a $N_K \geq 0$ such that for any $\vec{l}$ and any $\vec{q}=(q_1,\ldots,q_m)$, if $q_i > N_K$ for some $i=1,\ldots,m$, then $\mathcal{F}_{\vec{q}}^*(A,J;\vl)$.

\item $\mathcal{M}^*_g(A,J)$ admits a (locally finite) Whitney stratification by locally closed complex submanifolds $\mathcal{Q}:=\lbrace Q_\gamma \rbrace_{\gamma \in \Lambda}$ such that 
\[
\mathcal{K}_{[j,u]} \cap TQ_{\gamma} =0,\; for \; all \gamma \in \Lambda,
\]
with $\Lambda$ a partially ordered set (ordered by the Whitney frontier relations).
\item There is a unique top stratum $Q^{top} \in \mathcal{Q}$, and it is precisely the immersed curves $\mathcal{M}^*_g(A,J)_{imm} \subseteq \mathcal{M}^*_g(A,J)$. In particular, $\mathcal{M}^*_g(A,J)_{imm}$ is non-empty, open and dense in $\mathcal{M}^*_g(A,J)$.
\end{enumerate}
\end{prop}
\begin{proof}
To prove (1), the key insight is that when $(M,J)$ is a complex manifold, $Jet^\ell_J(M)$ is the space of $\ell$-jets of immersed genuinely holomorphic curves, and so $J_{jet}( j^k \xi) = j^k (J \xi)$ defines a genuine complex structure on $Jet^\ell_J(M)$, with respect to which the jet evaluation maps are holomorphic. Since  
\[
\mathcal{M}^*_g(A,J;\vl) = (\bar{Ev}^{\vl})^{-1}(Z_{\vl}), \qquad and \qquad \mathcal{F}^*_{i,q}(A,J;\vl) = \mathcal{F}^*_{i,q-1}(A,J;\vl) \cap (\bar{Ev}_i^{\vec{K}_{q_i+1}})^{-1}(F_{\vl,\vec{K}_{q_i+1}}),
\]
and $Z_{\vl}$ and $(F_{\vl,\vec{K}_{q+1}}$ are easily seen to be complex submanifolds of $Jet^\ell_J(M)$, this implies that their pre-images are complex analytic subsets, and this implies the claim.
\\ \\
To prove (2), write $\dim \mathcal{M}^*_g(A,J) = d$. We first remark that $\mathcal{M}^*_g(A,J;\vl) = \emptyset$ whenever $2 \sum_{i=1}^m \ell_i > d$. Indeed, we need only that $\mathcal{M}^*_g(A,J)$ is a manifold in order to conclude 
\[
 2 \sum_{i=1}^m \ell_i = \dim (\ker \bar{\Omega}_J)_{[j,u]} \leq \dim \mathcal{M}^*_g(A,J). 
\]
Thus, only finitely many $\mathcal{M}^*_g(A,J;\vl)$ are non-empty, as claimed.
\\ \\
To prove (3), let $K \subseteq \mathcal{M}^*_g(A,J)$ be compact, and fix $\vl=(\ell_1,\ldots,\ell_m)$. If $\mathcal{M}^*_g(A,J;\vl) = \emptyset$, then the statement is vacuously true for any $N$. By (2), there are only finitely many $\vl$ for which $\mathcal{M}^*_g(A,J);\vl \neq \emptyset$, so it will suffice to find a $N_{K, \vl}$ that depends on $\vl$, and then take $N_K = \max_{\vl} N_{k, \vl}$. We proceed by stratum-wise induction, starting with some deepest stratum $\vl_0$. Then $K \cap \mathcal{M}^*_g(A,J;\vl_0)$ is compact, since if a subsequence of curves could escape $\mathcal{M}^*_g(A,J;\vl_0)$, it would have to be to a deeper stratum.  We want to show that there is some $N_{K,\vl} \geq 0$ such that 
\[
\mathcal{F}^*_{\vec{q}}(A,J;\vl_0) \neq \emptyset \; \Rightarrow q_i \leq N_{K,\vl}, \; for \; all\; i=1,\ldots,m.
\]
To see this, we argue by contradiction; if there were no such bound, then we could find a sequence of curves $[j_n,u_n] \in \mathcal{F}^*_{\vec{q}_n}(A,J;\vl_0) \cap K$, where $\vec{q}_n=(q_{1,n},\ldots, q_{m,n})$, and there is some $q_{j,n} \geq n$. Up to passing to a subsequence, we may assume that this sequence converges to some $[j_*,u_*] \in K \cap \mathcal{M}^*_g(A,J;\vl_0)$ and moreover that there is some fixed index $j_0$ for which $q_{j_0,n} \geq n$ for all $n \in \N$. Without loss of generality, take $j_0=1$ for convenience.  $[j_*,u_*] \in \mathcal{F}^*_{1,q}(A,J;\vl_0) $ for every $q \geq 1$ and so $j^{q(\ell_0+1)-1}_{z_1} u_*$ is $(\ell_0 +1)$-branched for every $q \geq 1$. But this implies that the germ $j^\infty_{z_1} u_*$ is a branched holomorphic map, and so $z_1 \in \Sigma$ is branched point of $u_*$, but since $\Sigma$ is presumed closed and connected, this contradicts that $u_*$ is somewhere injective, since $u_* \in \mathcal{M}^*_g(A,J)$. This proves that the desired $N_{K,\vl_0} \geq 0$ exists. For the induction step, fix $\vl$ and assume that the upper bound $N_{k,\vl'} \geq 0$ has been found for all $\vl' \succeq \vl$, and repeat the preceding argument. By the exact same reasoning, we deduce that the putative limiting curve $[j_*,u_*]$ cannot lie in $K \mathcal{M}^*_g(A,J;\vl)$, but since $\mathcal{M}^*_g(A,J;\vl)$ is not compact, $[j_*,u_*]$ may lie in a lower stratum. But the false-branching order of a point is easily seen to be lower-semicontinuous in local charts, and the induction hypothesis provides an upper bound for the false-branching order on lower strata. 
\\ \\
To prove (4), we remark that $\mathcal{M}^*_g(A,J)$ is stratified by the isocritical strata $\lbrace \mathcal{M}^*_g(A,J;\vl) \rbrace$, which are complex analytic subsets by (1), and for each $\vl \succ 0$, $\mathcal{M}^*_g(A,J;\vl)$ is stratified by the false branch point strata $\lbrace \mathcal{F}_{\vec{q}}^*(A,J;\vl) \rbrace$, which are also complex analytic subspaces, again by (1). We then recall that a classic theorem of Whitney (see \cite{Wh65}) shows that every complex analytic subspace admits a (locally finite) Whitney stratification by locally closed complex submanifolds. Thus, each $\mathcal{M}^*_g(A,J;\vl)$ is stratified by locally closed complex submanifolds $\lbrace S^{\vl}_{\alpha} \rbrace_{\alpha \in \Lambda_{\vl}}$, while each $\mathcal{F}^*_{\vec{q}}(A,J;\vl)$ is stratified by complex submanifolds $\lbrace R^{\vl,\vec{q}}_{\beta} \rbrace_{\beta \in \Lambda_{\vl,\vec{q}}}$. By (2) and (3), in any compact subset of $\mathcal{M}^*_g(A,J)$, there are only finitely many submanifolds in these stratifications as we vary over all $\vl$ and all $\vec{q}$, so we may pass to a common refinement $\mathcal{Q}= \lbrace Q_{\gamma} \rbrace_{\gamma \in \Lambda}$, which is again a locally finite Whitney stratification by locally closed submanifolds $Q_{\gamma}$ such that for any $\gamma \in \Lambda$, there exist unique choices of $\vl \succeq 0$, $\vec{q} \succeq 0$ and $\alpha \in \Lambda_{\vl}$ and $\beta \in \Lambda_{\vl,\vec{q}}$ for which
\begin{equation}\label{eq:inclusion}
Q_{\gamma} \subseteq S^{\vl}_{\alpha} \cap R^{\vl,\vec{q}}_{\beta}.
\end{equation}
Note that here we abuse notation slightly and write $\vl=0$ to understand $\mathcal{M}^*_g(A,J;0)= \mathcal{M}^*_g(A,J)_{imm}$. $\mathcal{Q}$ gives the desired stratification, and it remains to show that $\mathcal{K}$ intersects each $TQ_{\gamma}$ cleanly. To address the claim about the tangent spaces, for any $\gamma \in \Lambda$, write $\vl_\gamma$ and $\vec{q}_{\gamma}$ for the choices which guarantee the inclusion \ref{eq:inclusion}. For any $[j,u] \in Q_{\gamma}$, we therefore have that $[j,u] \in \mathcal{F}^*_{\vec{q}_\gamma}(A,J;\vl_{\gamma})$ and $[j,u] \not \in \mathcal{F}^*_{\vec{q}'}(A,J;\vl_{\gamma})$ for any $\vec{q}' \neq \vec{q}_{\gamma}$.  The crucial observation is that the results of Section \ref{Sec:Higher tangencies} show that if $[j,u] \in \mathcal{F}^*_{i,q-1}(A,J;\vl)$, then 
\[
\mathcal{K}_{[j,u]} \cap  \ker \bar{q}_{\vl,q_i} \circ d \bar{Ev}^{\vec{K}_{q_i+1}} \neq 0
\]
implies that $[j,u] \in \mathcal{F}^*_{i,q}(A,J;\vl)$. That is, the jet evaluation map sends elements of $\mathcal{K}_{[j,u]}$ into the tangent space of the appropriate jet space of constant Gauss maps only if $[j,u]$ lies in a deeper stratum. Thus, if for some $[j,u] \in Q_{\gamma}$ we have
\[
\mathcal{K}_{[j,u]} \cap TQ_{\gamma} =0,
\]
then since 
\[
TQ_{\gamma} \subseteq \ker \bar{q}_{\vl_{\gamma},\vec{q}_{\gamma}} \circ d \bar{Ev}^{\vec{K}_{q+1}}
\]
this would imply that $[j,u] \in \in \mathcal{F}^*_{\vec{q}'}(A,J;\vl_{\gamma})$ for some $\vec{q}' \succeq \vec{q}_{\gamma}$, which is  a contradiction. This proves (4).
\\ \\
To prove (5), let $Q_{\gamma_*} \in \mathcal{Q}$ be some top dimensional stratum of $\mathcal{Q}$. We show that $\vl_{\gamma_*} = 0$. Indeed, suppose not, then $\vl_{\gamma_*} \succ 0$ and so for all $[j,u] \in Q_{\gamma_*}$ we have that $0 < Z(du) = 2 \sum_{i=1}^m \ell_i = \dim \mathcal{K}_{[j,u]}$. But since 
\[
\mathcal{K}_{[j,u]} \cap TQ_{\gamma_*} =0,
\]
this implies that $\dim Q_{\gamma_*} < \dim \mathcal{M}^*_g(A,J)$, a contradiction, since top dimensional strata are necessarily open subsets. Thus $Q_{\gamma_*} \subseteq \mathcal{M}^*_g(A,J)_{imm}$. In particular, $ \mathcal{M}^*_g(A,J)_{imm}$ is non-empty.  Thus, since $\mathcal{M}^*_g(A,J)_{imm}$ is itself the top stratum of the stratification of $\mathcal{M}^*_g(A,J)$ by isocritical manifolds, and is not stratified by any false branch point strata, $\mathcal{M}^*_g(A,J)_{imm} \in \mathcal{Q}$, from which it follows that $Q_{\gamma_*} = \mathcal{M}^*_g(A,J)_{imm}$.

\end{proof}
\begin{rmk}\label{Rmk: Kahler stratification}
\begin{enumerate}
\item In fact, the hypothesis of $(g,A)$-regularity may be dropped altogether, if one is willing to sacrifice item (5); in this case $\mathcal{M}^*_g(A,J;\vl)$ is itself a complex analytic variety, and comes with its own Whitney stratification by complex submanifolds. The proofs of items (1) - (3) are identical in this case. For item (4), after initially replacing the stratifications $\lbrace  S^{\vl}_{\alpha} \rbrace$ and $\lbrace R^{\vl,\vec{q}_{\beta}} \rbrace$ by their refinements with this ambient stratification, the proof proceeds verbatim. 

\item If we drop the hypothesis that $J$ be integrable, but \textit{strengthen} the hypothesis that $J$ be $(g,A)$-regular to the hypothesis that $J \in \mathcal{J}_{false}$, then (1) and (4) become false in general---though if we drop the insistence that the $Q_{\alpha}$ be complex submanifolds, then the stratification provided by $(\vl,\vec{q})$-false branching moduli spaces when $J \in \mathcal{J}_{false}$ plays the same role perfectly well. \footnote{In fact, the stratification by false branching moduli spaces can also be shown to be a Whitney stratification, though we do not give a proof of this prove here.}  Items (2), (3) and (5) follow immediately from the transversality results established in Section \ref{Sec: Stratifications} when $J \in \mathcal{J}_{false}$.
\end{enumerate}
\end{rmk}

\begin{thm}\label{Thm: Kahler perturbation}
Let $(M,\omega,J)$ be a K\"{a}hler manifold and suppose that $J$ is $(g,A)$-regular, then for any neighbourhood $U$ of $\mathcal{M}^*_g(A,J) \setminus \mathcal{M}^*_g(A,J)_{imm}$, $(\mathcal{M}^*_g(A,J),\tilde{J})$ admits a K\"{a}hler $2$-form $\bar{\Omega}_{J,U}$ such that $\bar{\Omega}_{J,U} - \bar{\Omega}_J = d \lambda_{U}$, with $\lambda_{U} \in \Omega^1(\mathcal{M}^*_g(A,J))$ supported inside $U$.
\end{thm}
\begin{rmk}\label{Rmk: regularity and Kahler}
\item Note that we do not require that the isocritical or the false branch point submanifolds be cut out transversally, merely that the total moduli space $\mathcal{M}^*_g(A,J)$ is.
\end{rmk}
\begin{proof}
We suppose for simplicity that $\mathcal{M}^*_g(A,J)$ is compact. The general case is proven by taking a compact exhaustion of $\mathcal{M}^*_g(A,J)$ and constructing $\lambda$ inductively along this exhaustion, but there are no significant additional difficulties beyond the book-keeping this involves.
\\ \\
Let us fix an arbitrary neighbourhood $U \supseteq mathcal{M}^*_g(A,J) \setminus \mathcal{M}^*_g(A,J)_{imm}$. Throughout the construction, let us fix once and for all some reference Hermitian metric $h$ on $(M,J)$. Recall that Theorem \ref{thm:Kahler strat} provides us with a locally finite Whitney stratification $\mathcal{Q}= \lbrace Q_{\gamma} \rbrace_{\gamma \in \Lambda}$ by locally closed complex submanifolds $Q_{\lambda}$ such that $\ker \bar{\Omega}_J$ intersects $T Q_{\lambda}$ cleanly. The idea to construct $\lambda_{U}$ is basically straightforward given this: since the $Q_{\gamma}$ are complex, the Levi forms of squared-distance functions to each $Q_{\gamma}$ provide $J$-compatible forms which are non-degenerate on their normal bundles, and hence on $\mathcal{K}=\ker \bar{\Omega}_J$. We will inductively assemble the Levi forms of appropriately chosen cut-offs of such functions in order to construct $\lambda_U$.
\\ \\
Since each $Q_\alpha \in \mathcal{Q}$ is a complex submanifold and $\mathcal{Q}$ satisfies the Whitney frontier relations, we may write 
\[
P_k = \sqcup_{\dim Q_{\alpha}=k} Q_{\alpha}, 
\]
in order to obtain a collection of complex submanifolds with $\bar{P}_k = \sqcup_{i=1}^r P_k$, ordered by dimension. Up to re-indexing (and forgetting the interpretation of $k$ as the submanifold dimension), we can suppose that each $P_k$ is non-empty. Recall that $\ker \bar{\Omega}_J = \mathcal{K}$, and that by Theorem \ref{thm:Kahler strat}, 
\[
\mathcal{K} \cap TQ_\gamma = 0,
\]
for all $\gamma \in \Lambda$. Hence, we also have 
\[
\mathcal{K} \cap TP_k = 0,
\]
for all $k=0,1,\ldots,r$. Theorem \ref{thm:Kahler strat} implies that the top stratum $P_r = \mathcal{M}^*_g(A,J)_{imm}$, on which $\bar{\Omega}_J$ is non-degenerate. We want to show that for every $k=0,1,\ldots, r-1$, there exists a $\tilde{J}$-invariant $1$-form $\lambda_k \in \Omega^1(\mathcal{M}^*_g(A,J))$, supported in $U$, such that $d\lambda_k$ is (strictly) positive-definite on $\mathcal{K}_{p}$ for all $p \in \bar{P}_k$. We proceed inductively by dimension. Let us show the inductive step first. 
\\ \\
Suppose that for $1 \leq k-1 \leq r-2$, there exists a $\tilde{J}$-invariant $\lambda_{k-1}$ that is supported in $U$ and with $d \lambda_{k-1}$ positive-definite on $\mathcal{K}_{p}$ for all $p \in P_{k-1}$. We would like to construct $\lambda_k$ satisfying the analogous property. Since $d\lambda_{k-1}$ is positive-definite on $\mathcal{K}_p$ for all $p \in P_{k-1}$, it is easy to see that there is an open neighbourhood $V_{k-1} \subseteq U$, containing $P_{k-1}$, such that $d\lambda_{k-1}$ is positive-definite on $\mathcal{K}_p$ for all $p \in V_{k-1}$. It remains to modify $\lambda_{k-1}$ in order to obtain positive-definiteness on $\mathcal{K}$ over $A_k := P_k \setminus V_{k-1}$. Note that $A_k$ is compact, and so there exists a constant $C>0$ such that for all $p \in A_k$ and all $v \in \mathcal{K}_p$ with $\| v \|=1$,
\[
d \lambda_{k-1}(v,\tilde{J}v) \geq -C.
\]
We must construct $\lambda_k$ so as to make this positive. To this end, choose a tubular neighbourhood $N_k \subseteq U \setminus \bar{P}_{k-1}$ of $P_k$ in $U \setminus \bar{P}_{k-1}$.   Let $\chi_{k} \in C^{\infty}(\mathcal{M}^*_g(A,J))$ be a smooth cut-off function that is identically $1$ on a neighbourhood of $A_k$ and vanishing outside $N_k$. For $x \in \mathcal{M}^*_g(A,J)$, we consider
\[
\rho_k(x):= \chi_k(x) \cdot dist(x,P_k)^2.
\]
along with its Levi form
\[
\sigma_{k}(v,w):= (-dd^{\C} \rho_{k})(v,w),
\]
where $d^{\C} \phi = d \phi \circ J$. Since $P_k$ is a complex submanifold, the standard theory of Levi forms (see Chapter 2 of \cite{CE12}, for instance) implies that $\sigma_{k}$ is $\tilde{J}$-invariant and we have for any $p \in P_k$ and $v \in T_p P_k$,
\[
(\sigma_k)_p(v,\tilde{J}v)= Hess(\rho_{k})_p(v,v) + Hess(\rho_{k})_p(\tilde{J}v,\tilde{J}v) = 4 \| v^{\perp} \|_h^2, 
\]
where $v^{\perp}$ denotes the orthogonal projection of $v$ onto $(T P_k)^{\perp}$. Thus, $\sigma_k$ is semi-positive along $P_k$ and positive definite on $\mathcal{K}_p$ over $A_k$. Consequently, we may choose some large $C_k >0$ such that 
\[
\lambda_k:= \lambda_{k-1} + C_k d^{\C}(\chi_k \rho_k)
\]
satisfies 
\[
d \lambda_k = d\lambda_{k-1} + C_k \sigma_k,
\]
with $C_k \sigma_k(v,\tilde{J}v) > d \lambda_{k-1}(v,\tilde{J}v)$ for all $p \in A_k$ and all $v \in \mathcal{K}_p$ with $\| v \|=1$. Finally, note that $d \lambda_k = d\lambda_{k-1} + C_k \sigma_k$ is $\tilde{J}$-invariant, being a linear combination of two $\tilde{J}$-invariant forms. This proves the inductive step. To establish the base case, the same reasoning as above shows that it is sufficient to take $\lambda_0:= \chi_0 \cdot dist(x,P_0)^2$ for $\chi_0$ a smooth cut-off function supported in a small neighbourhood of $P_0$.
\\ \\
It remains to show that this implies the existence of a form $\lambda_U$ such that $\bar{\Omega}_J + d \lambda_U$ is a K\"{a}hler form. To do this, we will show that there exists $\epsilon>0$ such that 
\[
\bar{\Omega}_J + \epsilon d \lambda_{r-1}
\]
is non-degenerate. Indeed, suppose this were not the case; then there would exist a sequence of positive numbers $\epsilon_n \rightarrow 0$, a sequence of points $x_n \in \mathcal{M}^*_{g}(A,J)$, and a sequence of $v_n \in T_{x_n} \mathcal{M}^*_g(A,J)$ such that $\| v_n \| =1$ and
\begin{equation}\label{eqn: nondegen sequence inequality}
(\bar{\Omega}_J + \epsilon_n d \lambda_{r-1})_{x_n}(v_n,\tilde{J}v_n) =0.
\end{equation}
Since both $\mathcal{M}^*_{g}(A,J)$ and its unit sphere bundle are compact, up to passing to a subsequence, we may suppose that $(x_n)_{n \in \N}$ converges to some $x_* \in \mathcal{M}^*_g(A,J)$, and $(v_n)_{n \in \N}$ converges to some $v_* \in T_{x_*} \mathcal{M}^*_g(A,J)$. Consequently, we see that
\[
\lim_{n \rightarrow \infty} (\bar{\Omega}_J + \epsilon_n d \lambda_{r+1})_{x_n}(v_n,\tilde{J} v_n) = (\bar{\Omega}_J)_{x_*}(v_*, \tilde{J} v_*).
\]
Thus, $v_* \in \mathcal{K}_{x_*}$ and $x_* \in \bar{P}_{r-1} = \sqcup_{k=0}^{r-1} P_k$, since $\bar{\Omega}_J$ is non-degenerate on the top stratum $P_r = \mathcal{M}^*_g(A,J)_{imm}$. On the other hand, since $\bar{\Omega}_J$ is $\tilde{J}$-semipositive, 
\[
(\bar{\Omega}_J)_{x_n}(v_n,\tilde{J} v_n) \geq 0
\]
for all $n$, and so \ref{eqn: nondegen sequence inequality} above implies that in fact
\[
(d \lambda_{r-1})_{x_n}(v_n,\tilde{J}v_n) \leq 0, \; for \; all \; n \in \N. 
\]
But in the limit, this would imply that
\[
(d \lambda_{r-1})_{x_*}(v_*,\tilde{J}v_*) \leq 0,
\]
which contradicts the fact that $(d \lambda_{r-1})_p$ is positive-definite on $\mathcal{K}_p$ for all $p \in \bar{P}_{r-1}$. Thus, there is some $\epsilon >0$ such that $\bar{\Omega}_J + \epsilon d \lambda_{r+1}$ is non-degenerate. Since both $\bar{\Omega}_J$ and $d \lambda_{r-1}$ are $\tilde{J}$-compatible, establishes the claim by taking $\lambda_U:= \epsilon \lambda_{r-1}$. 
\end{proof}
One can of course drop the hypothesis of $(g,A)$-regularity on $J$. As in Remark \ref{Rmk: Kahler stratification}, $\mathcal{M}^*_g(A,J)$ is then a complex analytic variety, admitting a Whitney stratification $\lbrace \mathcal{N}_{\mu} \rbrace$ by complex submanifolds, each admitting a stratification as in (4) of Proposition \ref{thm:Kahler strat}, by the refinements of the stratifications associated to the iso-critical and false branching moduli spaces.
\begin{cor}
Let $(M,\omega,J)$ be a K\"{a}hler manifold. Then $M$ admits a Whitney stratification by complex submanifolds $\lbrace \mathcal{N}_{\mu} \rbrace$ such that each $\mathcal{N}_{\mu}$ admits a K\"{a}hler $2$-form $\bar{\Omega}_{J,\mu}$ that is cohomologous to $(\bar{\Omega}_J)|_{\mathcal{N}_\mu}$.
\end{cor}

\begin{cor}
Let $(M,\omega,J_0)$ be a K\"{a}hler manifold. Suppose that $J_0 \in \mathcal{J}_{false}$, and that $\mathcal{M}^*_g(A,J)$ is compact for all $J \in \mathcal{J}(M,\omega)$. For any $\vl=(\ell_1,\ldots,\ell_m)$, $\ell_i \geq 1$ and any $\vec{q}=(q_1,\ldots,q_m)$, $q_i \geq 0$, if $\mathcal{F}^*_{\vec{q}}(A,J;\vl)$ is also compact for all $J \in \mathcal{J}(M,\omega)$, then for any $A$-regular $J \in \mathcal{J}(M,\omega)$
\[
\int_{\mathcal{F}^*_{\vec{q}}(A,J;\vl)} \bar{\Omega}^{\frac{\dim \mathcal{F}^*_{\vec{q}}(A,J;\vl)}{2}} \geq 0
\]
with equality if and only if $\mathcal{F}^*_{\vec{q}}(A,J_0;\vl) = \emptyset$.
\end{cor}
In particular, if for some $\vec{q} \succeq \vec{0}$ the $\bar{\Omega}_J$-volume of $\mathcal{F}^*_{\vec{q}}(A,J;\vl)$ is strictly negative, then $(M,\omega)$ does not admit any $A$-regular K\"{a}hler structure.

\section{Appendix: The degeneracy Grassmannian}\label{sec:degen-grassmannian}
Let $(\mathcal E,\Omega)$ be a weakly symplectic Banach space in the sense that the map $v \mapsto \Omega(v,\cdot)$ is injective. Fix $k \in \N$ and let $Gr_k(\mathcal{E})$ be the $k$-Grassmannian of $\mathcal{E}$. For each $d =0, \ldots, k$, we define the degree $d$ degeneracy locus
\begin{align*}
D_{k,d}&= \lbrace P \in Gr_k(\mathcal{E}): \dim \ker \Omega_P =d \rbrace
\end{align*}
where $\Omega_P:= \Omega|_P$ is the restriction of $\Omega$ to the $k$-plane $P$.
\begin{thm}\label{Thm-Grass-Degen}
For any $k \in \N$ and any $d=0,\ldots,k$, $D_{k,q}$ is a smooth manifold of codimension $\binom{d}{2} = \frac{d(d-1)}{2}$, and 
\begin{enumerate}
\item If $k=2m$ is even, then $D_{k,d} = \emptyset$ whenever $d$ is odd.
\item If $k=2m+1$ is odd, then $D_{k,d} =\emptyset$ whenever $d$ is even.
\end{enumerate}
\end{thm}
\begin{proof}
Let $\gamma_k \rightarrow Gr_k(\mathcal{E})$ denote the tautological bundle of $k$-planes over $Gr_k(\mathcal{E})$, and for any $p \in \N$ we define the associated bundles $\Lambda^p(\gamma_k)$, and $\Lambda^p(\gamma_k^*)$, whose fibers over $P \in Gr_k(\mathcal{E})$ are $\Lambda^p(P)$ and $\Lambda^p(P^*)$, respectively. For any $q \in \N$ we define the section
\begin{align*}
S_q: Gr_k(\mathcal{E}) &\rightarrow \Lambda^{2q}(\gamma_k^*) \\
P &\mapsto (\Omega_P)^q.
\end{align*}
Clearly, 
\[
D_{k,k-2q} =  S_{q+1}^{-1}(0) \setminus S_q^{-1}(0), \; and \;  S_{q+1}^{-1}(0)= \sqcup_{d \geq k-2q} D_{k,d},
\]
and $D_{k,d}$ is empty if $k$ and $d$ do not have the same parity, since $\Omega$ is a $2$-form. We will show that $S_{q+1}$ is transverse to the zero section away from $S_q^{-1}(0)$, and this will prove Theorem \ref{Thm-Grass-Degen}.
\\ \\
Given $P \in D_{k,k-2q}$, the vertical differential
\begin{align*}
(DS_{q+1})_P: T_P Gr_k(\mathcal{E}) &\rightarrow \Lambda^{2q+2}(P^*),
\end{align*}
arising by composing $d S_q$ with the projection onto the vertical tangent space of the fiber of $\Lambda^{2q+2}(\gamma_k^*)$ using the canonical splitting coming from the $0$ section, is well-defined. Transversality of $S_{q+1}$ to the zero-section at $P$ is equivalent to the surjectivity of $(DS_{q+1})_P$. Fixing a closed complement $C \subseteq E$ such that $E= P \oplus C$ allows us to identify $T_P Gr_k(\mathcal{E}) \simeq Hom(P,C)$. The following computation in such a $Hom$-chart is a straightforward exercise.
\begin{lemma}\label{Prop-Differential-Compute}
For any $P \in D_{k,k-2q}$, and any $B \in Hom(P,C) \simeq T_P Gr_k(\mathcal{E})$,
\begin{align*}
(DS_{q+1})_P(B) &= (q+1) (\delta_B \Omega) \wedge \Omega_P^{q},
\end{align*}
where $\delta_B \Omega \in \Lambda^2(P^*)$ is defined by
\begin{align*}
(\delta_B \Omega)(x,y) &:= \Omega(Bx,y) - \Omega(By,x).
\end{align*}
\end{lemma}

Let us write $K:= \ker \Omega_P$ and fix any complement $W \subseteq P$, $P= K \oplus W$. Since $P \in D_{k,k-2q}$, $\dim K= k-2q$ and $\dim W = 2q$, with the restriction of $\Omega$ to $W$ being non-degenerate. Without loss of generality, we may assume that $C$ has been chosen so that $C \subset W^\Omega$. Decomposing 
\begin{align*}
\Lambda^2(P^*)&= \Lambda^2(K^*) \oplus \big( \Lambda^1(K^*) \otimes \Lambda^1(W^*) \big) \oplus  \Lambda^2(W^*),
\end{align*}
we see that since $B$ takes values in $W^\Omega$, it follows readily that $\delta_B \Omega \in \Lambda^2(K^*) \oplus ( \Lambda^1(K^*) \otimes \Lambda^1(W^*)) $. 
\\ \\
Using the non-degeneracy of the restriction of $\Omega$ to $W$, take a scaled volume element $w_1 \wedge \ldots \wedge w_{2q} \in \Lambda^q(W)$ such that $\Omega_P^{q}(w_1 \wedge \ldots \wedge w_{2q}) = \frac{1}{q+1}$, and write
\begin{align*}
I_W: \Lambda^{2q+2}(P^*) &\rightarrow \Lambda^2(P^*) \\
\alpha &\mapsto \iota_{w_1 \wedge \ldots \wedge w_{2q}} \alpha.
\end{align*}
If we decompose
\begin{align*}
\Lambda^{2q+2}(P^*)&= \oplus_{i=0}^{2q+2} \Lambda^{i}(K^*) \wedge \Lambda^{2q+2-i}(W^*) 
\\
&= \oplus_{i=2}^{2q+2} \Lambda^{i}(K^*) \wedge \Lambda^{2q+2-i}(W^*),
\end{align*}
it is easy to see that $\ker I_W =\oplus_{i=3}^{2q+2} \Lambda^{i}(K^*) \wedge \Lambda^{2q+2-i}(W^*) $, and that $I_W$ restricts to an isomorphism on $\Lambda^2(K^*) \wedge \Lambda^{2q}(W^*)$, with
\[
I_W(\alpha \wedge \beta)= \frac{1}{q+1} (\alpha|_{\Lambda^2(K)}, 
\]
for $\alpha \wedge \beta \in \Lambda^2(K^*) \wedge \Lambda^{2q}(W^*)$. Consequently, composing $I_W$ with $DS_{q+1}$ provides us with a map
\begin{align*}
I_W \circ (DS_{q+1})_P: Hom(P,Q) &\rightarrow \Lambda^2(K^*) \\
 B &\mapsto (\delta_B \Omega)|_{\Lambda^2(K)}.
\end{align*}
that is surjective if and only if $(DS_{q+1})_P$ is surjective. This implies the following lemma that will be useful in the non-linear case.
\begin{lemma}\label{lem: Degen-nonlinear-adjoint-condition}
Let $M$ be a Banach manifold and $F \in C^1(M,Gr_{k}(\mathcal{E}))$. For any $q=0,1,...,\floor{\frac{k}{2}}$, if $F(u) \in D_{k,k-2q}$, then $S_{q+1} \circ F$ is transverse to $0_\Lambda^{2q}(\gamma_k^*)$ if and only if the adjoint map 
\begin{align*}
(I_W \circ (DS_{q+1}) \circ DF)^*_u : \Lambda^2(K) \equiv \Lambda^2(K^*)^* &\rightarrow (T_u M)^* 
\end{align*}
is injective, where for $\xi \in T_u M$, and $x \wedge y \in \Lambda^2(K)$, 
\begin{align*}
\langle (I_W \circ (DS_{q+1}) \circ DF)^*_u(x \wedge y), \xi \rangle &= (\delta_{DF_u(\xi)} \Omega)|_{\Lambda^2(K)}(x,y).
\end{align*}
\end{lemma}
We immediately apply this in the case where $F= id_{Gr_k(\mathcal{E})}$: it suffices to show that for $T = (\sum_{i=1}^r x_i \wedge y_i)\neq 0 \in \Lambda^2(K)$, there exists $B \in Hom(P,C)$ such that 
\[
0 \neq (\delta_B \Omega)(T) = \sum_{i=1}^r \Omega(Bx_i,y_i) - \Omega(By_i,x_i).
\]
That this is so is obvious. Indeed, writing $K_T:= \langle x_i, y_i \rangle_{i=1}^r$, we may choose any simple bivector $\xi \wedge \eta \in \Lambda^2(K_T)$ and split $K_T = \langle \xi, \eta \rangle \oplus K'_{T}$, so that
\[
T= \xi \wedge \eta + T',
\]
with $T' \in \Lambda(\langle \xi, \eta \rangle) \wedge \Lambda(K'_T) \oplus \Lambda^2(K'_T)$. We then take $B \in Hom(P,C)$ such that $B(x)=0$ for all $x \in \langle \eta \rangle \oplus K'_T$, and $B(\xi) \in (\langle \xi \rangle \oplus K'_T)^{\Omega}$ with $\Omega(B(\xi),\eta)=1$, which is possible by the weak non-degeneracy of $\Omega$. It follows immediately that 
\begin{align*}
(\delta_B \Omega)(T) &= (\delta_B \Omega)(\xi \wedge \eta) +  (\delta_B \Omega)(T') \\
&= (\delta_B \Omega)(\xi \wedge \eta) \\
&= 1.
\end{align*}
Thus $S_{q+1}$ is transverse to the zero section away from $S_{q}^{-1}(0)$, and so $D_{k,k-2q}$ is a smooth submanifold of codimension equal to $\dim \Lambda^2(K^*) = \binom{k-2q}{2}$. This establishes each claim of Theorem \ref{Thm-Grass-Degen}.
\end{proof}

\printbibliography

\end{document}

%% file: EngPreamble.tex
\usepackage{fullpage}
\usepackage{amsmath}
\usepackage{amsfonts}
\usepackage{amsthm}

\newtheorem{mainthm}{Theorem}

\newtheorem{thm}{Theorem}[section]
\newtheorem{theorem}{Theorem}[section]

\newtheorem{lemma}[thm]{Lemma}
\newtheorem*{lemma*}{Lemma}

\newtheorem{cor}[thm]{Corollary}

\newtheorem*{cor*}{Corollary}
\newtheorem{prop}[thm]{Proposition}

\newtheorem*{prop*}{Proposition}

\theoremstyle{remark}
\newtheorem*{rmk}{Remark}

\theoremstyle{remark}

\theoremstyle{definition}

\theoremstyle{remark}

\theoremstyle{definition}
\newtheorem{defn}[thm]{Definition}

\theoremstyle{definition}

\theoremstyle{definition}
\newtheorem*{conj*}{Conjecture}

\theoremstyle{definition}
\newtheorem{exmp}{Example}[section]

\newcommand{\ep}{\epsilon}

\newcommand{\R}{\mathbb{R}}

\newcommand{\Z}{\mathbb{Z}}
\newcommand{\N}{\mathbb{N}}
\newcommand{\C}{\mathbb{C}}

\newcommand{\id}[1]{id_{#1}}

\newcommand{\supp}{\text{supp }}

\newcommand{\T}{\mathbb{T}}

\newcommand{\im}{\text{im} \;}
\newcommand{\codim}{\text{codim} \;}

\newcommand{\floor}[1]{\lfloor #1 \rfloor}